\documentclass[10pt,twoside,leqno]{article}
\usepackage{amsmath,algorithm,caption,fancyhdr,titlesec}
\usepackage[amsmath,thmmarks]{ntheorem}
\usepackage{etoolbox}
\usepackage[hyphens]{url}
\usepackage[hidelinks,hypertexnames=false]{hyperref}
\usepackage[T1]{fontenc}
\usepackage{lmodern,amsfonts,amssymb,mathtools}
\usepackage{graphicx,booktabs,tabularx,placeins,needspace}
\usepackage[final,protrusion=true,expansion=true]{microtype}

\newif\ifcompactlayout
\compactlayouttrue
\newlength{\plotwidth}
\ifcompactlayout
  \usepackage[a4paper,hmargin=20mm,top=20mm,bottom=18mm,
              headheight=12pt,headsep=5mm]{geometry}
  \makeatletter
  \g@addto@macro\normalsize{%
    \setlength{\abovedisplayskip}{4pt plus 2pt minus 1pt}%
    \setlength{\belowdisplayskip}{\abovedisplayskip}%
    \setlength{\abovedisplayshortskip}{1pt plus 1pt}%
    \setlength{\belowdisplayshortskip}{4pt plus 1pt minus 1pt}%
  }
  \makeatother
  \normalsize
\fi

\newcommand{\email}[1]{\href{mailto:#1}{#1}}
\makeatletter
\newcommand{\subtitle}[1]{\def\authoraddress{#1}}
\newcommand{\headers}[2]{%
 \pagestyle{fancy}\fancyhf{}\renewcommand{\headrulewidth}{0pt}%
 \fancyhead[RO,LE]{\footnotesize\thepage}%
 \fancyhead[CO]{\footnotesize\MakeUppercase{#1}}%
 \fancyhead[CE]{\footnotesize\MakeUppercase{#2}}}
\renewcommand{\maketitle}{%
 \thispagestyle{plain}\vspace*{1pt}%
 {\centering\bfseries\MakeUppercase{\@title}\par}%
 \vspace{6pt}{\centering\footnotesize{\@author\par}\vspace{6pt}\authoraddress\par}\vspace{5pt}}
\newenvironment{@abssec}[1]{\par\vspace{9pt}\footnotesize\noindent\hspace{14pt}\textbf{#1.}\enspace\ignorespaces}{\par}
\renewenvironment{abstract}{\begin{@abssec}{Abstract}}{\end{@abssec}}
\newenvironment{keywords}{\begin{@abssec}{Key words}}{\end{@abssec}}
\newenvironment{AMS}{\begin{@abssec}{AMS subject classifications}}{\end{@abssec}}
\@addtoreset{algorithm}{section}
\@addtoreset{figure}{section}
\@addtoreset{table}{section}

\patchcmd{\thebibliography}{\section*{\refname}}{\par\medskip{\centering\footnotesize REFERENCES\par}\smallskip\footnotesize}{}{}
\patchcmd{\thebibliography}{\sloppy}{\setlength{\itemsep}{0pt}\setlength{\parsep}{0pt}\sloppy}{}{}
\makeatother
\newcommand{\headsection}{\thesection.}
\titleformat{\section}[runin]{\normalfont\bfseries}{\headsection}{.5em}{}[.]
\titleformat{\subsection}[runin]{\normalfont\bfseries}{\thesubsection.}{.5em}{}[.]
\titlespacing*{\section}{18pt}{9pt plus 2pt minus 2pt}{.5em}
\titlespacing*{\subsection}{18pt}{8pt plus 2pt minus 2pt}{.5em}
\theorempreskip{5pt}\theorempostskip{5pt}
\theoremheaderfont{\normalfont\scshape}\theorembodyfont{\normalfont\itshape}
\theoremseparator{.}\newtheorem{theorem}{Theorem}[section]
\theoremstyle{nonumberplain}
\theoremheaderfont{\normalfont\itshape}\theorembodyfont{\normalfont}
\theoremsymbol{\ensuremath{\square}}\newtheorem{proof}{Proof}

\newcommand{\nrm}[1]{\lVert#1\rVert_2}
\DeclareMathOperator{\Round}{Round}
\DeclareMathOperator{\ind}{ind}
\DeclareMathOperator{\range}{range}
\DeclareMathOperator{\rank}{rank}
\DeclareMathOperator{\Span}{span}
\DeclareMathOperator*{\argmin}{arg\,min}
\newcommand{\exphead}[1]{\par\smallskip\noindent\textbf{#1}\enspace}
\theoremstyle{plain}
\theoremheaderfont{\normalfont\scshape}
\theorembodyfont{\normalfont\itshape}
\theoremseparator{.}
\theoremsymbol{}
\newtheorem{ttcorollary}{Corollary}[section]
\newcounter{ttline}
\newenvironment{ttalgorithm}[3]{%
  \begin{algorithm}[!htbp]
  \caption{#2}\label{#3}
  \small\setlength{\parindent}{0pt}\setlength{\parskip}{0pt}%
  \setcounter{ttline}{0}\ignorespaces
}{\par\end{algorithm}}
\newcommand{\ttfield}[2]{\par\noindent\hangindent=3em\hangafter=1\textbf{#1}\quad#2\par}
\newcommand{\ttstep}[2]{%
  \par\stepcounter{ttline}\noindent\hangindent=\dimexpr2em+1.35em*#1\relax\hangafter=1%
  \makebox[1.4em][r]{\arabic{ttline}.}\hspace{.6em}\hspace*{\dimexpr1.35em*#1\relax}#2\par}
\newcommand{\ttnote}[1]{\unskip\nobreak\hfill\penalty50\hskip.5em\hbox{\footnotesize$\triangleright$~#1}}
\allowdisplaybreaks[1]
\title{Sketched Tensor-Train DGMRES for Singular Linear Systems}
\newcommand{\ttByline}{%
  \bfseries Yaoyao Zhan\textsuperscript{1}\enspace
  {\normalfont\textbar}\enspace Jieyong Zhou\textsuperscript{1,2}}
\author{\normalfont\ttByline}
\subtitle{%
  \textsuperscript{1}\,School of Mathematics, Shanghai University of Finance and Economics, Shanghai, China (\email{2024213174@stu.sufe.edu.cn})\\[2pt]
  \textsuperscript{2}\,School of Mathematics, Shanghai Key Laboratory of Financial Information Technology, Shanghai, China\\[3pt]
  \textbf{Correspondence:} Jieyong Zhou (\email{jieyongzhou@mail.sufe.edu.cn})}
\headers{Sketched Tensor-Train DGMRES}{Y. Zhan and J. Zhou}
\hypersetup{pdftitle={Sketched Tensor-Train DGMRES for Singular Linear Systems},pdflang={en-US},pdfauthor={Yaoyao Zhan and Jieyong Zhou}}
\begin{document}
\maketitle

\begin{abstract}
When DGMRES is applied to a high-dimensional singular linear system, storage for the Krylov basis grows rapidly with the dimension. The tensor-train (TT) format can compress the basis vectors, but repeated TT truncations during orthogonalization are costly. We propose a sketched TT-DGMRES method (TT-sDGMRES) for computing the Drazin-inverse solution. It uses incomplete orthogonalization to reduce the number of truncations and predicts the initial sample size for randomized rounding from previously observed TT ranks.
We form the sketched least-squares problem directly by contracting the TT cores. We show that even for a nonorthogonal basis, the residual gap depends only on the truncation error incurred when reconstructing the iterate. We derive subspace embedding conditions for a block tensor-train sketch and use them to bound the true transformed residual in terms of both the sketched residual norm and the minimum transformed residual norm in the original space. Given only these two norms and the embedding distortion, the bound before reconstruction is sharp for general sketched least-squares problems.
TT truncation can also introduce a component in the generalized nullspace that the transformed residual cannot detect. When all nonzero eigenvalues lie in the open right half-plane, we use a shifted matrix sign function to remove this component approximately and bound the error in the projected solution.
In large-scale tests in which the basis vectors retain low TT ranks, TT-sDGMRES requires less storage and less solution time than full-vector DGMRES. At the same target accuracy in the solution, preconditioned TT-sDGMRES is also competitive with the alternating minimal energy method.
\end{abstract}
\vspace{-4pt}

\begin{@abssec}{Code and data availability}
The TT-sDGMRES solver, experimental data, and scripts for reproducing the numerical results are publicly available at \mbox{\url{https://github.com/zhan820/TT-sDGMRES}}.
\end{@abssec}
\vspace{-4pt}

\begin{keywords}
\spaceskip=.23em plus .04em minus .055em\relax\looseness=-1
TT-sDGMRES, tensor-train format, Drazin inverse, randomized sketching, incomplete orthogonalization, residual gap
\end{keywords}
\vspace{-4pt}

\begin{AMS}
65F10, 15A09, 15A69, 65F50
\end{AMS}

\section{Introduction}\label{src:H101}

Discretizations of high-dimensional partial differential equations and models of multicomponent Markov chains often lead to large linear systems with tensor product structure \cite{Bachmayr2023,BoltenEtAl2018}. If the coefficient matrix $A\in\mathbb R^{N\times N}$ is singular, the system $Ax=b$ may have no solution or infinitely many solutions. We consider the computation of the Drazin-inverse solution $x_{\rm D}=A^{\rm D}b$ of such systems.

Consider the Poisson equation with homogeneous Neumann boundary conditions. The finite difference discretization in section~\ref{sec:exp-setup} yields a symmetric positive semidefinite matrix $A$ whose nullspace is spanned by the vector $\mathbf 1$ of all ones. If $\mathbf 1^Tb\ne0$, the system $Ax=b$ is inconsistent. For every $x$, the mean of the residual $b-Ax$ equals that of $b$. The Drazin-inverse solution satisfies
\[
 Ax_{\rm D}=b-\frac{\mathbf 1^Tb}{N}\,\mathbf 1,\qquad \mathbf 1^Tx_{\rm D}=0 .
\]
Thus, subtracting the mean from the right-hand side and taking the unique zero-mean solution of the resulting system gives $x_{\rm D}$.

More generally, let $a=\ind(A)$ be the index of $A$. The Drazin-inverse solution is the unique vector satisfying \cite{CampbellMeyer2009,Sidi1999}
\[
 A^a(b-Ax_{\rm D})=0,\qquad x_{\rm D}\in\range(A^a).
\]
Sidi \cite{Sidi1999,Sidi2001} developed DGMRES by applying the residual minimization principle of GMRES \cite{SaadSchultz1986} to the transformed residual $A^a(b-Ax)$. Given $x_0\in\range(A^a)$, set $r_0=b-Ax_0$. DGMRES chooses a correction in the Krylov subspace $\mathcal K_k(A,A^ar_0)$ to minimize the transformed residual norm. Since this subspace lies in $\range(A^a)$, every iterate satisfies the second condition in exact arithmetic. DGMRES applies to singular matrices of arbitrary index and to both consistent and inconsistent systems. Previous work has addressed stagnation \cite{ZhouWei2004Stagnation}, the convergence rate \cite{GreenbaumKyanfarSalemi2018}, and the connection with the index numerical range \cite{SafarzadehSalemi2018}.

Even when matrix--vector products can be evaluated one dimension at a time \cite{KressnerTobler2010,KressnerTobler2011}, storing the Krylov basis can be the main obstacle in high dimensions. With $n$ degrees of freedom in each of $d$ dimensions, each basis vector has $n^d$ entries. Low-rank tensor methods exploit separability among the variables to compress these vectors \cite{GrasedyckKressnerTobler2013}. In the tensor-train (TT) format \cite{Oseledets2011}, if all TT ranks of the basis vectors are bounded by $r$, storing $m$ basis vectors requires at most $mdnr^2$ floating-point numbers, compared with $mn^d$ for full vectors. If $r$ is bounded independently of $d$, the former storage requirement grows at most linearly in $d$, whereas the latter grows exponentially.

Dolgov \cite{Dolgov2013TTGMRES} introduced TT-GMRES by implementing GMRES in the TT format. Coulaud et al.\ studied its application to parameter-dependent linear systems \cite{CoulaudGiraudIannacito2024} and orthogonalization in the TT format \cite{CoulaudGiraudIannacito2025Orth}. We use DGMRES in the TT format with full orthogonalization (TT-DGMRES) as a baseline. Both matrix--vector products and vector additions can increase the TT ranks, so TT rounding is needed to control storage \cite{Dolgov2013TTGMRES,Oseledets2011}. With modified Gram--Schmidt and one truncation after each projection update, orthogonalization alone requires $m(m+1)/2$ truncations in the first $m$ Arnoldi steps.

Randomized TT rounding can reduce the cost of each truncation \cite{AlDaasEtAl2023,daas2026}. Too few initial sample columns may require repeated expansions of the sampled basis. Too many increase the cost of sampling and orthogonalization. When the TT ranks change little between consecutive steps, the ranks retained at one step can predict the number of sample columns needed at the next.

Incomplete orthogonalization reduces the number of truncations \cite{Jia1998IGMRES}. Orthogonalizing against at most the $\ell$ most recent basis vectors at each step requires at most $m\ell$ truncations after projection updates in the first $m$ steps. The basis vectors are then generally no longer mutually orthogonal, and the norm of the coordinate residual in classical DGMRES need not equal the transformed residual norm. For GMRES, Nakatsukasa and Tropp \cite{nakatsukasa2024} used incomplete orthogonalization to generate search vectors and a random projection to preserve the norms of candidate residuals approximately. Bucci, Palitta, and Robol \cite{BucciPalittaRobol2025} combined this approach with streaming tensor-train approximation \cite{kressner2023} to develop TT-sGMRES.

We apply randomized sketching to the transformed residual in DGMRES. Let $S\in\mathbb R^{s\times N}$ be a sketching matrix with $s\ll N$, and let $V_k=[v_1,\ldots,v_k]$ collect the search vectors generated by the method in question. The two methods determine the coefficients $y$ in $x_0+V_ky$ by solving the respective problems
\[
 \underbrace{\min_{y\in\mathbb R^k}\nrm{Sr_0-SAV_ky}}_{\text{TT-sGMRES}},
 \qquad
 \underbrace{\min_{y\in\mathbb R^k}\nrm{SA^ar_0-SA^{a+1}V_ky}}_{\text{TT-sDGMRES}} .
\]
The initial search directions are $r_0$ and $A^ar_0$, respectively. If $S$ approximately preserves norms on the span of the candidate transformed residuals, TT-sDGMRES can approximately solve the original least-squares problem in $s$ dimensions without requiring the columns of $V_k$ to be mutually orthogonal.

How should we compute $SA^{a+1}V_k$? The exact Arnoldi relation \cite{Sidi2001} gives $SA^{a+1}V_k$ by successively multiplying $SV_{k+a+1}$ on the right by $a+1$ Hessenberg matrices. TT truncations during basis construction, however, perturb the Arnoldi relation \cite{Dolgov2013TTGMRES,PalittaKuerschner2021}. If the recurrence omits these perturbations, the resulting least-squares residual generally differs from the sketch of the transformed residual. We therefore compute $SA^{a+1}v_j$ directly for each stored $v_j$ by contracting the cores without truncation.

Explicit storage of a dense Gaussian sketch requires $sN$ floating-point numbers. A tensor-train random projection \cite{RakhshanRabusseau2020} can be applied to a TT vector by contracting one core at a time. Cazeaux et al.\ \cite[Definition~3.4 and Theorem~3.6]{CazeauxDupuyFigueroaJustiniano2026} described the orthogonal TTStack construction and established subspace embedding conditions for TTStack with independent Gaussian cores.
The block tensor-train sketch (BTTS) used here has the same core distribution and block normalization as orthogonal TTStack.

Computing the Drazin-inverse solution also requires satisfying the range constraint. TT truncations during both basis construction and reconstruction of the iterate can move the iterate outside $\range(A^a)$. For every $z\in\ker(A^a)$, we have
\[
 A^a[b-A(x+z)]=A^a(b-Ax).
\]
Hence, even if the transformed residual tends to zero, the iterate may retain a nonzero component in the generalized nullspace. Convergence to $x_{\rm D}$ also requires this component to tend to zero.

Our main contributions are as follows.
\begin{enumerate}
 \setlength{\itemsep}{2pt}\setlength{\parskip}{0pt}\setlength{\parsep}{0pt}
\item \textbf{TT-sDGMRES.} We combine incomplete orthogonalization with direct construction of the sketched least-squares problem. Even with a short orthogonalization window, the correction uses all search directions. To reduce the number of expansions of the sampled basis during randomized rounding, we track TT ranks separately for basis construction and iterate reconstruction and use them to predict the initial number of sample columns for each unfolding.
\item \textbf{Subspace embedding.} For a $q$-dimensional subspace independent of the sketch, we use moments of random orthogonal projections to derive two sets of sufficient conditions under which BTTS is a subspace embedding. Let $\eta$ be the allowable failure probability. For fixed tensor order and distortion, the required number of sketch rows grows linearly in $q+\log(1/\eta)$ provided the block rank satisfies a specified lower bound.
\item \textbf{Residual gap and joint upper bound.} Truncating the basis vectors changes the search subspace and hence can change the minimum transformed residual norm. A truncation error $d_m$ in reconstructing the iterate produces a residual gap of exactly $-A^{a+1}d_m$. Under the subspace embedding condition, we establish the joint upper bound \eqref{eq:gap_true} on the true transformed residual norm. It is no larger than either bound obtained from the sketched residual norm or the minimum transformed residual norm in the original space alone.
\item \textbf{Generalized nullspace component and solution error.} We analyze how TT truncation introduces a component in the generalized nullspace. When the nonzero spectrum lies in the open right half-plane, we approximate the spectral projector using the sign function of a shifted matrix \cite[Chapter~5]{HighamFunctions2008}. We bound the error after projection and derive conditions for convergence of the restarted iteration.
\end{enumerate}

Section~\ref{src:H102} introduces the necessary background. Section~\ref{src:H106} presents TT-sDGMRES and the strategies used to accelerate it. Section~\ref{src:H201} analyzes the residual gap and convergence. Section~\ref{src:H208} examines accuracy, computational efficiency, and the range of applicability of the method in numerical experiments. Section~\ref{src:H212} concludes the paper.

\Needspace{8\baselineskip}
\section{Problem formulation and preliminaries}\label{src:H102}

\subsection{Randomized sketching and DGMRES}\label{src:H103}

Let $A\in\mathbb R^{N\times N}$ be singular and let $b\in\mathbb R^N$. The index $a=\ind(A)$ is the least nonnegative integer such that $\rank(A^{a+1})=\rank(A^a)$. The Drazin inverse $X=A^{\rm D}$ is the unique matrix satisfying the following identities (see \cite[Definition~7.2.3 and Theorem~7.2.2]{CampbellMeyer2009} and \cite[section~1]{GreenbaumKyanfarSalemi2018})
\begin{equation}
 AX=XA,\qquad XAX=X,\qquad A^{a+1}X=A^a .
 \tag{2.1}\label{src:E001}
\end{equation}
Since $A\mathcal R=\mathcal R$ for $\mathcal R=\range(A^a)$, $A|_{\mathcal R}$ is invertible. Thus $x_{\rm D}=Xb\in\mathcal R$ uniquely solves $A^{a+1}x=A^ab$ in $\mathcal R$ \cite[p.~102]{Sidi1999}. Choose $x_0\in\mathcal R$ (we use $x_0=0$) and set $r_0=b-Ax_0$ and $\beta=\nrm{A^ar_0}$. If $\beta=0$, then $x_0=x_{\rm D}$. For $\beta>0$, DGMRES chooses a Krylov subspace correction that minimizes the transformed residual norm \cite{Sidi2001},
\begin{align}
 x_k &=x_0+V_ky_k,\qquad V_k=[v_1,\ldots,v_k], \tag{2.2}\label{src:E015}\\
 \range(V_k)&=\mathcal K_k(A,A^ar_0)=\Span\{A^ar_0,\ldots,A^{a+k-1}r_0\}\subseteq\mathcal R, \tag{2.3}\label{src:E005}\\
 y_k&\in\argmin_{y\in\mathbb R^k}\nrm{A^ar_0-A^{a+1}V_ky}. \tag{2.4}\label{src:E016}
\end{align}
In exact arithmetic before breakdown, full Arnoldi orthogonalization \cite{Saad2003,SaadSchultz1986} with $v_1=A^ar_0/\beta$ gives an orthonormal basis. Applying \eqref{src:E017} repeatedly yields the DGMRES reduction \cite{Sidi2001,ZhouWei2010}
\begin{align}
 AV_j&=V_{j+1}\overline H_j,\qquad \overline H_j\in\mathbb R^{(j+1)\times j},\tag{2.5}\label{src:E017}\\
 A^{a+1}V_k&=V_{k+a+1}\widehat H_{k,a},\qquad \widehat H_{k,a}=\overline H_{k+a}\cdots\overline H_k,\tag{2.6}\label{src:E018}\\
 y_k&\in\argmin_{y\in\mathbb R^k}\nrm{\beta e_1-\widehat H_{k,a}y},\tag{2.7}\label{src:E019}
\end{align}
where $e_1$ is the first coordinate vector. The reduction to \eqref{src:E019} uses $V_{k+a+1}^TV_{k+a+1}=I$.

We orthogonalize against at most the $\ell$ most recent basis vectors \cite[Algorithm~6.6]{Saad2003}. In exact arithmetic without truncation, \eqref{src:E017} and \eqref{src:E018} still hold with zeros outside the window. Adapting the coordinate least-squares problem of IGMRES \cite[Algorithm~2]{Jia1998IGMRES} to DGMRES gives the first relation below. The second gives the transformed residual norm in the original space.
\begin{align}
 \widetilde y_k&\in\argmin_{y\in\mathbb R^k}\nrm{\widehat H_{k,a}y-\beta e_1},\tag{2.8}\label{src:E020}\\
 \nrm{A^a\bigl(b-A(x_0+V_ky)\bigr)}&=\nrm{V_{k+a+1}\bigl(\beta e_1-\widehat H_{k,a}y\bigr)}.\tag{2.9}\label{src:E021}
\end{align}
If the columns of $V_{k+a+1}$ are not mutually orthogonal, a solution of \eqref{src:E020} need not minimize the norm in \eqref{src:E021}.

Write $g=A^ar_0$ and $B_k=A^{a+1}V_k$. All candidate transformed residuals $g-B_ky$ belong to $\mathcal U_k=\Span\{g,A^{a+1}v_1,\ldots,A^{a+1}v_k\}$, a subspace of dimension at most $k+1$. For fixed $x_0$, draw a sketching matrix $S\in\mathbb R^{s\times N}$, $s\ll N$, independently of the basis construction. We state the embedding condition of Nakatsukasa and Tropp \cite{nakatsukasa2024} in terms of squared norms. If
\begin{equation}
 (1-\delta)\nrm{u}^2\le\nrm{Su}^2\le(1+\delta)\nrm{u}^2,\qquad u\in\mathcal U_k,\quad 0<\delta<1,
 \tag{2.10}\label{src:E022}
\end{equation}
then $\nrm{S(g-B_ky)}$ approximates $\nrm{g-B_ky}$ for every $y$. Premultiplication of $B_k$ and $g$ by $S$ reduces the coefficient matrix from $N\times k$ to $s\times k$ while retaining $k$ unknowns in $y\in\mathbb R^k$. The sketched problem and its minimum-norm solution are
\begin{align}
 f&=Sg,\quad W_k=SB_k\in\mathbb R^{s\times k},\quad
 \widehat y_k\in\argmin_{y\in\mathbb R^k}\nrm{f-W_ky},\quad
 \widehat x_k=x_0+V_k\widehat y_k, \tag{2.11}\label{src:E023}\\
\widehat y_k&=W_k^\dagger f\qquad\text{(minimum-norm solution)}. \tag{2.12}\label{src:E024}
\end{align}
Here $\dagger$ denotes the Moore--Penrose inverse \cite[Definition~1.1.3]{CampbellMeyer2009}. Equation~\eqref{src:E024} applies the pseudoinverse formula in \cite[eq.~(2.9)]{BucciPalittaRobol2025} to the transformed residual. We solve by QR or singular value decomposition (SVD). If $A^ab\ne0$, we redraw $S$ until $SA^ab\ne0$ and keep it fixed for the cycle.

\begin{ttalgorithm}{2.1}{sDGMRES}{src:H415}
\ttfield{Input.}{$A,b,\ a=\ind(A),\ x_0\in\range(A^a),\ 1\le\ell\le m,\ S\in\mathbb R^{s\times N},\ \mathrm{tol}>0$}
\ttfield{Output.}{$\widehat x_k$}
\ttstep{0}{\textbf{if} $A^ab=0$ \textbf{then return} $0$}
\ttstep{0}{$g\gets A^a(b-Ax_0),\quad \beta\gets\nrm{g}$\qquad\textbf{if} $\beta=0$ \textbf{then return} $x_0$}
\ttstep{0}{$v_1\gets g/\beta,\quad V_1\gets[v_1],\quad W_0\gets[\,],\quad f\gets Sg,\quad d_b\gets\nrm{SA^ab}$}
\ttstep{0}{\textbf{for} $k=1,\ldots,m$ \textbf{do}}
\ttstep{1}{$w\gets Av_k,\quad W_k\gets[W_{k-1},\,SA^aw],\quad \widehat y_k\gets W_k^\dagger f$}
\ttstep{1}{\textbf{if} $\nrm{f-W_k\widehat y_k}\le\mathrm{tol}\,d_b\ \lor\ k=m$ \textbf{then break}}
\ttstep{1}{\textbf{for} $i=\max\{1,k-\ell+1\},\ldots,k$ \textbf{do}}
\ttstep{2}{$h_{i,k}\gets v_i^Tw,\quad w\gets w-h_{i,k}v_i$}
\ttstep{1}{$h_{k+1,k}\gets\nrm{w}$\qquad\textbf{if} $h_{k+1,k}=0$ \textbf{then break}}
\ttstep{1}{$v_{k+1}\gets w/h_{k+1,k},\quad V_{k+1}\gets[V_k,v_{k+1}]$}
\ttstep{0}{$\widehat x_k\gets x_0+V_k\widehat y_k$\qquad\textbf{return} $\widehat x_k$}
\end{ttalgorithm}

\subsection{Tensor-train representation and basic operations}\label{src:H104}

Let $d\ge2$ and $N=\prod_{\mu=1}^d n_\mu$. Reshaping $v\in\mathbb R^N$ into a tensor $\mathcal V$ of order $d$ gives $\|\mathcal V\|_F=\nrm{v}$. A tensor train represents $\mathcal V$ by $d$ third-order cores $G^{(\mu)}\in\mathbb R^{r_{\mu-1}\times n_\mu\times r_\mu}$, where $r_0=r_d=1$. With $G_\mu[i]=G^{(\mu)}(:,i,:)$ and $\alpha_0=\alpha_d=1$, each entry is given by \cite{Oseledets2011}
\begin{align}
\mathcal V(i_1,\ldots,i_d)
 &=\sum_{\alpha_1=1}^{r_1}\cdots\sum_{\alpha_{d-1}=1}^{r_{d-1}}
   \prod_{\mu=1}^d G^{(\mu)}(\alpha_{\mu-1},i_\mu,\alpha_\mu)
   \tag{2.13}\label{src:E003}\\
 &=G_1[i_1]\cdots G_d[i_d]. \tag{2.14}\label{src:E027}
\end{align}
The dimension $r_\mu$ of the index shared by adjacent cores is the $\mu$th TT rank of this representation. The cores store a total of $\sum_{\mu=1}^d n_\mu r_{\mu-1}r_\mu$ numbers \cite[p.~166]{CoulaudGiraudIannacito2024}. Grouping the first $\mu$ indices into a row index and the remaining indices into a column index gives the unfolding $\mathcal V_{\langle\mu\rangle}$. For a nonzero tensor, the smallest possible $\mu$th TT rank is $\rank(\mathcal V_{\langle\mu\rangle})$ \cite[Theorem~2.1]{Oseledets2011}.

\ifcompactlayout\Needspace{5\baselineskip}\fi
\exphead{TT-SVD.} Starting with $M_1=\mathcal V_{\langle1\rangle}$, compute successive truncated SVDs $M_\mu=U_\mu\Sigma_\mu Z_\mu^T+E_\mu$. Reshape the $r_\mu$ retained left singular vectors into the core $G^{(\mu)}$ and reshape $\Sigma_\mu Z_\mu^T$ for the next step. The remaining factor at step $d-1$ forms the last core. If $\|E_\mu\|_F\le\varepsilon\|\mathcal V\|_F/\sqrt{d-1}$ at every step, the resulting tensor satisfies $\|\mathcal V-\widehat{\mathcal V}\|_F\le\varepsilon\|\mathcal V\|_F$ \cite[Theorem~2.2 and Algorithm~1]{Oseledets2011}.

\exphead{Matrix--vector products, addition, and inner products.} Let the TT matrix (matrix product operator, MPO) $\mathcal A$ have core slices $A_\mu(i,j)\in\mathbb R^{h_{\mu-1}\times h_\mu}$, with $h_0=h_d=1$. The product $\mathcal A v$ has core slices $T_\mu[i]=\sum_{j=1}^{n_\mu}A_\mu(i,j)\otimes G_\mu[j]$ and internal dimensions $h_\mu r_\mu$ \cite[section~4]{Oseledets2011}, where $\otimes$ denotes the Kronecker product. Suppose $u$ has core slices $U_\mu[i]$ and internal dimensions $p_\mu$. To form $\alpha u+\beta v$, scale the first cores by $\alpha$ and $\beta$, respectively, and concatenate them horizontally. Combine the intermediate slices in block diagonal form and stack the last slices vertically. The internal dimensions are $p_\mu+r_\mu$ \cite[section~4]{Oseledets2011}. Inner products and norms are computed by the successive core contractions
\[
\begin{aligned} F_0&=[1], & F_\mu&=\sum_{i=1}^{n_\mu}U_\mu[i]^T F_{\mu-1}G_\mu[i],\\
\langle u,v\rangle&=F_d(1,1), & \nrm{v}&=\sqrt{\langle v,v\rangle}.\end{aligned}
\]

\exphead{TT truncation.} For $\widehat v=\Round(v,\varepsilon)$, the target accuracy is $\nrm{v-\widehat v}\le\varepsilon\nrm{v}$.
Classical TT rounding uses right-to-left QR factorizations followed by left-to-right truncated SVDs \cite[Algorithm~2]{Oseledets2011}. In Algorithm~\ref{src:H301}, $\Round$ uses adaptive randomized sampling \cite{daas2026}. We add at most $p$ columns per expansion. We form the columns of $W_k$ and evaluate the true transformed residual by TT contractions without truncation.

\begin{ttalgorithm}{2.2}{TT-DGMRES with randomized sketching (TT-sDGMRES)}{src:H301}
\ttfield{Input.}{$\mathcal A,b,\ a=\ind(\mathcal A),\ x_0\in\range(\mathcal A^a),\ 1\le\ell\le m,\ S\in\mathbb R^{s\times N},\ s\ge m+1,$\ifcompactlayout\ \else\newline\fi$\mathrm{tol}>0,\ \varepsilon_b,\varepsilon_x\in(0,1),\ p\ge1$}
\ttfield{Output.}{$\widehat x_k$ in TT format}
\ttstep{0}{\textbf{if} $\mathcal A^ab=0$ \textbf{then return} $0$}
\ttstep{0}{$g\gets\mathcal A^a(b-\mathcal A x_0),\quad\beta\gets\|g\|_F$\qquad\textbf{if} $\beta=0$ \textbf{then return} $x_0$}
\ttstep{0}{$v_1\gets g/\beta,\quad V_1\gets[v_1],\quad W_0\gets[\,],\quad f\gets Sg,\quad d_b\gets\nrm{S\mathcal A^ab}$}
\ttstep{0}{\textbf{for} $k=1,\ldots,m$ \textbf{do}}
\ttstep{1}{$t\gets\mathcal A v_k,\quad W_k\gets[W_{k-1},\,S\mathcal A^at]$}
\ttstep{1}{$w\gets\Round(t,\varepsilon_b)$}
\ttstep{1}{\textbf{for} $i=\max\{1,k-\ell+1\},\ldots,k$ \textbf{do}}
\ttstep{2}{$h_{i,k}\gets\langle v_i,w\rangle_F,\quad w\gets\Round(w-h_{i,k}v_i,\varepsilon_b)$}
\ttstep{1}{$h_{k+1,k}\gets\|w\|_F,\quad y_k\gets W_k^\dagger f$}
\ttstep{1}{\textbf{if} $\nrm{f-W_ky_k}\le\mathrm{tol}\,d_b\ \lor\ h_{k+1,k}=0\ \lor\ k=m$ \textbf{then break}}
\ttstep{1}{$v_{k+1}\gets w/h_{k+1,k},\quad V_{k+1}\gets[V_k,v_{k+1}]$}
\ttstep{0}{$x^{(0)}\gets x_0$}
\ttstep{0}{\textbf{for} $i=1,\ldots,k$ \textbf{do}}
\ttstep{1}{$x^{(i)}\gets\Round\!\left(x^{(i-1)}+(y_k)_iv_i,\varepsilon_x\right)$\ttnote{round after each update}}
\ttstep{0}{$\widehat x_k\gets x^{(k)}$\qquad\textbf{return} $\widehat x_k$}
\end{ttalgorithm}

\section{Accelerating TT-sDGMRES}\label{src:H106}

TT-sDGMRES uses incomplete orthogonalization to reduce the number of TT truncations during Krylov basis construction and structured sketches to estimate the transformed residual norm.

\subsection{Efficient Krylov basis construction by incomplete orthogonalization}\label{src:H428}\label{src:H319}

Our TT-DGMRES baseline uses full DGMRES orthogonalization \cite{Sidi2001} with the truncation schedule of \cite[Algorithm~2.2]{BucciPalittaRobol2025}. We round $\mathcal A v_j$ and round again after each projection update against $v_1,\ldots,v_j$.

Table~\ref{tab:baseline} reports mean times over three single-threaded runs for the six-dimensional Neumann--Poisson problem with 12 grid points per dimension, $x_0=0$, and $a=1$. After 12 Arnoldi steps, we form the correction from the first 11 basis vectors. We use deterministic TT-SVD truncation with $\varepsilon_b=\varepsilon_x=10^{-8}$.

\begin{table}[!htbp]\centering\caption{Time spent in the first 12 Arnoldi steps of TT-DGMRES and in the remaining operations.}\label{tab:baseline}
\small
\setlength{\tabcolsep}{3pt}\renewcommand{\arraystretch}{1.07}
\begin{tabular*}{.98\linewidth}{@{\extracolsep{\fill}}lrr@{}}\toprule
Operation & Mean time (s) & Share (\%)\\\midrule
TT truncation after projection updates & 0.528 & 47.0\\
Inner products and projection updates & 0.200 & 17.8\\
TT truncation after matrix--vector products & 0.091 & 8.1\\
Other Arnoldi operations & 0.086 & 7.7\\
Operations outside Arnoldi & 0.218 & 19.4\\
Total & 1.123 & 100.0\\\bottomrule
\end{tabular*}
\end{table}

\Needspace{5\baselineskip}
Inner products, projection updates, and the ensuing TT truncations account for $64.8\%$ of the total solution time in Table~\ref{tab:baseline}. Truncations after projection updates are the most expensive operation. We therefore use a short orthogonalization window \cite{Jia1998IGMRES,nakatsukasa2024}.

At step $k$, we orthogonalize against only the $\min(k,\ell)$ most recent basis vectors, indexed by $J_k=\{\max(1,k-\ell+1),\ldots,k\}$. Over the 12 steps in Table~\ref{tab:baseline}, the number of projections and the number of subsequent TT truncations are both given by
\[
 N_\ell=\sum_{k=1}^{12}\min(k,\ell),\qquad N_1=12,\quad N_{12}=78.
\]
For $\ell=1$, each step removes only the component along $v_k$. Rounding $\mathcal A v_k$ and then rounding the result of the projection update gives
\begin{equation}
\begin{aligned}
 u_k&=\Round(\mathcal A v_k,\varepsilon_b),\qquad h_{k,k}=\langle v_k,u_k\rangle_F,\\
 w_k&=\Round(u_k-h_{k,k}v_k,\varepsilon_b),\qquad
 v_{k+1}=w_k/\|w_k\|_F\quad(w_k\ne0).
\end{aligned}
\tag{3.1}\label{src:E370}
\end{equation}
The least-squares problem still uses all $k$ search vectors. If $w_k=0$, we reconstruct the iterate from the coefficients already computed and terminate.

\exphead{Effect of incomplete orthogonalization on the residual norm.} In exact arithmetic without TT truncation, setting the projection coefficients outside the window to zero preserves the relation $\mathcal A V_j=V_{j+1}\overline H_j$. If the Arnoldi process completes $k+a$ steps, \eqref{src:E018} gives
\[
 \mathcal A^a[b-\mathcal A(x_0+V_ky)]
 =V_{k+a+1}\bigl(\beta e_1-\widehat H_{k,a}y\bigr),\qquad
 \widehat H_{k,a}=\overline H_{k+a}\cdots\overline H_k .
\]
Classical DGMRES uses $V_{k+a+1}^TV_{k+a+1}=I$ to reduce the norm of the left-hand side to $\|\beta e_1-\widehat H_{k,a}y\|_2$ \cite[eq.~(4.9)]{Sidi2001}. With incomplete orthogonalization, \eqref{src:E018} still holds, but a new basis vector is generally not orthogonal to the vectors outside the window. Multiplication by $V_{k+a+1}$ can therefore change the norm.

\exphead{Effect of TT truncation on the Arnoldi relation.} Palitta and K\"urschner \cite[eq.~(3.12)]{PalittaKuerschner2021} track truncation in multiplication and orthogonalization for low-rank matrix iterates. We define the Arnoldi defect by setting $h_{j+1,j}=\|w_j\|_F$ and $F_j=\mathcal A V_j-V_{j+1}\overline H_j$. For our window $\ell=1$, \eqref{src:E370} gives two contributions to column $j$ of $F_j$,
\[
 F_j(:,j)=\mathcal A v_j-h_{j,j}v_j-w_j
 =(\mathcal A v_j-u_j)+(u_j-h_{j,j}v_j-w_j).
\]
For example, suppose that $a=1$ and that the Arnoldi process has completed $k+1$ steps. Then
\[
\begin{aligned}
 \mathcal A^2 V_k
 &=\mathcal A(V_{k+1}\overline H_k+F_k)\\
 &=(V_{k+2}\overline H_{k+1}+F_{k+1})\overline H_k+\mathcal A F_k\\
 &=V_{k+2}\overline H_{k+1}\overline H_k+F_{k+1}\overline H_k+\mathcal A F_k .
\end{aligned}
\]
After premultiplication by $S$, the difference between $S\mathcal A^2V_k$ and the recursively constructed matrix $SV_{k+2}\overline H_{k+1}\overline H_k$ is $S(F_{k+1}\overline H_k+\mathcal A F_k)$.

\exphead{Direct construction of the coefficient matrix.} For each stored $v_i$, we compute column $i$ of $W_k$ by TT contractions without truncation. For every $y\in\mathbb R^k$, we have
\[
\begin{aligned}
 f&=S\mathcal A^a(b-\mathcal A x_0),\qquad W_k=[S\mathcal A^{a+1}v_1,\ldots,S\mathcal A^{a+1}v_k],\\
 f-W_ky&=S\mathcal A^a[b-\mathcal A(x_0+V_ky)]=S r_a(y).
\end{aligned}
\]
Thus $f-W_ky$ is the sketch of the transformed residual $r_a(y)$ before reconstruction, even for a nonorthogonal basis. When $a=1$, computing $S\mathcal A^2V_k$ directly accounts for the perturbation $S(F_{k+1}\overline H_k+\mathcal A F_k)$ omitted by the recursive construction.

Let $y_k\in\argmin_y\|f-W_ky\|_2$. If $S$ satisfies \eqref{src:E022} on the span of all $r_a(y)$, Theorem~4.1 gives
\[
 \|r_a(y_k)\|_F\le\frac{1}{\sqrt{1-\delta^2}}\min_{y\in\mathbb R^k}\|r_a(y)\|_F .
\]

\subsection{Structured random sketches and implementation of TT-sDGMRES}\label{src:H310}\label{sec:accelerated-tt-sdgmres}

\begin{figure}[!htbp]\centering
\includegraphics[width=\plotwidth]{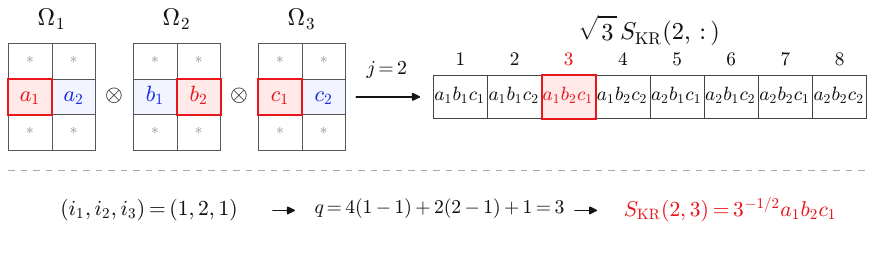}
\caption{Rowwise construction of the KRP sketch for $d=s=3$ and $n_\mu=2$. Row 2 is the Kronecker product of the second rows of the three factors divided by $\sqrt{3}$. The entries $a_1,b_2,c_1$ outlined in red correspond to the multi-index $(1,2,1)$, i.e., column 3.}\label{fig:row-kr}\end{figure}

\exphead{Rowwise Khatri--Rao product (KRP) sketch.} Let $N=\prod_{\mu=1}^d n_\mu$, and let all entries of $\Omega_\mu\in\mathbb R^{s\times n_\mu}$, $\mu=1,\ldots,d$, be independent standard normal random variables. Each row of the sketch is the Kronecker product of the corresponding rows of the factors, scaled by $1/\sqrt{s}$ \cite[section~3.1]{BucciPalittaRobol2025} (Figure~\ref{fig:row-kr}). The $j$th row is

\begin{equation}
S_{\rm KR}(j,:)=\frac{1}{\sqrt{s}}\,
 \Omega_1(j,:)\otimes\cdots\otimes\Omega_d(j,:),\qquad 1\le j\le s .
\tag{3.2}\label{src:QKRRow}
\end{equation}

\begin{figure}[!htbp]\centering
\includegraphics[width=\plotwidth]{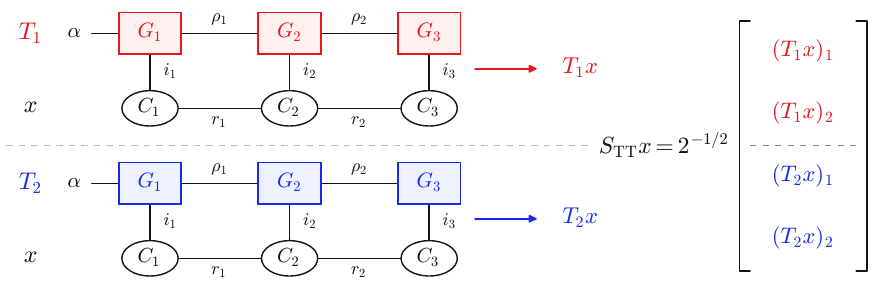}
\caption{Block contractions in BTTS for $d=3$ and $P=R=2$. The red and blue rectangles represent the cores $G_\mu^{(1)}$ and $G_\mu^{(2)}$ of two independent blocks. Block superscripts are omitted. Each block contracts with the cores $C_\mu$ of the same input $x$, leaving the leftmost index $\alpha=1,2$ free.}\label{fig:btts}\end{figure}

\exphead{Block tensor-train sketch (BTTS).}
Let $P$ be the number of blocks and $R$ the output dimension of each block, with $1\le R\le N$. We call $R$ the block rank. It also bounds the internal dimensions of the cores. We determine these dimensions from right to left by
\[
 \rho_d=1,\qquad D_\mu=n_\mu\rho_\mu,\qquad
 \rho_{\mu-1}=\min\{R,D_\mu\},\quad \mu=d,\ldots,1.
\]
Thus $\rho_0=R$. Independently for each block $b=1,\ldots,P$ and each position $\mu$, draw a standard Gaussian matrix
$Z_\mu^{(b)}\in\mathbb R^{D_\mu\times\rho_{\mu-1}}$ and compute its thin QR factorization
\[
 Z_\mu^{(b)}=Q_\mu^{(b)}R_\mu^{(b)},\qquad
 (Q_\mu^{(b)})^TQ_\mu^{(b)}=I_{\rho_{\mu-1}},\qquad
 (R_\mu^{(b)})_{jj}>0.
\]
Reshape $\sqrt{D_\mu/\rho_{\mu-1}}\,(Q_\mu^{(b)})^T$ into a core $G_\mu^{(b)}$ of size
$\rho_{\mu-1}\times n_\mu\times\rho_\mu$. Multiplying the $i_\mu$th slices of successive cores gives a column of $T_b\in\mathbb R^{R\times N}$,
\begin{equation}
 T_b(:,i_1,\ldots,i_d)=G_1^{(b)}[i_1]\cdots G_d^{(b)}[i_d].
 \tag{3.3}\label{src:E341}
\end{equation}
Apply each block to the same vector $x$, stack the results, and divide by $\sqrt P$ to obtain a sketch of dimension $s=PR$ (Figure~\ref{fig:btts}),
\begin{equation}
 S_{\rm TT}x=\frac{1}{\sqrt P}\begin{bmatrix}T_1x\\ \vdots\\ T_Px\end{bmatrix},
 \qquad \nrm{S_{\rm TT}x}^2=\frac1P\sum_{b=1}^P\nrm{T_bx}^2 .
 \tag{3.4}\label{src:E340}
\end{equation}

\exphead{Subspace embedding.} Let $\mathcal U\subseteq\mathbb R^N$ be a $q$-dimensional subspace independent of $S$, where $q\ge1$, and let $\range(Q)=\mathcal U$ with $Q^TQ=I_q$. Given $0<\delta,\eta<1$, we require the following equivalent conditions to hold with probability at least $1-\eta$,
\begin{equation}
 (1-\delta)\nrm{u}^2\le \nrm{Su}^2\le (1+\delta)\nrm{u}^2
 \quad(\forall u\in\mathcal U)
 \quad\Longleftrightarrow\quad
 \nrm{Q^TS^TSQ-I_q}\le\delta .
 \tag{3.5}\label{src:QTTIsometry}
\end{equation}
For \eqref{src:QKRRow} with all $n_\mu\ge2$, apply \cite[Theorem~1.3]{BerettaMusco2026} to the factors $\Omega_\mu^T$ with norm distortion $\delta/3$ and failure probability $\eta$. Since $(1\pm\delta/3)^2\in[1-\delta,1+\delta]$, it suffices to take
\begin{equation}
 s\ge C^d\,\frac q{\delta^2}
       \left[\log\!\left(\frac{3q}{\delta\eta}\right)\right]^{d+1},
\qquad C\ \text{an absolute constant}.
 \tag{3.6}\label{src:QKRCondition}
\end{equation}

\begin{theorem}[Subspace embedding by BTTS]\label{thm:btts}
Let $S=S_{\rm TT}$ be constructed as in \eqref{src:E341}--\eqref{src:E340}, with $PR\ge q$. Let
$h=\#\{\mu:\rho_{\mu-1}<D_\mu\}$ count the cores that reduce the dimension. If $h=0$, then $S$ preserves the norm of every vector. If $h>0$, either of the following conditions suffices for \eqref{src:QTTIsometry} to hold with probability at least $1-\eta$,
\begin{align}
 P&\ge\frac{q(q+1)}{2\eta\delta^2}
 \left[\prod_{\mu=1}^d
 \frac{D_\mu(\rho_{\mu-1}+2)}{\rho_{\mu-1}(D_\mu+2)}-1\right],
 \tag{3.7a}\label{src:QTTEmbed}\\
R&\ge 2h(p-1),\qquad PR\ge\frac{8\mathrm e^2 h(p-1)}{\delta^2},\notag\\
&\hspace{2em}p=2\left\lceil q\log 9+\log(1/\eta)\right\rceil .\tag{3.7b}\label{eq:btts-embedding-high}
\end{align}
Condition \eqref{src:QTTEmbed} applies to any block rank. In \eqref{eq:btts-embedding-high}, $h\le d$. For fixed $d$ and $\delta$, the required number of sketch rows grows linearly in $q+\log(1/\eta)$.\end{theorem}

\begin{proof} Fix a unit vector $u$ and a block $b$. Contract the cores from right to left, with $u_d=u$ and $u_0=T_bu$. Reshape $u_\mu$ into a matrix $X_\mu$ with row index $(i_\mu,\alpha_\mu)$ and column index $(i_1,\ldots,i_{\mu-1})$. Then
\[
 X_\mu=[x_1,\ldots,x_{n_1\cdots n_{\mu-1}}],\qquad
 u_{\mu-1}=\sqrt{\frac{D_\mu}{\rho_{\mu-1}}}\,(Q_\mu^{(b)})^T X_\mu,\qquad
 \|X_\mu\|_F=\|u_\mu\|_F .
\]
Conditional on the cores to the right, $X_\mu$ is independent of $Q_\mu^{(b)}$. Write $D=D_\mu$ and $r=\rho_{\mu-1}$. By rotational invariance of the Gaussian matrix, for each fixed unit vector $z\in\mathbb R^D$ we have
\[
 \frac Dr\nrm{(Q_\mu^{(b)})^Tz}^2
 \ \stackrel{\rm d}{=}\ B_\mu
 :=\frac Dr\,\frac{\sum_{i=1}^r g_i^2}{\sum_{i=1}^D g_i^2},
\qquad g_i\ \stackrel{\rm iid}{\sim}\ \mathcal N(0,1).
\]
If $r=D$, then $B_\mu=1$. If $r<D$, then $r=R$ and the ratio of sums in the preceding display has the
$\mathrm{Beta}(r/2,(D-r)/2)$ distribution. In either case,
\[
 \mathbb E B_\mu=1,\qquad
 \mathbb E B_\mu^2=\frac{D(r+2)}{r(D+2)} .
\]
Let $\mathbb E_\mu$ denote expectation over core $\mu$ alone, and let $x_j$ run over the nonzero columns of $X_\mu$. Applying Jensen's inequality to an arbitrary convex function $\varphi$ with weights $\nrm{x_j}^2/\|X_\mu\|_F^2$ gives
\[
\begin{aligned}
 \mathbb E_\mu\varphi(\|u_{\mu-1}\|_F^2)
 &=\mathbb E_\mu\varphi\!\left(
 \sum_j\frac{\nrm{x_j}^2}{\|X_\mu\|_F^2}\,
 \|X_\mu\|_F^2\,\frac Dr
 \frac{\nrm{(Q_\mu^{(b)})^Tx_j}^2}{\nrm{x_j}^2}\right)\\
 &\le \sum_j\frac{\nrm{x_j}^2}{\|X_\mu\|_F^2}\,
 \mathbb E\varphi(\|X_\mu\|_F^2 B_\mu)
 =\mathbb E\varphi(\|u_\mu\|_F^2B_\mu).
\end{aligned}
\]
If $X_\mu=0$, both sides equal $\varphi(0)$. Take the $B_\mu$ to be mutually independent. Since $t\mapsto\varphi(ct)$ is convex for $c\ge0$, applying the inequality successively to each core gives
\[
 \mathbb E\varphi(\nrm{T_bu}^2)\le
 \mathbb E\varphi\!\left(\prod_{\mu=1}^d B_\mu\right).
\]
Equality holds for linear functions. If $h=0$, each core acts as an orthogonal transformation and the result follows immediately.

\smallskip\noindent\emph{Bound for arbitrary block rank.}
Taking $\varphi(t)=t$ and $\varphi(t)=t^2$ in turn and using independence of the blocks and \eqref{src:E340}, we obtain
\[
 \mathbb E\nrm{Su}^2=1,\qquad
 \mathbb E(\nrm{Su}^2-1)^2
 =\frac1P\operatorname{Var}(\nrm{T_1u}^2)
 \le\frac1P\left[\prod_{\mu=1}^d
 \frac{D_\mu(\rho_{\mu-1}+2)}{\rho_{\mu-1}(D_\mu+2)}-1\right].
\]
Let $H=Q^TS^TSQ-I_q$ and let $z\in\mathbb R^q$ be uniformly distributed on the unit sphere, independently of $S$.
Order the eigenvalues $\lambda_i$ of $H$ by nonincreasing absolute value. Since $\mathbb E_z z_i^4=3/[q(q+2)]$ and
$\mathbb E_z z_i^2z_j^2=1/[q(q+2)]$ for $i\ne j$, we have
\[
 q(q+2)\mathbb E_z(z^THz)^2
 =2\sum_{i=1}^q\lambda_i^2+\Big(\sum_{i=1}^q\lambda_i\Big)^2
 \ge\frac{2(q+2)}{q+1}\lambda_1^2 .
\]
The last inequality follows from Cauchy--Schwarz,
\[
 \lambda_1^2=\Big(\operatorname{tr} H-\sum_{i=2}^q\lambda_i\Big)^2
 \le\frac{q+1}{2}\Big[(\operatorname{tr} H)^2+2\sum_{i=2}^q\lambda_i^2\Big].
\]
Taking $u=Qz$ and using $\nrm{H}=|\lambda_1|$, we obtain from Markov's inequality
\[
 \mathbb P\{\nrm{H}>\delta\}
 \le\frac{\mathbb E\nrm{H}^2}{\delta^2}
 \le\frac{q(q+1)}{2\delta^2}\,\mathbb E_{S,z}(\nrm{SQz}^2-1)^2
 \le\eta
\quad\text{under \eqref{src:QTTEmbed}}.
\]

\smallskip\noindent\emph{Higher moment bound.}
For each dimension-reducing core, let $W_\mu=D^{-1}\sum_{i=1}^Dg_i^2$. The length and direction of a Gaussian vector are independent, so
\[
 \mathbb E[B_\mu W_\mu\mid B_\mu]=B_\mu,\qquad
 B_\mu W_\mu=\frac1R\sum_{i=1}^R g_i^2\sim\frac{\chi_R^2}{R}.
\]
Let $\xi_{bj}\sim\chi_R^2/R$ be mutually independent and set $Y_b=\prod_{j=1}^h\xi_{bj}$.
Holding the other blocks fixed, we see that $\big(P^{-1}\sum_b\nrm{T_bu}^2-1\big)^p$ is convex in each $\nrm{T_bu}^2$ because $p$ is even. Applying the preceding bound to each block in turn and then using conditional Jensen's inequality with respect to $W_\mu$ gives
\[
 \mathbb E(\nrm{Su}^2-1)^p
 \le \mathbb E\left[\frac1P\sum_{b=1}^P(Y_b-1)\right]^p,\qquad
 \mathbb E Y_b^k=\left[\prod_{j=1}^k
 \left(1+\frac{2(j-1)}R\right)\right]^h .
\]
Expanding the central moment on the right gives
\[
 \mathbb E\left[\frac1P\sum_{b=1}^P(Y_b-1)\right]^p
 =\frac{1}{P^p}\sum_{b_1,\ldots,b_p=1}^P
 \mathbb E\prod_{j=1}^p(Y_{b_j}-1).
\]
Fix the block indices $b_1,\ldots,b_p$.
By the moment formula and independence across blocks, for every $J\subseteq\{1,\ldots,p\}$ we have
\[\begin{aligned}
 \mathbb E\prod_{j\in J}Y_{b_j}
&=\prod_{j\in J}\left(1+\frac2R
\sum_{\substack{i\in J\\i<j}}\mathbf 1_{\{b_i=b_j\}}\right)^h,\\
 \mathbb E\prod_{j=1}^p(Y_{b_j}-1)
&=\sum_J(-1)^{p-|J|}\mathbb E\prod_{j\in J}Y_{b_j}.
\end{aligned}\]
Regard $1,\ldots,p$ as vertices. For each $j\in J$, the first product contains $h$ identical factors. Selecting $1$ in a factor adds no edge. Selecting $2/R$ adds an edge from $j$ to some $i<j$ in the same block. If $L$ is the set of endpoints of all edges in a term, its coefficient in the second sum is
$\sum_{J\supseteq L}(-1)^{p-|J|}=\mathbf 1_{\{|L|=p\}}$.
Thus each surviving term contains at least $p/2$ edges and has at most $p/2$ connected components. All vertices in a connected component have the same block index, so at most $P^{p/2}$ assignments of block indices are possible.

Multiply the weight of each edge by $t\ge1$ and restore the terms with isolated vertices. This gives
\[
\begin{aligned}
 \mathbb E\left[\frac1P\sum_{b=1}^P(Y_b-1)\right]^p
 &\le \frac{P^{p/2}}{P^p t^{p/2}}\prod_{j=1}^p
 \left(1+\frac{2t(j-1)}R\right)^h\\
 &\le (Pt)^{-p/2}\exp\!\left(\frac{htp(p-1)}R\right).
\end{aligned}
\]
Under \eqref{eq:btts-embedding-high} we may take $t=R/[2h(p-1)]\ge1$, whence
\[
 \mathbb E(\nrm{Su}^2-1)^p\le
 \left(\frac{2\mathrm e h(p-1)}{PR}\right)^{p/2}.
\]
Let $\mathcal N$ be a maximal $1/4$-separated subset of the unit sphere in $\mathbb R^q$. The open balls of radius $1/8$ centered at these points are disjoint and lie in the ball of radius $9/8$. Thus $|\mathcal N|\le9^q$.
For any unit vector $z$, choose $w\in\mathcal N$ with $\nrm{z-w}\le1/4$. Then
\[
 |z^THz-w^THw|\le 2\nrm{H}\nrm{z-w}\le\tfrac12\nrm{H},\qquad
 \nrm{H}\le 2\max_{w\in\mathcal N}|w^THw|.
\]
Applying Markov's inequality to $u=Qw$ and taking a union bound yields
\[
 \mathbb P\{\nrm{H}>\delta\}
 \le 9^q\left(\frac{8\mathrm e h(p-1)}{PR\delta^2}\right)^{p/2}
\le 9^q\mathrm e^{-p/2}\le\eta .
\]\end{proof}

\exphead{Embedding the transformed residual subspace.}
Suppose that each cycle generates at most $m$ search vectors, and set $g=\mathcal A^a(b-\mathcal A x_0)$. Fix the initial iterate, the random samples used for basis construction, the candidate indices, and the auxiliary sketch $\Theta$. Draw the primary sketch $S$ independently. Assume that the sampling sequence for the basis does not depend on the number of reconstructions. If we disregard early termination and time limits for the moment, both $V_j$ and its column count $j$ are independent of $S$. For all $k\le j$ and $y\in\mathbb R^k$,
\[\begin{gathered}
 g-\mathcal A^{a+1}V_ky\in\mathcal U_k\subseteq\mathcal U_j
=\Span\{g,\mathcal A^{a+1}v_1,\ldots,\mathcal A^{a+1}v_j\},\\
 \qquad \dim\mathcal U_j\le j+1\le m+1 .
\end{gathered}\]
Take $q=\min\{m+1,N\}$. Extend $\mathcal U_j$ to a $q$-dimensional subspace independent of $S$ and choose $R,P$ according to Theorem~\ref{thm:btts}. With probability at least $1-\eta$, we have, simultaneously for all $k\le j$ and $y\in\mathbb R^k$,
\[
 (1-\delta)\|g-\mathcal A^{a+1}V_ky\|_F^2
 \le\nrm{Sg-S\mathcal A^{a+1}V_ky}^2
 \le(1+\delta)\|g-\mathcal A^{a+1}V_ky\|_F^2 .
\]
The inequalities therefore also hold at a stopping step determined by $S$. We draw a fresh independent sketch at each restart. If, conditional on the outcomes of all preceding cycles, the failure probability in cycle $j$ is at most $\eta_j$, the probability that the embedding condition holds in all of the first $p$ cycles is at least $1-\sum_{j=0}^{p-1}\eta_j$.
\exphead{Auxiliary sketch and selection of directions.} We adapt the \emph{sketch $+$ select pinv} rule of G\"uttel and Simunec \cite[section~2]{GuttelSimunec2024}. We draw $\Theta$ independently of $S$, resample if $\Theta g=0$, and set $v_1=g/\nrm{\Theta g}$. On our candidate set $C_k$, we compute $h_{C_k}=(\Theta V_{C_k})^\dagger\Theta\mathcal A v_k$. Let $J_k$ index the retained coefficients of largest magnitude. The TT update is
\[
 w=\Round\!\left(\mathcal A v_k-\sum_{i\in J_k}h_i v_i,\varepsilon_b\right),\qquad
 v_{k+1}=w/\|\Theta w\|_2\quad(\|\Theta w\|_2>0).
\]
If $\Theta w=0$, the iteration terminates. The primary least-squares problem still uses all $k$ search vectors.

\exphead{Direct construction with preconditioning.}
All examples with a left preconditioner $\mathcal P$ in section~\ref{sec:highdim-twenty} have $a=1$ and $x_0=0$. We normalize $\mathcal P\mathcal A\mathcal P b$ to obtain the first basis vector. We replace $\mathcal A v_k$ by $\mathcal P\mathcal A v_k$ in orthogonalization and direction selection, while forming the least-squares problem with the original operator,
\[
 W_k=[S\mathcal A^2v_1,\ldots,S\mathcal A^2v_k],\qquad
 y_k\in\argmin_y\|S\mathcal A b-W_ky\|_2 .
\]
We check $\|\mathcal A(b-\mathcal A\widehat x_k)\|_F/\|\mathcal A b\|_F$ after reconstructing $\widehat x_k$.

Algorithm~\ref{alg:accelerated-tt-sdgmres} applies the columnwise sketching procedure of TT-sGMRES \cite[Algorithm~3.3]{BucciPalittaRobol2025} to the transformed residual of DGMRES \cite[eq.~(3.1)]{Sidi2001}. It keeps $S$ fixed within each cycle, rounds only once after combining all correction terms, and checks both the sketched residual and the true transformed residual. In particular,
\begin{equation}
\begin{aligned}
 g&=\mathcal A^a(b-\mathcal A x_0),\qquad
 W_k=[S\mathcal A^{a+1}v_1,\ldots,S\mathcal A^{a+1}v_k]\in\mathbb R^{s\times k},\\
 y_k&\in\argmin_{y\in\mathbb R^k}\|Sg-W_ky\|_2,\qquad
 \widehat x_k=\Round\!\left(x_0+\sum_{i=1}^k(y_k)_iv_i,\varepsilon_x\right).
\end{aligned}
\tag{3.8}\label{eq:accelerated-direct-ls}
\end{equation}
Here $\mathcal C$ is a prescribed set of steps at which to check the residual, $t_{\rm run}$ is the cumulative solution time, and $T$ is the time limit. The defaults are $\mathcal C=\varnothing$ and $T=\infty$.

\begin{ttalgorithm}{3.1}{Accelerated TT-sDGMRES}{alg:accelerated-tt-sdgmres}
\ttfield{Input.}{$\mathcal A,b,x_0,a,m,\ell,S,\mathrm{tol},\varepsilon_b,\varepsilon_x,\mathcal C,T$}
\ttfield{Output.}{$(\widehat x_k,k,\mathrm{ok})$, $\mathrm{ok}=1$ if both tests pass.\ttnote{Optional final projection by Algorithm~\ref{alg:final-projection}}}
\ttstep{0}{\textbf{if} $\mathcal A^ab=0$ \textbf{then return} $(0,0,1)$}
\ttstep{0}{$g\gets\mathcal A^a(b-\mathcal A x_0),\quad\beta\gets\|g\|_F$\qquad\textbf{if} $\beta\le\mathrm{tol}\,\|\mathcal A^ab\|_F$ \textbf{then return} $(x_0,0,1)$}
\ttstep{0}{$v_1\gets g/\beta,\quad V_1\gets[v_1],\quad W_0\gets[\,],\quad f\gets Sg,\quad d_b\gets\nrm{S\mathcal A^ab}$}
\ttstep{0}{\textbf{for} $k=1,\ldots,m$ \textbf{do}}
\ttstep{1}{$W_k\gets[W_{k-1},\,S\mathcal A^{a+1}v_k],\quad y_k\gets W_k^\dagger f,\quad \rho_k\gets\nrm{f-W_ky_k}$\ttnote{no truncation}}
\ttstep{1}{$\widehat x_k\gets\varnothing$\qquad\textbf{if} $k=m\ \lor\ t_{\rm run}\ge T$ \textbf{then break}\ttnote{$\varnothing$ denotes no reconstruction yet}}
\ttstep{1}{\textbf{if} $\rho_k\le\mathrm{tol}\,d_b\ \lor\ k\in\mathcal C$ \textbf{then}}
\ttstep{2}{$\widehat x_k\gets\Round(x_0+V_k y_k,\varepsilon_x),\quad g_k\gets\mathcal A^a(b-\mathcal A\widehat x_k)$\ttnote{round once}}
\ttstep{2}{\textbf{if} $\rho_k\le\mathrm{tol}\,d_b\ \land\ \|g_k\|_F\le\mathrm{tol}\,\|\mathcal A^ab\|_F$ \textbf{then return} $(\widehat x_k,k,1)$}
\ttstep{2}{\textbf{if} $t_{\rm run}\ge T$ \textbf{then break}}
\ttstep{1}{$w\gets\Round(\mathcal A v_k,\varepsilon_b)$}
\ttstep{1}{\textbf{for} $i=\max\{1,k-\ell+1\},\ldots,k$ \textbf{do}}
\ttstep{2}{$h_{i,k}\gets\langle v_i,w\rangle_F,\quad w\gets\Round(w-h_{i,k}v_i,\varepsilon_b)$}
\ttstep{1}{\textbf{if} $\|w\|_F=0\ \lor\ t_{\rm run}\ge T$ \textbf{then break}}
\ttstep{1}{$v_{k+1}\gets w/\|w\|_F,\quad V_{k+1}\gets[V_k,v_{k+1}]$}
\ttstep{0}{\textbf{if} $\widehat x_k=\varnothing$ \textbf{then} $\widehat x_k\gets\Round(x_0+V_ky_k,\varepsilon_x),\quad g_k\gets\mathcal A^a(b-\mathcal A\widehat x_k)$}
\ttstep{0}{$\mathrm{ok}\gets(\rho_k\le\mathrm{tol}\,d_b)\land(\|g_k\|_F\le\mathrm{tol}\,\|\mathcal A^ab\|_F)$\qquad\textbf{return} $(\widehat x_k,k,\mathrm{ok})$}
\end{ttalgorithm}

Algorithm~\ref{alg:hist-rank-width} adapts the KRP error estimator of \cite{daas2026} to $\Round$. Our implementation tracks the TT ranks for basis construction ($\mathrm b$) and iterate reconstruction ($\mathrm x$) separately. For each $M_\mu$, we draw two independent Gaussian Khatri--Rao sampling matrices $\Omega_1,\Omega_2$ with 16 columns each, one for rank estimation and the other for error testing. We compute both $M_\mu\Psi_\mu$ and $M_\mu\Omega_j$ by contracting the cores, without explicitly forming the large unfolding.

\begin{ttalgorithm}{3.2}{Predicting the initial sample size from previous TT ranks}{alg:hist-rank-width}
\ttfield{Input.}{$u=\sum_{i=1}^L\alpha_i u_i,\ \alpha_i\ne0,\ \boldsymbol n=(n_1,\ldots,n_d),\ r_{\max},\ \varepsilon,\ \sigma\in\{\mathrm b,\mathrm x\},\ \mathcal H_\sigma$}
\ttfield{Output.}{$\widehat u,\ (t_\mu^{(0)})_{\mu=1}^{d-1},\ \mathcal H_\sigma[\boldsymbol n]$ or $\mathrm{fail}$\ttnote{$Q_r=Q(:,1{:}r)$}}
\ttstep{0}{$\boldsymbol r^{\rm old}\gets\mathcal H_\sigma[\boldsymbol n],\quad r_0^{\rm new}\gets1,\quad M_1\gets u_{\langle1\rangle}$\ttnote{initially $\boldsymbol r^{\rm old}=\boldsymbol0$}}
\ttstep{0}{\textbf{for} $\mu=1,\ldots,d-1$ \textbf{do}}
\ttstep{1}{$r_\mu^{\max}\gets\min\bigl\{r_{\max},\,\prod_{j=1}^{\mu}n_j,\,\prod_{j=\mu+1}^{d}n_j,\,\sum_{i=1}^{L}r_\mu(u_i)\bigr\}$}
\ttstep{1}{$t_\mu\gets\min\bigl\{r_\mu^{\max},\,\max\{32,\,16\lceil(r_\mu^{\rm old}+16)/16\rceil\}\bigr\}$}
\ttstep{0}{$t_{\max}\gets\max\{16,t_1,\ldots,t_{d-1}\},\quad \Psi_\mu(:,l)\gets\bigotimes_{j=\mu+1}^d\omega_{j,l},$\newline$\omega_{j,l}\overset{\rm ind}{\sim}\mathcal N(0,I_{n_j}),\quad 1\le l\le t_{\max},\quad 1\le\mu<d$}
\ttstep{0}{$\widehat\nu\gets\|M_1\Psi_1\|_F/\sqrt{t_{\max}},\quad t\gets0.5\varepsilon\widehat\nu/\sqrt{d-1}$\ttnote{shared right factors}}
\ttstep{0}{\textbf{for} $\mu=1,\ldots,d-1$ \textbf{do}}
\ttstep{1}{$c_\mu\gets\min\{r_\mu^{\max},n_\mu r_{\mu-1}^{\rm new}\},\quad t_\mu^{(0)}\gets\min\{t_\mu,c_\mu\},\quad w\gets t_\mu^{(0)}$}
\ttstep{1}{$Y\gets M_\mu\Psi_\mu(:,1{:}w),\quad [Q,R]\gets\operatorname{qr}(Y)$\ttnote{thin QR}}
\ttstep{1}{$e_j(h)=\|(I-Q_hQ_h^T)M_\mu\Omega_j\|_F/4,\quad j=1,2,\quad h=1,\ldots,w$}
\ttstep{1}{$r\gets\min\bigl(\{h\in\{1,\ldots,w\}:e_1(h)\le0.45t\}\cup\{w\}\bigr)$}
\ttstep{1}{\textbf{while} $e_2(r)>t\ \land\ r<c_\mu$ \textbf{do}}
\ttstep{2}{$p\gets\min\{32,c_\mu-w\},\quad Y\gets[Y,M_\mu\Omega_{\rm add}],\quad [Q,R]\gets\operatorname{qr}(Y)$\ttnote{$p$ new KRP columns}}
\ttstep{2}{$w\gets w+p,\quad r\gets w$\ttnote{resample $\Omega_2$ to test $Q_w$. No expansion if $p=0$.}}
\ttstep{1}{\textbf{if} $e_2(r)>t\ \land\ c_\mu<r_{\max}$ \textbf{then return} $\mathrm{fail}$\ttnote{at $r=r_{\max}$ keep the rank and record $e_2(r)$}}
\ttstep{1}{$G^{(\mu)}\gets\operatorname{reshape}(Q_r,r_{\mu-1}^{\rm new},n_\mu,r),\quad r_\mu^{\rm new}\gets r,$\newline$M_{\mu+1}\gets\operatorname{reshape}(Q_r^TM_\mu,\,rn_{\mu+1},\,\prod_{j=\mu+2}^dn_j)$}
\ttstep{0}{$G^{(d)}\gets\operatorname{reshape}(M_d,r_{d-1}^{\rm new},n_d,1),\quad \widehat u\gets\operatorname{TT}(G^{(1)},\ldots,G^{(d)})$}
\ttstep{0}{$\mathcal H_\sigma[\boldsymbol n]\gets(r_1^{\rm new},\ldots,r_{d-1}^{\rm new})$\qquad\textbf{return} $\widehat u,\,(t_\mu^{(0)})_{\mu=1}^{d-1},\,\mathcal H_\sigma[\boldsymbol n]$}
\end{ttalgorithm}
If $r=c_\mu<r_{\max}$ and the error test fails, Algorithm~\ref{alg:hist-rank-width} returns $\mathrm{fail}$. Section~\ref{sec:exp-setup} and Appendix~\ref{app:pc-details} describe the deterministic factorizations used in this case.

\FloatBarrier
\section{Residual gap and convergence of TT-sDGMRES}\label{src:H201}

Truncating the Krylov basis vectors changes the search space. Truncating the reconstructed iterate introduces a residual gap. We analyze these two effects separately and derive the joint upper bound~\eqref{eq:gap_true} for the true transformed residual.

\subsection{Residual gap and conditions for convergence}\label{src:GapHead0}\label{src:GapHead64}\label{src:GapHead50}\label{src:GapHead80}
Let $\mathcal A$ have index $a$. Consider a cycle of Algorithm~3.1 that starts from $x_0$ and uses $m$ search directions. We use the Frobenius norm for tensors and the Euclidean norm for sketched vectors. We assume exact arithmetic throughout, apart from TT truncation. Let
\begin{equation}
 r_0=b-\mathcal A x_0,\qquad g=\mathcal A^ar_0\ne0,\qquad
 V_m=[v_1,\ldots,v_m],\qquad V_my=\sum_{i=1}^my_iv_i .
 \tag{4.1}
\end{equation}
Given the truncated basis vectors $v_i$, we use the same sketching matrix $S$ to form the right-hand side $f$ and the coefficient matrix $W_m$ by TT contractions without further truncation. The resulting sketched least-squares problem is
\begin{equation}
 f=Sg,\qquad W_m=[S\mathcal A^{a+1}v_1,\ldots,S\mathcal A^{a+1}v_m],\qquad
 y_m\in\argmin_{y\in\mathbb R^m}\|f-W_my\|_2 .
 \tag{4.2}
\end{equation}
By linearity of $S$, for every $y\in\mathbb R^m$ we have
\begin{equation}
\begin{aligned}
 r_a(y)
 &=\mathcal A^a[b-\mathcal A(x_0+V_my)]
   =\mathcal A^ar_0-\sum_{i=1}^my_i\mathcal A^{a+1}v_i ,\\
 f-W_my
 &=S\mathcal A^ar_0-\sum_{i=1}^my_iS\mathcal A^{a+1}v_i
   =S\bigl(\mathcal A^ar_0-\mathcal A^{a+1}V_my\bigr)=Sr_a(y).
\end{aligned}\tag{4.3}\label{eq:direct-sketch}
\end{equation}
Thus $f-W_my_m$ sketches the transformed residual before reconstruction. Simoncini and Szyld \cite[Corollary~4.2]{SimonciniSzyld2003} bound the residual gap due to inexact products in GMRES. Dolgov \cite{Dolgov2013TTGMRES} studies convergence and tolerance relaxation in TT-GMRES. Here we isolate the change in the transformed residual caused by rounding the reconstructed iterate.

Let $d_m$ denote the TT truncation error incurred in reconstructing the approximate solution. By~\eqref{eq:accelerated-direct-ls},
\begin{equation}
 \widehat x_m=\Round(x_0+V_my_m,\varepsilon_x),\quad
 d_m=\widehat x_m-(x_0+V_my_m),\quad r_m=b-\mathcal A\widehat x_m .
 \tag{4.4}\label{eq:iterate-dm}
\end{equation}
Substituting $\widehat x_m=x_0+V_my_m+d_m$ into the definition of the transformed residual gives
\begin{equation}
\begin{aligned}
 \mathcal A^ar_m-r_a(y_m)
 &=\mathcal A^a\!\left[b-\mathcal A\!\left(x_0+\sum_{i=1}^m(y_m)_iv_i+d_m\right)\right]\\
 &\quad -\left(\mathcal A^ar_0-\sum_{i=1}^m(y_m)_i\mathcal A^{a+1}v_i\right)\\
 &=\bigl(g-\mathcal A^{a+1}V_my_m\bigr)-\mathcal A^{a+1}d_m
   -\bigl(g-\mathcal A^{a+1}V_my_m\bigr)\\
 &=-\mathcal A^{a+1}d_m .
\end{aligned}\tag{4.5}\label{eq:gap_identity}
\end{equation}
Taking Frobenius norms and applying $S$ to both sides of this identity give, respectively,
\begin{equation}
 \begin{gathered}\boxed{\ \|\mathcal A^ar_m-r_a(y_m)\|_F=\|\mathcal A^{a+1}d_m\|_F\ },\\[2pt]
 S\mathcal A^ar_m-(f-W_my_m)=-S\mathcal A^{a+1}d_m .
 \end{gathered}\tag{4.6}\label{eq:gap_bound}
\end{equation}
The direct construction gives $W_m=S\mathcal A^{a+1}V_m$. Neither~\eqref{eq:gap_identity} nor its sketched counterpart requires the columns of $V_m$ to be orthogonal. Expanding the squared norm and applying the reverse triangle inequality yield
\[
\begin{aligned}
 \|\mathcal A^ar_m\|_F^2-\|r_a(y_m)\|_F^2
 &=\|\mathcal A^{a+1}d_m\|_F^2-2\langle r_a(y_m),\mathcal A^{a+1}d_m\rangle_F,\\
 \bigl|\|\mathcal A^ar_m\|_F-\|r_a(y_m)\|_F\bigr|
 &\le\|\mathcal A^{a+1}d_m\|_F .
\end{aligned}
\]

If the relative truncation error in the reconstruction is at most $\varepsilon_x$, the definition of the induced operator norm gives
\begin{equation}
\begin{aligned}
 \|\mathcal A^{a+1}d_m\|_F
 &\le\|\mathcal A^{a+1}\|_{F\to F}\,\|d_m\|_F
 \le\varepsilon_x\|\mathcal A^{a+1}\|_{F\to F}\,\|x_0+V_my_m\|_F,\\
 \|x_0+V_my_m\|_F^2
 &=\|x_0\|_F^2+2\sum_{i=1}^m(y_m)_i\langle x_0,v_i\rangle_F
   +\sum_{i,j=1}^m(y_m)_i(y_m)_j\langle v_i,v_j\rangle_F .
\end{aligned}\tag{4.7}
\end{equation}
Algorithm~2.2 reconstructs the iterate one term at a time. Let $x^{(i)}$ be the tensor obtained after adding term $i$ and truncating, with $x^{(0)}=x_0$ and $x^{(m)}=\widehat x_m$. Summing the individual truncation errors gives
\[
\begin{aligned}
 d_m&=\sum_{i=1}^m\bigl[x^{(i)}-x^{(i-1)}-(y_m)_iv_i\bigr]
     =x^{(m)}-x^{(0)}-\sum_{i=1}^m(y_m)_iv_i,\\
 \|\mathcal A^{a+1}d_m\|_F
 &\le\sum_{i=1}^m\|\mathcal A^{a+1}\bigl[x^{(i)}-x^{(i-1)}-(y_m)_iv_i\bigr]\|_F .
\end{aligned}
\]
Identity~\eqref{eq:gap_bound} holds for both reconstruction procedures. Even when the rank cap prevents the truncation from meeting the tolerance, the actual reconstruction error $d_m$ still determines the residual gap. By~\eqref{eq:gap_identity}, the component of $d_m$ in $\ker(\mathcal A^a)$ contributes nothing to this gap. Section~\ref{sec:final-projection} examines its effect on the solution error.

For a given search space $\range(V_m)$, denote the minimum norms of the sketched and transformed residuals by
\begin{equation}
\begin{aligned}
 \rho_m&=\|f-W_my_m\|_2=\min_{y\in\mathbb R^m}\|Sr_a(y)\|_2,\\
 \tau_m&=\|r_a(y_\star)\|_F=\min_{y\in\mathbb R^m}\|\mathcal A^ar_0-\mathcal A^{a+1}V_my\|_F .
\end{aligned}\tag{4.8}
\end{equation}
Set $\range(V_0)=\{0\}$, take $y_0$ to be the empty vector, and let $\rho_0=\|Sg\|_2$ and $\tau_0=\|g\|_F$. Since all steps use the same $S$ and $\range(V_{k-1})\subseteq\range(V_k)$, least-squares optimality gives, for $1\le k\le m$,
\[
 \rho_k\le\left\|f-W_k\begin{bmatrix}y_{k-1}\\0\end{bmatrix}\right\|_2=\rho_{k-1},
 \qquad \tau_k\le\tau_{k-1}.
\]
Both $\rho_k$ and $\tau_k$ are nonincreasing. Sketch distortion and reconstruction error, however, can cause the norm of the true transformed residual to increase.

Each transformed residual $r_a(y)$ belongs to $\mathcal U_m=\Span\{g,\mathcal A^{a+1}v_1,\ldots,\mathcal A^{a+1}v_m\}$. Following the convention in section~\ref{src:H103}, assume that
\begin{equation}
 (1-\delta)\|u\|_F^2\le\|Su\|_2^2\le(1+\delta)\|u\|_F^2,\qquad
 u\in\mathcal U_m,\quad 0\le\delta<1 .
 \tag{4.9}\label{eq:gap_embedding}
\end{equation}
Adapting the argument of \cite[Fact~2.2]{nakatsukasa2024} to the squared norms in \eqref{eq:gap_embedding}, we use the optimality of $y_m$ and $y_\star$ to obtain
\begin{equation}
 (1-\delta)\tau_m^2\le(1-\delta)\|r_a(y_m)\|_F^2
 \le\rho_m^2\le\|Sr_a(y_\star)\|_2^2\le(1+\delta)\tau_m^2 .
 \tag{4.10}\label{eq:direct-minima}
\end{equation}

\begin{theorem}[Joint upper bound for the true transformed residual]
Suppose the sketching matrix $S$ in Algorithm~3.1 satisfies~\eqref{eq:gap_embedding} on $\mathcal U_m$. If $\tau_m>0$, the transformed residual before reconstruction satisfies
\begin{equation}
 \|r_a(y_m)\|_F^2\le
 \frac{2\rho_m^2-\rho_m^4/\tau_m^2}{1-\delta^2}
 \le\min\left\{\frac{\rho_m^2}{1-\delta},\,\frac{\tau_m^2}{1-\delta^2}\right\}.
 \tag{4.11}\label{eq:gap_joint}
\end{equation}
The reconstructed iterate $\widehat x_m$ satisfies
\begin{equation}
 \boxed{\ \|\mathcal A^a(b-\mathcal A\widehat x_m)\|_F
 \le\sqrt{\frac{2\rho_m^2-\rho_m^4/\tau_m^2}{1-\delta^2}}
       +\|\mathcal A^{a+1}d_m\|_F\ } .
 \tag{4.12}\label{eq:gap_true}
\end{equation}
If $\tau_m=0$, then $r_a(y_m)=0$ and hence $\|\mathcal A^a(b-\mathcal A\widehat x_m)\|_F=\|\mathcal A^{a+1}d_m\|_F$.
\end{theorem}
\begin{proof}
If $\tau_m=0$, then~\eqref{eq:direct-minima} gives $\rho_m=\|r_a(y_m)\|_F=0$, and the conclusion follows from~\eqref{eq:gap_identity}. Suppose now that $\tau_m>0$. Vectorize the tensors in a fixed order and set $B_m=\mathcal A^{a+1}V_m$. The normal equations for the two least-squares problems give
\begin{equation}
\begin{aligned}
 B_m^T r_a(y_\star)&=0,\qquad B_m^TS^TSr_a(y_m)=0,\\
 r_a(y_m)-r_a(y_\star)&=B_m(y_\star-y_m)\in\range(B_m),\\
 \langle r_a(y_m),r_a(y_\star)\rangle_F
 &=\|r_a(y_\star)\|_F^2+\langle B_m(y_\star-y_m),r_a(y_\star)\rangle_F=\tau_m^2,\\
 \langle Sr_a(y_m),Sr_a(y_\star)\rangle
 &=\|Sr_a(y_m)\|_2^2+\langle Sr_a(y_m),SB_m(y_m-y_\star)\rangle=\rho_m^2 .
\end{aligned}\tag{4.13}\label{eq:direct-orth}
\end{equation}
Let the columns of $Q$ form an orthonormal basis for $\mathcal U_m$. From $g=B_my_\star+r_a(y_\star)$ and the normal equations we obtain
\[
 \mathcal U_m=\range(B_m)\oplus\Span\{r_a(y_\star)\},\qquad
 B_m^TQQ^TS^TSr_a(y_m)=B_m^TS^TSr_a(y_m)=0 .
\]
Thus $QQ^TS^TSr_a(y_m)$ is a scalar multiple of $r_a(y_\star)$. By~\eqref{eq:direct-orth},
\begin{equation}
 QQ^TS^TSr_a(y_m)
 =\frac{\langle Sr_a(y_m),Sr_a(y_\star)\rangle}{\|r_a(y_\star)\|_F^2}\,r_a(y_\star)
 =\frac{\rho_m^2}{\tau_m^2}\,r_a(y_\star) .
 \tag{4.14}\label{eq:direct-projected}
\end{equation}
For arbitrary $z$, substitute $u=Qz$ into~\eqref{eq:gap_embedding}. Since $Q^TS^TSQ-I$ is symmetric,
\[
 -\delta\|z\|_2^2\le z^T(Q^TS^TSQ-I)z\le\delta\|z\|_2^2,
 \qquad \|Q^TS^TSQ-I\|_2\le\delta .
\]
Using $QQ^Tr_a(y_m)=r_a(y_m)$ and~\eqref{eq:direct-projected}, we obtain
\begin{equation}
\begin{aligned}
 \left\|r_a(y_m)-\frac{\rho_m^2}{\tau_m^2}r_a(y_\star)\right\|_F
 &=\|Q(I-Q^TS^TSQ)Q^Tr_a(y_m)\|_2\\
 &\le\delta\|Q^Tr_a(y_m)\|_2=\delta\|r_a(y_m)\|_F .
\end{aligned}\tag{4.15}
\end{equation}
Expanding the squared norm on the left and using~\eqref{eq:direct-orth} give
\[
\begin{aligned}
 \left\|r_a(y_m)-\frac{\rho_m^2}{\tau_m^2}r_a(y_\star)\right\|_F^2
 &=\|r_a(y_m)\|_F^2-\frac{2\rho_m^2}{\tau_m^2}\langle r_a(y_m),r_a(y_\star)\rangle_F
     +\frac{\rho_m^4}{\tau_m^4}\|r_a(y_\star)\|_F^2\\
 &=\|r_a(y_m)\|_F^2-2\rho_m^2+\frac{\rho_m^4}{\tau_m^2}
 \le\delta^2\|r_a(y_m)\|_F^2 .
\end{aligned}
\]
Rearranging proves the first inequality in~\eqref{eq:gap_joint}. To compare the joint bound with each of the two other bounds, we take differences and use $\rho_m^2\ge(1-\delta)\tau_m^2$ to obtain
\[
\begin{aligned}
 \frac{\rho_m^2}{1-\delta}-\frac{2\rho_m^2-\rho_m^4/\tau_m^2}{1-\delta^2}
 &=\frac{\rho_m^2}{1-\delta^2}\left(\frac{\rho_m^2}{\tau_m^2}-1+\delta\right)\ge0,\\
 \frac{\tau_m^2}{1-\delta^2}-\frac{2\rho_m^2-\rho_m^4/\tau_m^2}{1-\delta^2}
 &=\frac{(\tau_m^2-\rho_m^2)^2}{(1-\delta^2)\tau_m^2}\ge0 .
\end{aligned}
\]
Finally, the triangle inequality applied to~\eqref{eq:gap_identity} gives
\[
 \|\mathcal A^ar_m\|_F
 =\|r_a(y_m)-\mathcal A^{a+1}d_m\|_F
 \le\|r_a(y_m)\|_F+\|\mathcal A^{a+1}d_m\|_F .
\]
Inserting~\eqref{eq:gap_joint} proves~\eqref{eq:gap_true}.
\end{proof}

\noindent\textbf{Sharpness for prescribed $\rho_m,\tau_m,\delta$.} Consider the two-dimensional problem $\min_y\|S(\tau_1e_2-ye_1)\|_2$, where $\tau_1>0$ and $e_1,e_2$ are the standard basis vectors. Choose
\[
 S^TS=\begin{bmatrix}h&u\\u&2-h\end{bmatrix},\qquad
 1-\delta\le h\le1+\delta,\qquad u=\sqrt{\delta^2-(h-1)^2}.
\]
The eigenvalues of $S^TS$ are $1\pm\delta$. In the original space, $\|\tau_1e_2-ye_1\|_2^2=\tau_1^2+y^2$. In the sketch space,
\[
 \|S(\tau_1e_2-ye_1)\|_2^2
 =hy^2-2u\tau_1y+(2-h)\tau_1^2
 =h(y-u\tau_1/h)^2+(1-\delta^2)\tau_1^2/h .
\]
Hence $y_1=u\tau_1/h$ and $\rho_1^2=(1-\delta^2)\tau_1^2/h$. Evaluating the original residual norm at $y_1$ gives
\[
 \|\tau_1e_2-y_1e_1\|_2^2=\tau_1^2\left(1+\frac{u^2}{h^2}\right)
 =\tau_1^2\left(\frac2h-\frac{1-\delta^2}{h^2}\right)
 =\frac{2\rho_1^2-\rho_1^4/\tau_1^2}{1-\delta^2}.
\]
As $h$ varies over the specified interval, $\rho_1^2/\tau_1^2$ ranges over $[1-\delta,1+\delta]$. Thus, for a general sketched least-squares problem with only $\rho_m,\tau_m,\delta$ prescribed, equality can hold in the first inequality of~\eqref{eq:gap_joint}.

\noindent\textbf{Sketched residual and stopping criterion.} Combining $\sqrt{1-\delta}\,\|r_a(y_m)\|_F\le\rho_m\le\sqrt{1+\delta}\,\|r_a(y_m)\|_F$ with the triangle inequality gives
\begin{equation}
 \frac{\rho_m}{\sqrt{1+\delta}}-\|\mathcal A^{a+1}d_m\|_F
 \le\|\mathcal A^a(b-\mathcal A\widehat x_m)\|_F
 \le\frac{\rho_m}{\sqrt{1-\delta}}+\|\mathcal A^{a+1}d_m\|_F .
 \tag{4.16}\label{eq:gap-posterior}
\end{equation}
In section~\ref{sec:exp-setup} we take $x_0=0$, so that $g=\mathcal A^ab\in\mathcal U_m$. Since $\|Sg\|_2\le\sqrt{1+\delta}\,\|g\|_F$, we have
\begin{equation}
 \frac{\|\mathcal A^a(b-\mathcal A\widehat x_m)\|_F}{\|\mathcal A^ab\|_F}
 \le \sqrt{\frac{1+\delta}{1-\delta}}\,
       \frac{\|S\mathcal A^ab-W_my_m\|_2}{\|S\mathcal A^ab\|_2}
   +\frac{\|\mathcal A^{a+1}d_m\|_F}{\|\mathcal A^ab\|_F}.
 \tag{4.17}
\end{equation}
The quantity $\tau_m$ in~\eqref{eq:gap_true} measures how well the search space approximates the desired correction in the transformed residual norm. When the relative sketched residual meets the tolerance, Algorithm~3.1 reconstructs the iterate and checks the true relative transformed residual. If we draw the BTTS independently as in section~\ref{src:H310} and choose its parameters to satisfy Theorem~3.1, then~\eqref{eq:gap_embedding} and the residual bound in Theorem~4.1 hold simultaneously at all steps of the cycle with probability at least $1-\eta$.

\noindent\textbf{Truncation of the Krylov basis vectors and residual decay.} First consider the Krylov subspace $\mathcal K_m(\mathcal A,g)$ generated without TT truncation. Our $m$ search directions correspond to iteration $m+a$ in Sidi's notation \cite[p.~192, eq.~(3.1)]{Sidi2001}. For arbitrary $c_0,\ldots,c_{m-1}\in\mathbb R$, let
\begin{equation}
\begin{aligned}
 x&=x_0+\sum_{j=0}^{m-1}c_j\mathcal A^jg,\qquad
 p(z)=1-\sum_{j=0}^{m-1}c_jz^{a+1+j},\\
 \mathcal A^a(b-\mathcal A x)
 &=g-\mathcal A^{a+1}\sum_{j=0}^{m-1}c_j\mathcal A^jg
 =\left(I-\sum_{j=0}^{m-1}c_j\mathcal A^{a+1+j}\right)g=p(\mathcal A)g .
\end{aligned}\tag{4.18}\label{eq:direct-polynomial}
\end{equation}
Thus $\deg p\le m+a$, $p(0)=1$, and $p^{(i)}(0)=0$ for $1\le i\le a$ \cite{Sidi1999,Sidi2001}. Conversely, every polynomial satisfying these conditions has the form given in~\eqref{eq:direct-polynomial}.

With TT truncation, the search space is $\range(V_m)$. Let $P_m$ denote the orthogonal projector onto $\range(\mathcal A^{a+1}V_m)$. Choose
\begin{equation}
\begin{aligned}
 y&=(\mathcal A^{a+1}V_m)^\dagger [I-p(\mathcal A)]g ,\\
 \mathcal A^{a+1}V_my&=P_m[I-p(\mathcal A)]g,\qquad
 P_m=(\mathcal A^{a+1}V_m)(\mathcal A^{a+1}V_m)^\dagger,\\
 g-\mathcal A^{a+1}V_my
 &=p(\mathcal A)g+(I-P_m)[I-p(\mathcal A)]g .
\end{aligned}\tag{4.19}\label{eq:proj-Pm}
\end{equation}
The definition of $\tau_m$ and the triangle inequality give
\begin{equation}
\begin{aligned}
 \tau_m&=\|(I-P_m)g\|_F
 \le\|p(\mathcal A)g\|_F+\|(I-P_m)[I-p(\mathcal A)]g\|_F,\\
 \|(I-P_m)[I-p(\mathcal A)]g\|_F
 &=\min_{z\in\mathbb R^m}
   \left\|\mathcal A^{a+1}\left(\sum_{j=0}^{m-1}c_j\mathcal A^jg-V_mz\right)\right\|_F .
\end{aligned}\tag{4.20}\label{eq:direct-distance}
\end{equation}
The second term is the distance from $[I-p(\mathcal A)]g$ to $\range(\mathcal A^{a+1}V_m)$. It vanishes if $\range(V_m)=\mathcal K_m(\mathcal A,g)$. For every admissible polynomial $p$, Theorem~4.1 now gives
\begin{equation}
 \|\mathcal A^ar_m\|_F\le
 \frac{\|p(\mathcal A)g\|_F+\|(I-P_m)[I-p(\mathcal A)]g\|_F}{\sqrt{1-\delta^2}}
 +\|\mathcal A^{a+1}d_m\|_F .
 \tag{4.21}\label{eq:direct-comparison}
\end{equation}

We next bound the second term in~\eqref{eq:direct-distance} in terms of the individual truncation errors. Suppose that $m\ge2$, that $V_{m-1}$ has full column rank, and that $v_1$ is a nonzero multiple of $g$. For $1\le i<m$, let the least-squares residual associated with the best approximation to $\mathcal A v_i$ in $\range(V_{i+1})$ be
\begin{equation}
 e_i^{\rm b}=(I-V_{i+1}V_{i+1}^\dagger)\mathcal A v_i,\qquad
 \|e_i^{\rm b}\|_F=\min_{z\in\mathbb R^{i+1}}\|\mathcal A v_i-V_{i+1}z\|_F .
 \tag{4.22}
\end{equation}
In the short-window variant of Algorithm~3.1, let $u_i$ denote the truncated product $\mathcal A v_i$, $J_i$ the index set of the window, and $w_i$ the search direction before normalization. Since $w_i\in\Span\{v_{i+1}\}$, we can use $\sum_{j\in J_i}h_{j,i}v_j+w_i$ as a candidate approximation to obtain
\begin{equation}
\begin{aligned}
 \|e_i^{\rm b}\|_F
 &\le\left\|\mathcal A v_i-\sum_{j\in J_i}h_{j,i}v_j-w_i\right\|_F\\
 &\le\|\mathcal A v_i-u_i\|_F+
     \left\|u_i-\sum_{j\in J_i}h_{j,i}v_j-w_i\right\|_F .
\end{aligned}\tag{4.23}
\end{equation}
Let $t_{j,i}$ denote the tensor at step $i$ immediately after subtracting $h_{j,i}v_j$ and before truncation. If each relative truncation error is at most $\varepsilon_b$, then
\[
 \|e_i^{\rm b}\|_F\le\|\mathcal A v_i-u_i\|_F+
 \sum_{j\in J_i}\|t_{j,i}-\Round(t_{j,i},\varepsilon_b)\|_F
 \le\varepsilon_b\left(\|\mathcal A v_i\|_F+\sum_{j\in J_i}\|t_{j,i}\|_F\right).
\]
Select applies a single TT truncation to $\mathcal A v_i-\sum_{j\in J_i}h_{j,i}v_j$. If the relative error is at most $\varepsilon_b$, then
\[
 \|e_i^{\rm b}\|_F\le
 \left\|\mathcal A v_i-\sum_{j\in J_i}h_{j,i}v_j-w_i\right\|_F
 \le\varepsilon_b\left\|\mathcal A v_i-\sum_{j\in J_i}h_{j,i}v_j\right\|_F .
\]

Let $E_{m-1}$ collect the vectorized errors $e_i^{\rm b}$. We adapt the orthonormal-basis construction in \cite[eq.~(2.3)]{SimonciniSzyld2003} to our full-column-rank basis. With the sign convention in (4.23),
\begin{equation}
\begin{aligned}
 \Delta\mathcal A&=E_{m-1}V_{m-1}^\dagger,\qquad
 (\Delta\mathcal A)V_{m-1}=E_{m-1}V_{m-1}^\dagger V_{m-1}=E_{m-1},\\
 \|\Delta\mathcal A\|_{F\to F}
 &\le\|E_{m-1}\|_2\,\|V_{m-1}^\dagger\|_2
 \le\frac{\bigl(\sum_{i=1}^{m-1}\|e_i^{\rm b}\|_F^2\bigr)^{1/2}}{\sigma_{\min}(V_{m-1})}.
\end{aligned}\tag{4.24}\label{eq:direct-defect}
\end{equation}
By the definition of $e_i^{\rm b}$, we have $(\mathcal A-\Delta\mathcal A)v_i\in\range(V_{i+1})$. Since the search spaces are nested and $g\in\range(V_1)$, it follows that
\[
\begin{gathered}
 (\mathcal A-\Delta\mathcal A)\range(V_i)\subseteq\range(V_{i+1}),\\
 (\mathcal A-\Delta\mathcal A)^jg\in\range(V_{j+1})\subseteq\range(V_m),\quad 0\le j<m .
\end{gathered}
\]
Hence $(I-P_m)\mathcal A^{a+1}(\mathcal A-\Delta\mathcal A)^jg=0$. Expanding $[I-p(\mathcal A)]g$ in~\eqref{eq:direct-distance} in powers of $\mathcal A$ gives
\begin{equation}
\begin{aligned}
 &(I-P_m)[I-p(\mathcal A)]g\\
 &\quad=(I-P_m)\mathcal A^{a+1}
       \sum_{j=1}^{m-1}c_j\bigl[\mathcal A^j-(\mathcal A-\Delta\mathcal A)^j\bigr]g .
\end{aligned}\tag{4.25}
\end{equation}
For $j\ge1$, the sum telescopes to give
\[
\begin{aligned}
 \sum_{i=0}^{j-1}\mathcal A^{j-1-i}(\Delta\mathcal A)(\mathcal A-\Delta\mathcal A)^i
 &=\sum_{i=0}^{j-1}\left[\mathcal A^{j-i}(\mathcal A-\Delta\mathcal A)^i
             -\mathcal A^{j-1-i}(\mathcal A-\Delta\mathcal A)^{i+1}\right]\\
 &=\mathcal A^j-(\mathcal A-\Delta\mathcal A)^j .
\end{aligned}
\]
Substitution into (4.25) and application of~\eqref{eq:direct-defect} yield
\begin{equation}
\begin{aligned}
 &\|(I-P_m)[I-p(\mathcal A)]g\|_F\\
 &\le\sum_{j=1}^{m-1}|c_j|\sum_{i=0}^{j-1}
   \|(I-P_m)\mathcal A^{a+j-i}(\Delta\mathcal A)(\mathcal A-\Delta\mathcal A)^ig\|_F\\
 &\le\frac{\bigl(\sum_{i=1}^{m-1}\|e_i^{\rm b}\|_F^2\bigr)^{1/2}}{\sigma_{\min}(V_{m-1})}
   \sum_{j=1}^{m-1}|c_j|\sum_{i=0}^{j-1}
   \|(I-P_m)\mathcal A^{a+j-i}\|_{F\to F}\,\|(\mathcal A-\Delta\mathcal A)^ig\|_F .
\end{aligned}\tag{4.26}\label{eq:direct-basis}
\end{equation}
When the search directions are nearly linearly dependent, a small value of $\sigma_{\min}(V_{m-1})$ can make this bound pessimistic. If $V_{m-1}$ is rank deficient, the distance in~\eqref{eq:direct-distance} still measures the approximation error of the search space. This distance vanishes when $m=1$ and $g\in\range(V_1)$.

Combining the polynomial estimate with the sketched residual norm $\rho_m$ in~\eqref{eq:gap_true} sharpens~\eqref{eq:direct-comparison}. For any polynomial $p$ of the form~\eqref{eq:direct-polynomial}, orthogonal projection gives
\[
\begin{aligned}
 (I-P_m)g&=(I-P_m)p(\mathcal A)g+(I-P_m)[I-p(\mathcal A)]g,\\
 \|(I-P_m)p(\mathcal A)g\|_F^2
 &=\|p(\mathcal A)g\|_F^2-\|P_mp(\mathcal A)g\|_F^2 .
\end{aligned}
\]
The triangle inequality, $\tau_m\le\|g\|_F$, and~\eqref{eq:direct-minima} yield
\[
 \tau_m\le\overline\tau_m(p):=\min\bigl\{
 \|g\|_F,\,\frac{\rho_m}{\sqrt{1-\delta}},\,\|(I-P_m)p(\mathcal A)g\|_F+\|(I-P_m)[I-p(\mathcal A)]g\|_F\bigr\}.
\]
Applying the triangle inequality to $(I-P_m)p(\mathcal A)g=(I-P_m)g-(I-P_m)[I-p(\mathcal A)]g$ gives
\[
 0\le\overline\tau_m(p)-\tau_m\le 2\|(I-P_m)[I-p(\mathcal A)]g\|_F .
\]
If $\tau_m>0$, replacing $\tau_m$ by $\overline\tau_m(p)$ in~\eqref{eq:gap_true} increases the numerator under the square root by
\[
 \rho_m^4\left(\frac{1}{\tau_m^2}-\frac{1}{\overline\tau_m(p)^2}\right)\ge0 .
\]
Moreover,
\[
 \overline\tau_m(p)^2-\left(2\rho_m^2-\frac{\rho_m^4}{\overline\tau_m(p)^2}\right)
 =\frac{(\overline\tau_m(p)^2-\rho_m^2)^2}{\overline\tau_m(p)^2}\ge0 .
\]
Consequently,
\begin{equation}
\begin{aligned}
 \|\mathcal A^ar_m\|_F
 &\le \frac{\rho_m}{\sqrt{1-\delta^2}}\,
       \sqrt{2-\frac{\rho_m^2}{\overline\tau_m(p)^2}}+\|\mathcal A^{a+1}d_m\|_F\\
 &\le \frac{\overline\tau_m(p)}{\sqrt{1-\delta^2}}+\|\mathcal A^{a+1}d_m\|_F .
\end{aligned}\tag{4.26a}\label{eq:joint-poly}
\end{equation}
Since $\|(I-P_m)p(\mathcal A)g\|_F\le\|p(\mathcal A)g\|_F$, both upper bounds are at most the right-hand side of~\eqref{eq:direct-comparison}. If $[I-p(\mathcal A)]g\in\range(\mathcal A^{a+1}V_m)$, then $\overline\tau_m(p)=\tau_m$ and the first bound coincides with~\eqref{eq:gap_true}.

To satisfy the constraints on the residual polynomial at the origin, take any nonzero real $\omega$ and set
\begin{equation}
 p(z)=(1-\omega z)^m \sum_{h=0}^{a}\binom{m+h-1}{h}(\omega z)^h .
 \tag{4.27}\label{eq:direct-p}
\end{equation}
Differentiating and using $(h+1)\binom{m+h}{h+1}=(m+h)\binom{m+h-1}{h}$ to collect like powers gives
\[
\begin{aligned}
 p'(z)
 &=\omega(1-\omega z)^{m-1}
 \left[\sum_{h=0}^{a-1}(h+1)\binom{m+h}{h+1}(\omega z)^h
 -\sum_{h=0}^a(m+h)\binom{m+h-1}{h}(\omega z)^h\right]\\
 &=-(m+a)\binom{m+a-1}{a}\omega^{a+1}z^a(1-\omega z)^{m-1}.
\end{aligned}
\]
We expand $(1-\omega z)^{m-1}$ and integrate term by term. Using $p(0)=1$, we obtain
\[
 p(z)=1-\sum_{j=0}^{m-1}
 \underbrace{(-1)^j\frac{m+a}{a+1+j}
 \binom{m+a-1}{a}\binom{m-1}{j}\omega^{a+1+j}}_{c_j}\,z^{a+1+j}.
\]
Hence $p^{(i)}(0)=0$ for $1\le i\le a$.

The identity
$(I-\omega\mathcal A)\mathcal A^av=\mathcal A^a(v-\omega\mathcal A v)$ shows that $\range(\mathcal A^a)$ is invariant under $I-\omega\mathcal A$. Since $\mathcal A^{a+h}r_0\in\range(\mathcal A^a)$, it follows from~\eqref{eq:direct-p} that
\begin{equation}
\begin{aligned}
 \|p(\mathcal A)g\|_F
 &=\left\|\sum_{h=0}^a\binom{m+h-1}{h}\omega^h(I-\omega\mathcal A)^m\mathcal A^{a+h}r_0\right\|_F\\
 &\le\sum_{h=0}^a\binom{m+h-1}{h}|\omega|^h\,
           \|(I-\omega\mathcal A)^m\mathcal A^{a+h}r_0\|_F\\
 &\le\bigl\|(I-\omega\mathcal A)|_{\range(\mathcal A^a)}\bigr\|_{F\to F}^{m}
        \sum_{h=0}^a\binom{m+h-1}{h}|\omega|^h\|\mathcal A^{a+h}r_0\|_F .
\end{aligned}\tag{4.28}\label{eq:poly-majorant}
\end{equation}
\Needspace{13\baselineskip}
\begin{ttcorollary}[Sufficient conditions for convergence of the true transformed residual]
Assume Theorem~4.1 applies and $\|(I-\omega\mathcal A)|_{\range(\mathcal A^a)}\|_{F\to F}<1$. Then the polynomial $p$ in~\eqref{eq:direct-p} gives the bound
\begin{equation}
\begin{aligned}
 &\|\mathcal A^a(b-\mathcal A\widehat x_m)\|_F\\
 &\le\frac{\bigl\|(I-\omega\mathcal A)|_{\range(\mathcal A^a)}\bigr\|_{F\to F}^{m}}{\sqrt{1-\delta^2}}
     \sum_{h=0}^a\binom{m+h-1}{h}|\omega|^h\|\mathcal A^{a+h}r_0\|_F\\
 &\quad+\frac{\|(I-P_m)[I-p(\mathcal A)]\mathcal A^ar_0\|_F}{\sqrt{1-\delta^2}}
       +\|\mathcal A^{a+1}d_m\|_F .
\end{aligned}\tag{4.29}\label{eq:gap_decay}
\end{equation}
If the embedding distortion is bounded uniformly by $\delta<1$ at every step, the first term in~\eqref{eq:gap_decay} decays at the rate
\[
 O\!\left(m^a\bigl\|(I-\omega\mathcal A)|_{\range(\mathcal A^a)}\bigr\|_{F\to F}^{m}\right).
\]
If the second and third terms also tend to zero, then $\|\mathcal A^a(b-\mathcal A\widehat x_m)\|_F\to0$.
\end{ttcorollary}
\begin{proof}
Substituting~\eqref{eq:poly-majorant} into~\eqref{eq:direct-comparison} gives~\eqref{eq:gap_decay}. For $0\le h\le a$,
\[
 \binom{m+h-1}{h}=\prod_{j=1}^{h}\left(1+\frac{m-1}{j}\right)\le m^h\le m^a .
\]
For fixed $a,\omega,r_0$, the sum in the first term is at most $m^a\sum_{h=0}^a|\omega|^h\|\mathcal A^{a+h}r_0\|_F$. The result follows from the contraction hypothesis.
\end{proof}

Bound~\eqref{eq:gap_true} estimates the residual norm at the current iteration. In~\eqref{eq:gap_decay}, the contraction determines the decay of the first term. The other two terms depend on the approximation error of the search space and the reconstruction error, respectively.

Suppose the restriction $\mathcal A|_{\range(\mathcal A^a)}$ is self-adjoint and positive definite. Choose an orthonormal eigenbasis $\{u_i\}$ for $\range(\mathcal A^a)$ with corresponding eigenvalues $\lambda_i>0$. Since $g\in\range(\mathcal A^a)$,
\[
 g=\sum_i\langle g,u_i\rangle_F u_i,\qquad
 \|p(\mathcal A)g\|_F^2=\sum_i|p(\lambda_i)|^2|\langle g,u_i\rangle_F|^2 .
\]
For the Neumann--Poisson problem, $A$ is symmetric positive semidefinite and $a=1$. Denote its smallest positive eigenvalue by $\lambda_{\min}^+(A)$. We choose
\[
\begin{aligned}
 \omega&=\frac{2}{\lambda_{\max}(A)+\lambda_{\min}^+(A)},\\
 \bigl\|(I-\omega A)|_{\range(A)}\bigr\|_2
 &=\max_{\lambda_i>0}|1-\omega\lambda_i|
 =\frac{\lambda_{\max}(A)-\lambda_{\min}^+(A)}{\lambda_{\max}(A)+\lambda_{\min}^+(A)}.
\end{aligned}
\]
Vectorize $u_i,r_0,d_m$. Since $p(z)=(1-\omega z)^m(1+m\omega z)$, we obtain
\begin{equation}
\begin{aligned}
 p(A)Ar_0&=\sum_{\lambda_i>0}(1-\omega\lambda_i)^m(1+m\omega\lambda_i)\lambda_i(u_i^Tr_0)u_i,\\
 \|p(A)Ar_0\|_2^2
 &=\sum_{\lambda_i>0}|1-\omega\lambda_i|^{2m}(1+m\omega\lambda_i)^2\lambda_i^2|u_i^Tr_0|^2,\\
 \|A^2d_m\|_2^2&=\sum_{\lambda_i>0}\lambda_i^4|u_i^Td_m|^2 .
\end{aligned}\tag{4.30}\label{eq:neumann-weights}
\end{equation}
Substituting~\eqref{eq:neumann-weights} into~\eqref{eq:direct-comparison} yields
\begin{equation}
\begin{aligned}
 \|A(b-A\widehat x_m)\|_2
 &\le\left(\frac{\sum_{\lambda_i>0}|1-\omega\lambda_i|^{2m}(1+m\omega\lambda_i)^2
                 \lambda_i^2|u_i^Tr_0|^2}{1-\delta^2}\right)^{1/2}\\
 &\quad+\frac{\|(I-P_m)[I-(I-\omega A)^m(I+m\omega A)]Ar_0\|_2}{\sqrt{1-\delta^2}}\\
 &\quad+\left(\sum_{\lambda_i>0}\lambda_i^4|u_i^Td_m|^2\right)^{1/2}.
\end{aligned}\tag{4.31}\label{eq:neumann-bound}
\end{equation}
For the same $p$, both bounds in~\eqref{eq:joint-poly} are at most the right-hand side of~\eqref{eq:neumann-bound}, which in turn is bounded by the right-hand side of~\eqref{eq:gap_decay}. The expansion in~\eqref{eq:neumann-weights} shows that the constant component of the error has no effect on the transformed residual.

\subsection{Generalized nullspace projection and solution error}\label{sec:final-projection}

Let $\mathcal R=\range(\mathcal A^a)$. Since $\mathcal A\mathcal R=\mathcal R$, the restriction $\mathcal A|_{\mathcal R}$ is invertible. We therefore have the direct sum decomposition \cite[p.~192]{Sidi2001}
\begin{equation}
 \begin{gathered}\mathbb R^{n_1\times\cdots\times n_d}=\mathcal R\oplus\ker(\mathcal A^a),\quad
 x=(I-\Pi_0)x+\Pi_0x,\\
 (I-\Pi_0)x\in\mathcal R,\quad \Pi_0x\in\ker(\mathcal A^a).
 \end{gathered}\tag{4.32}\label{eq:null-split}
\end{equation}
Here $\Pi_0$ is the spectral projector along $\mathcal R$ onto the generalized nullspace $\ker(\mathcal A^a)$ \cite[sections~1.2 and~2]{AgaevChebotarev2002}. In general, the two subspaces are not orthogonal. Both are invariant under $\mathcal A$, so $\Pi_0\mathcal A=\mathcal A\Pi_0$. For every $z\in\ker(\mathcal A^a)$,
\begin{equation}
 \mathcal A^a[b-\mathcal A(x+z)]
 =\mathcal A^a(b-\mathcal A x)-\mathcal A^{a+1}z
 =\mathcal A^a(b-\mathcal A x).
 \tag{4.33}\label{eq:null-blind}
\end{equation}
Thus $x_{\rm D}+z$ has zero transformed residual, yet its distance from the Drazin-inverse solution is $\|z\|_F$.

Without truncation, the DGMRES corrections belong to $\mathcal R$, so $\Pi_0x_i=\Pi_0x_0$ \cite[Theorem~3.1 and section~6]{Sidi2001}. In Algorithm~3.1, $v_1\parallel g$ implies $\Pi_0v_1=0$. In the notation of (4.23), if $w_i\ne0$, summing the truncation errors at step $i$ gives
\begin{equation}
\begin{aligned}
 w_i-\mathcal A v_i+\sum_{j\in J_i}h_{j,i}v_j
 &=u_i-\mathcal A v_i+\sum_{j\in J_i}\bigl[\Round(t_{j,i},\varepsilon_b)-t_{j,i}\bigr],\\
 \|w_i\|_F\Pi_0v_{i+1}
 &=\mathcal A\Pi_0v_i-\sum_{j\in J_i}h_{j,i}\Pi_0v_j\\
 &\quad+\Pi_0(u_i-\mathcal A v_i)
       +\sum_{j\in J_i}\Pi_0\bigl[\Round(t_{j,i},\varepsilon_b)-t_{j,i}\bigr].
\end{aligned}\tag{4.34}\label{eq:null-basis}
\end{equation}
TT truncation can therefore result in $\Pi_0v_{i+1}\ne0$. Applying the spectral projector $\Pi_0$ to both sides of \eqref{eq:iterate-dm} gives
\begin{equation}
 \boxed{\ \Pi_0\widehat x_m
 =\Pi_0x_0+\sum_{i=1}^{m}(y_m)_i\Pi_0v_i+\Pi_0d_m\ } .
 \tag{4.35}\label{eq:null-reconstruction}
\end{equation}
The three terms are the generalized nullspace components of the initial guess, the linear combination of search directions, and the reconstruction error, respectively. At restart, $\Pi_0x_0$ inherits the generalized nullspace component of the last iterate of the preceding cycle.
For Select, let $t_i=\mathcal A v_i-\sum_{j\in J_i}h_{j,i}v_j$ and $w_i=\Round(t_i,\varepsilon_b)$. If $\Theta w_i\ne0$, the second identity in~\eqref{eq:null-basis} becomes
\[
 \|\Theta w_i\|_2\Pi_0v_{i+1}
 =\mathcal A\Pi_0v_i-\sum_{j\in J_i}h_{j,i}\Pi_0v_j+\Pi_0(w_i-t_i).
\]

\noindent\textbf{Shifted sign function projection (SSFP).} Suppose $\mathcal R\ne\{0\}$ and all nonzero eigenvalues lie in the open right half-plane. Choose $0<\sigma<\min_{\lambda\in\operatorname{spec}(\mathcal A)\setminus\{0\}}\operatorname{Re}\lambda$.
The matrix sign function of $\mathcal A-\sigma I$ acts as $I$ on $\mathcal R$ and as $-I$ on $\ker(\mathcal A^a)$ \cite[eq.~(5.1) and Theorem~5.1(e)]{HighamFunctions2008}. Hence
\begin{equation}
\begin{aligned}
 \tfrac12[I+\operatorname{sign}(\mathcal A-\sigma I)]&=I-\Pi_0,\\
 x_m^{\rm c}=(I-\Pi_0)\widehat x_m&\in\mathcal R,\qquad
 \mathcal A^a(b-\mathcal A x_m^{\rm c})=\mathcal A^a r_m .
\end{aligned}\tag{4.36}\label{eq:null-correction}
\end{equation}
We apply the Arnoldi approximation for $f(A)x$ \cite[eq.~(19)]{BlochFrommerLangWettig2007} to \eqref{eq:null-correction}, using TT-Arnoldi with starting tensor $\widehat x_m$.
\par
\begin{ttalgorithm}{4.1}{Shifted sign function projection (SSFP)}{alg:final-projection}
\ttfield{Input.}{$\mathcal A,b,a,\widehat x_m,S,\mathrm{tol},\ \sigma>0,\ q_{\max}\ge1,\ \varepsilon_{\rm p}>0$\ttnote{$S$ from the last cycle}}
\ttfield{Output.}{$(x_m^{\rm SSFP},\mathrm{ok})$ or $\mathrm{fail}$\ttnote{$\mathrm{ok}$ flags success in both tests. $\varepsilon_{\rm mach}$ is machine precision.}}
\ttstep{0}{$\gamma\gets\|\widehat x_m\|_F,\quad x_m^{\rm SSFP}\gets0$}
\ttstep{0}{\textbf{if} $\gamma>0$ \textbf{then}}
\ttstep{1}{$u_1\gets\widehat x_m/\gamma,\quad H\gets0_{(q_{\max}+1)\times q_{\max}}$}
\ttstep{1}{\textbf{for} $j=1,\ldots,q_{\max}$ \textbf{do}}
\ttstep{2}{$U_j\gets[u_1,\ldots,u_j],\quad w\gets\mathcal A u_j,\quad q\gets j,\quad \delta_j\gets10^{-13}\max\{\|w\|_F,10^{-30}\}$}
\ttstep{2}{\textbf{for} $p=1,2$ \textbf{do}}
\ttstep{3}{$c\gets(\langle u_i,w\rangle_F)_{i=1}^j,\quad H(1{:}j,j)\gets H(1{:}j,j)+c,\quad w\gets\Round(w-U_jc,\varepsilon_{\rm p})$}
\ttstep{2}{$H(j+1,j)\gets\|w\|_F$\qquad\textbf{if} $H(j+1,j)\le\delta_j\ \lor\ j=q_{\max}$ \textbf{then break}}
\ttstep{2}{$u_{j+1}\gets w/H(j+1,j)$}
\ttstep{1}{$H_q\gets H(1{:}q,1{:}q),\quad B\gets H_q-\sigma I_q$}
\ttstep{1}{\textbf{if} $\min_{\lambda\in\operatorname{spec}(B)}|\operatorname{Re}\lambda|\le100\,\varepsilon_{\rm mach}\max\{1,\nrm{B}\}$ \textbf{then return} $\mathrm{fail}$}
\ttstep{1}{$D\gets\operatorname{sign}(B)$\qquad\textbf{if} $D\notin\mathbb R^{q\times q}\ \lor\ \|D^2-I_q\|_F>10^{-8}$ \textbf{then return} $\mathrm{fail}$}
\ttstep{1}{$x_m^{\rm SSFP}\gets\Round\!\left(\tfrac{\gamma}{2}U_q(I_q+D)e_1,\varepsilon_{\rm p}\right)$}
\ttstep{0}{$g_{\rm out}\gets\mathcal A^a(b-\mathcal A x_m^{\rm SSFP})$}
\ttstep{0}{$\mathrm{ok}\gets(\|g_{\rm out}\|_F\le\mathrm{tol}\,\|\mathcal A^ab\|_F)\land(\nrm{Sg_{\rm out}}\le\mathrm{tol}\,\nrm{S\mathcal A^ab})$\qquad\textbf{return} $(x_m^{\rm SSFP},\mathrm{ok})$}
\end{ttalgorithm}

The sign function need only be evaluated on a matrix of order $q$. Denote the projection error by $e_m^{\rm SSFP}=x_m^{\rm SSFP}-x_m^{\rm c}$. By~\eqref{eq:null-correction},
\[
 \mathcal A^a(b-\mathcal A x_m^{\rm SSFP})
 =\mathcal A^a r_m-\mathcal A^{a+1}e_m^{\rm SSFP}.
\]
\FloatBarrier
\begin{theorem}[Solution error bounds after shifted sign function projection]
Suppose the spectral separation condition above holds and Algorithm~4.1 returns an approximate solution $x_m^{\rm SSFP}$. Then
\begin{equation}
\begin{aligned}
 \frac{\|\mathcal A^ar_m\|_F}{\sigma_{\max}(\mathcal A^{a+1}|_{\mathcal R})}
 -\|e_m^{\rm SSFP}\|_F
 &\le \|x_m^{\rm SSFP}-x_{\rm D}\|_F\\
 &\le \frac{\|\mathcal A^ar_m\|_F}{\sigma_{\min}(\mathcal A^{a+1}|_{\mathcal R})}
 +\|e_m^{\rm SSFP}\|_F .
\end{aligned}\tag{4.37}\label{eq:null-two-sided}
\end{equation}
If the sketching matrix $S$ satisfies~\eqref{eq:gap_embedding} and $\tau_m>0$, then
\begin{equation}
 \boxed{\begin{aligned} \|x_m^{\rm SSFP}-x_{\rm D}\|_F &
 \le\frac{1}{\sigma_{\min}(\mathcal A^{a+1}|_{\mathcal R})}
 \sqrt{\frac{2\rho_m^2-\rho_m^4/\tau_m^2}{1-\delta^2}}
 \\ &\quad +\|(I-\Pi_0)d_m+e_m^{\rm SSFP}\|_F\end{aligned}} .
 \tag{4.38}\label{eq:null-joint}
\end{equation}
If $\tau_m=0$ and the embedding condition holds, then $x_m^{\rm SSFP}-x_{\rm D}=(I-\Pi_0)d_m+e_m^{\rm SSFP}$.
\end{theorem}
\begin{proof}
By $\mathcal A^{a+1}x_{\rm D}=\mathcal A^ab$ and~\eqref{eq:null-correction},
\[
 x_m^{\rm c}-x_{\rm D}\in\mathcal R,\qquad
 \mathcal A^{a+1}(x_m^{\rm c}-x_{\rm D})=-\mathcal A^ar_m .
\]
Using the extreme singular values of the restriction $\mathcal A^{a+1}|_{\mathcal R}$ as in \cite[eqs.~(6.1)--(6.2)]{Sidi1999}, we obtain
\[
 \sigma_{\min}(\mathcal A^{a+1}|_{\mathcal R})\|x_m^{\rm c}-x_{\rm D}\|_F
 \le \|\mathcal A^ar_m\|_F
 \le \sigma_{\max}(\mathcal A^{a+1}|_{\mathcal R})\|x_m^{\rm c}-x_{\rm D}\|_F .
\]
The reverse triangle inequality $\big|\|x_m^{\rm SSFP}-x_{\rm D}\|_F-\|x_m^{\rm c}-x_{\rm D}\|_F\big|\le\|e_m^{\rm SSFP}\|_F$ now yields~\eqref{eq:null-two-sided}.
Substituting~\eqref{eq:gap_identity} and using $\mathcal A^{a+1}\Pi_0=0$, we obtain
\begin{equation}
\begin{aligned}
 x_m^{\rm SSFP}-x_{\rm D}
 &=-\bigl(\mathcal A^{a+1}|_{\mathcal R}\bigr)^{-1}
      [r_a(y_m)-\mathcal A^{a+1}(I-\Pi_0)d_m]+e_m^{\rm SSFP}\\
 &=-\bigl(\mathcal A^{a+1}|_{\mathcal R}\bigr)^{-1}r_a(y_m)
     +(I-\Pi_0)d_m+e_m^{\rm SSFP}.
\end{aligned}\tag{4.39}\label{eq:null-error}
\end{equation}
We take norms and apply~\eqref{eq:gap_joint} to obtain~\eqref{eq:null-joint}. When $\tau_m=0$, Theorem~4.1 gives $r_a(y_m)=0$.
\end{proof}

For a sequence of approximations $\{\widehat x_m\}$ to the solution of a fixed system, the bound~\eqref{eq:null-two-sided} and the direct sum decomposition imply
\begin{equation}
\begin{aligned}
 \text{If }\|e_m^{\rm SSFP}\|_F\to0,\quad
 x_m^{\rm SSFP}\to x_{\rm D}
 &\iff \|\mathcal A^ar_m\|_F\to0,\\
 \widehat x_m\to x_{\rm D}
 &\iff\|\mathcal A^ar_m\|_F\to0\ \text{and}\ \|\Pi_0\widehat x_m\|_F\to0 .
\end{aligned}\tag{4.40}\label{eq:null-iff}
\end{equation}
The second equivalence follows directly from the decomposition $\widehat x_m-x_{\rm D}=x_m^{\rm c}-x_{\rm D}+\Pi_0\widehat x_m$.
If every eigenvalue of $H_q$ satisfies $\operatorname{Re}\lambda>\sigma$, then $\operatorname{sign}(H_q-\sigma I_q)=I_q$. In this case, Algorithm~4.1 leaves the iterate unchanged before the final truncation, since $\gamma U_qe_1=\widehat x_m$.

\noindent\textbf{Convergence after restarting.} Each cycle starts from the preceding cycle's last iterate \cite[section~6]{Sidi2001}. Cycle $j$ ($j\ge0$) takes $x^{(j)}$ to $x^{(j+1)}$. Let $g=g^{(j)}=\mathcal A^a(b-\mathcal A x^{(j)})\ne0$ denote the initial transformed residual for this cycle and $d^{(j)}$ the reconstruction error. Suppose that the cycle uses $m\ge1$ search directions and let $P_m$ be the projector in \eqref{eq:proj-Pm}. If $v_1\parallel g$, as is also the case when normalizing with $\Theta$, then
\begin{equation}
 \tau_m^2=\|g\|_F^2-\|P_mg\|_F^2
 \le\min_{t\in\mathbb R}\|g-t\mathcal A^{a+1}g\|_F^2
 =\|g\|_F^2-\frac{|\langle g,\mathcal A^{a+1}g\rangle_F|^2}{\|\mathcal A^{a+1}g\|_F^2}.
 \tag{4.41}\label{eq:null-first}
\end{equation}
Suppose the embedding condition holds on the residual subspace of every cycle with distortion at most $\delta$, and assume $\|P_mg\|_F\ge\alpha\|g\|_F$ for some $\delta<\alpha<1$. When $v_1\parallel g$, a sufficient condition for the latter inequality is $|\langle g,\mathcal A^{a+1}g\rangle_F|\ge\alpha\|g\|_F\|\mathcal A^{a+1}g\|_F$ by~\eqref{eq:null-first}. Combining~\eqref{eq:gap_joint} and~\eqref{eq:gap_identity} gives
\begin{equation}
\begin{aligned}
 \|g^{(j+1)}\|_F
 &\le\frac{\tau_m}{\sqrt{1-\delta^2}}+\|\mathcal A^{a+1}d^{(j)}\|_F\\
 &\le\vartheta\|g^{(j)}\|_F+\|\mathcal A^{a+1}d^{(j)}\|_F,\quad
 \vartheta=\sqrt{\frac{1-\alpha^2}{1-\delta^2}}<1 .
\end{aligned}
 \tag{4.42}\label{eq:null-cycle}
\end{equation}
We apply SSFP only once, to $x^{(p)}$ after $p$ cycles. Denote the projected iterate by $x_{\rm out}^{(p)}$ and the projection error by $e_{\rm SSFP}^{(p)}=x_{\rm out}^{(p)}-(I-\Pi_0)x^{(p)}$. Iterating~\eqref{eq:null-cycle} and applying~\eqref{eq:null-two-sided} yield
\begin{equation}
 \|x_{\rm out}^{(p)}-x_{\rm D}\|_F
 \le\frac{\vartheta^p\|g^{(0)}\|_F+
       \sum_{j=0}^{p-1}\vartheta^{p-1-j}\|\mathcal A^{a+1}d^{(j)}\|_F}
      {\sigma_{\min}(\mathcal A^{a+1}|_{\mathcal R})}
       +\|e_{\rm SSFP}^{(p)}\|_F .
 \tag{4.43}\label{eq:null-restart}
\end{equation}
Suppose $\|\mathcal A^{a+1}d^{(j)}\|_F\le\varepsilon$ from some cycle onward. As $p$ increases, the contributions from the earlier cycles tend to zero, while the remaining weighted sum is at most $\varepsilon/(1-\vartheta)$. Hence
\[
 \limsup_{p\to\infty}\|x_{\rm out}^{(p)}-x_{\rm D}\|_F
 \le\frac{\varepsilon}{(1-\vartheta)\,\sigma_{\min}(\mathcal A^{a+1}|_{\mathcal R})}
 +\limsup_{p\to\infty}\|e_{\rm SSFP}^{(p)}\|_F .
\]
If both $\|\mathcal A^{a+1}d^{(j)}\|_F$ and the final projection error tend to zero, then $x_{\rm out}^{(p)}\to x_{\rm D}$. In particular, if
$\|\mathcal A^{a+1}d^{(j)}\|_F\le\varepsilon_{\rm rel}\|g^{(j)}\|_F$ and $0\le\varepsilon_{\rm rel}<1-\vartheta$, then
\[
 \|x_{\rm out}^{(p)}-x_{\rm D}\|_F
 \le\frac{(\vartheta+\varepsilon_{\rm rel})^p\|g^{(0)}\|_F}{\sigma_{\min}(\mathcal A^{a+1}|_{\mathcal R})}
 +\|e_{\rm SSFP}^{(p)}\|_F .
\]

\FloatBarrier
\Needspace{10\baselineskip}
\section{Numerical experiments}\label{src:H208}

We first compare the direct and recursive constructions of $W_k$. We then examine how the low-rank representation affects solution time and storage, test the residual bounds, and assess the accuracy of the Drazin-inverse solution. High-dimensional and strongly coupled problems illustrate when the method is effective and where its performance deteriorates.
\subsection{Test problems and experimental setup}\label{sec:exp-setup}
Throughout this section, $a=\ind(A)$, $d$ is the tensor order, and $n$ is the size of each mode. The system size is $N=n^d$ (Table~\ref{tab:problems}).

\begin{table}[!htbp]\centering\footnotesize
\caption{Test problems and numerical experiments.}\label{tab:problems}
\setlength{\tabcolsep}{1.7pt}\renewcommand{\arraystretch}{1.10}
\begin{tabular*}{.99\linewidth}{@{\extracolsep{\fill}}llclc@{}}
\toprule
Problem & Size $N$ & $a$ & Comparison & Results\\\midrule
Singular convection--diffusion & $12^7$ & 1 & Direct vs.\ recursive & Fig.~\ref{fig:construct}\\
Neumann--Poisson & $12^d$, $3\le d\le 9$ & 1 & Sketches, time, storage & Figs.~\ref{fig:distortion}--\ref{fig:sampling}\\
Neumann--Poisson, Jordan & $8^4$ & 1, 3 & Gap, joint bound & Figs.~\ref{fig:gap}, \ref{fig:bound}\\
Mixed Jordan, coupled chain & $4^4$ & 3, 1 & SSFP, solution error & Tables~\ref{tab:projection}, \ref{tab:restart}\\
Four 20D problems & $20^{20}$ & 1 & Orthogonalization, sampling & Figs.~\ref{fig:twenty}, \ref{fig:twenty-rank}\\
Known projectors (3 cases) & $20^d$, $n^5$ & 1 & Time vs.\ AMEn & Fig.~\ref{fig:amen-scale}\\
Overflow queueing model & $7^7$, $12^7$ & 1 & Coupling, rank, storage & Figs.~\ref{fig:queue-time}--\ref{fig:queue-transfer}\\
\bottomrule
\end{tabular*}
\end{table}

\exphead{Neumann--Poisson problem.}We discretize the negative Laplacian on the unit hypercube with homogeneous Neumann boundary conditions using cell-centered finite differences. Let $h=1/n$, $(D_n u)_i=u_{i+1}-u_i$ for $1\le i<n$, and $L_n=D_n^TD_n$. With $\oplus$ denoting the Kronecker sum, we set
\[
 A=h^{-2}\bigoplus_{\mu=1}^d L_n,\qquad b=u_n(0.5)^{\otimes d},\qquad
 (u_n(c))_i=\exp\{-10[(i-\tfrac12)h-c]^2\}.
\]
The system is inconsistent because $b$ has nonzero mean. To obtain $x_{\rm D}$, we expand $b$ in the tensor product eigenbasis, set the coefficient of the constant mode to zero, and divide each remaining coefficient by the corresponding eigenvalue.

Let $h^{-2}L_n q_i=\lambda_i q_i$, where $\{q_i\}_{i=1}^n$ is orthonormal and $0=\lambda_1<\lambda_2\le\cdots\le\lambda_n$. Set $u=u_n(0.5)$. Grouping terms that differ only by a permutation of the indices leaves $\binom{n+d-1}{d}-1$ distinct terms to evaluate in the sum
\[
 \|x_{\rm D}\|_2^2=
 \sum_{(i_1,\ldots,i_d)\ne(1,\ldots,1)}
 \frac{\prod_{\mu=1}^d|q_{i_\mu}^Tu|^2}
 {(\lambda_{i_1}+\cdots+\lambda_{i_d})^2}.
\]
\exphead{Singular convection--diffusion and Jordan systems.}We impose reflecting boundary conditions and use backward upwind differences for the convection term. We set $n=12$, $d=7$, and $b=u_{12}(0.35)^{\otimes 7}$. The matrix $A$ is the Kronecker sum of seven tridiagonal matrices. The subdiagonal and superdiagonal entries of the $\mu$th matrix are, respectively,
\[
 -0.1/h^2-\beta_\mu/h,\qquad -0.1/h^2,\qquad
 \beta_\mu=0.5+(\mu-1)/12 ,
\]
where we choose the diagonal entries so that each row sums to zero. The Jordan system of size $8^4$ is the direct sum of a nonsingular block and a nilpotent Jordan block of order three. For the system of size $4^4$, we apply an orthogonal similarity transformation to the corresponding block diagonal matrix.

For the Markov chain models, we set $A=-Q$, where $Q$ is the infinitesimal generator with zero row sums. Sections~\ref{sec:highdim-twenty} and~\ref{sec:queue} specify the parameters for the 20-dimensional problems and the overflow queueing model, respectively.

\exphead{Algorithms and hardware.}DGMRES and sDGMRES use full vectors, whereas TT-DGMRES and TT-sDGMRES store vectors in TT format. DGMRES and TT-DGMRES use full orthogonalization. The sketched methods select basis vectors for orthogonalization using a short window \cite{nakatsukasa2024} or our adaptation of sketch-and-select \cite{GuttelSimunec2024} and keep the primary sketch fixed throughout each cycle. We use double precision and the same hardware model within each comparison (Table~\ref{tab:platform}). For GPU timings, we synchronize the device immediately before and after each timed interval.

\begin{table}[!htbp]\centering\footnotesize
\caption{Hardware and number of runs for each experiment.}\label{tab:platform}
\renewcommand{\arraystretch}{1.02}\setlength{\tabcolsep}{2pt}
\begin{tabular*}{.99\linewidth}{@{\extracolsep{\fill}}lll@{}}
\toprule
Experiment & Hardware & Runs per configuration\\\midrule
Direct vs.\ recursive construction & AMD Ryzen 5 6600H & 5 paired runs, one thread\\
Distortion and block rank & NVIDIA L4 & 20 draws and 5 runs, respectively\\
Neumann timing and storage & NVIDIA L4 & 1 run, reusing the 7D benchmark\\
Full vs.\ short-window Arnoldi & Tesla T4 & 3 paired runs per size\\
History-based rank prediction & NVIDIA L4 & 10 paired runs across 5 strategies\\
Residual gap and joint upper bound & NVIDIA L4 & 5 runs, same first 16 steps for both\\
SSFP and restarting & AMD Ryzen 5 6600H & 5 runs, one thread\\
Four 20-dimensional problems & A100-SXM4-40GB & 5 runs for each of 4 configurations\\
TT-sDGMRES vs.\ AMEn & AMD Ryzen 5 6600H & 3 runs, one thread\\
Overflow queues and control run & NVIDIA L4 & 1 run per distinct configuration\\
\bottomrule
\end{tabular*}
\end{table}

\exphead{Performance measures.}We set $x_0=0$ for DGMRES and all its variants. The true relative transformed residual, the relative solution error, and the relative sketched residual are, respectively,
\[
 \eta_a(x)=\frac{\|A^a(b-Ax)\|_2}{\|A^ab\|_2},\qquad
 E(x)=\frac{\|x-x_{\rm D}\|_2}{\|x_{\rm D}\|_2},\qquad
 \frac{\rho_k}{d_b}=\frac{\|f-W_ky_k\|_2}{\|SA^ab\|_2}.
\]
For the Neumann benchmark and storage tests, we require $\eta_1\le10^{-8}$ and, for the sketched methods, also $\rho_k/d_b\le10^{-8}$. We reconstruct the iterate and check $\eta_1$ every 10 steps, whenever the corresponding least-squares residual meets the tolerance, and upon reaching either limit (300 steps or 1000 seconds). For the 20-dimensional problems, both residual tolerances are $10^{-6}$.

Solution times include initialization, Krylov basis construction, sketching, least-squares solves, iterate reconstruction, residual checks, preconditioning, and correction of the constant component. We exclude warm-up, additional residual evaluations for plotting, and independent accuracy checks. We use SSFP only in the projection experiments. We measure storage for the Krylov basis by summing the sizes of the retained vectors. A full vector and a TT vector require, respectively,
\[
 8n^d\ \text{bytes},\qquad 8\sum_{\mu=1}^d n r_{\mu-1}r_\mu\ \text{bytes}.
\]
Peak GPU memory is the maximum amount of device memory allocated by PyTorch during the solve, including intermediate tensors.

\exphead{Sketching and orthogonalization.}In the timing and storage benchmarks, the main and auxiliary sketches each have 480 rows. For BTTS, we take $R=8,P=60$. Short-window orthogonalization uses at most the $\ell$ most recent basis vectors. Select chooses at most four vectors from a candidate set and truncates once after the update. For the first 16 steps, all available basis vectors are candidates. Thereafter, the candidate set consists of the two most recent basis vectors and 14 others drawn uniformly without replacement from the remaining vectors. In the overflow queueing experiments, all available basis vectors remain candidates throughout the iteration.

We use Algorithm~3.2 in the benchmark tests and cap the TT ranks at 200. If the error test still fails at the prescribed cap, we retain that rank and record the error estimate. If the matrix dimensions and input ranks limit the attainable rank before it reaches 200 and the test still fails, both methods in Table~\ref{tab:tt-pair} switch to a QR factorization followed by a truncated SVD and update the rank history.

\FloatBarrier
\subsection{Construction and accuracy of the sketched least-squares problem}\label{sec:direct-recurrent-test}\label{sec:btts-study}
To measure how TT truncation affects the Arnoldi-based least-squares problem, we use the same sketch $S$ for two constructions of the coefficient matrix $W_k$ on the singular convection--diffusion problem of size $12^7$. The direct and recursive constructions give, respectively,
\[
 W_k^{\mathrm{dir}}=S\mathcal A^2 V_k,\qquad
 W_k^{\mathrm{rec}}=(SV_{k+2})\overline H_{k+1}\overline H_k .
\]
The recursive construction avoids computing $\mathcal A^2v_j$ for each column. With $F_j=\mathcal A V_j-V_{j+1}\overline H_j$, the relation in section~\ref{src:H319} gives
\[ S(g-\mathcal A^2V_ky)=Sg-W_k^{\mathrm{dir}}y=Sg-W_k^{\mathrm{rec}}y-S(F_{k+1}\overline H_k+\mathcal A F_k)y . \]

We restart both methods every 40 steps and draw a fresh BTTS matrix ($s=480,R=8$) shared by the two methods in each cycle. We set $\ell=2$, use a truncation tolerance of $10^{-8}$, and cap the ranks at 200. We normalize the initial basis vector without truncation. After $k+1$ Arnoldi steps, we solve the least-squares problem with $k$ unknowns and reconstruct the iterate one term at a time.

\begin{figure}[!htbp]\centering
\includegraphics[width=.84\plotwidth]{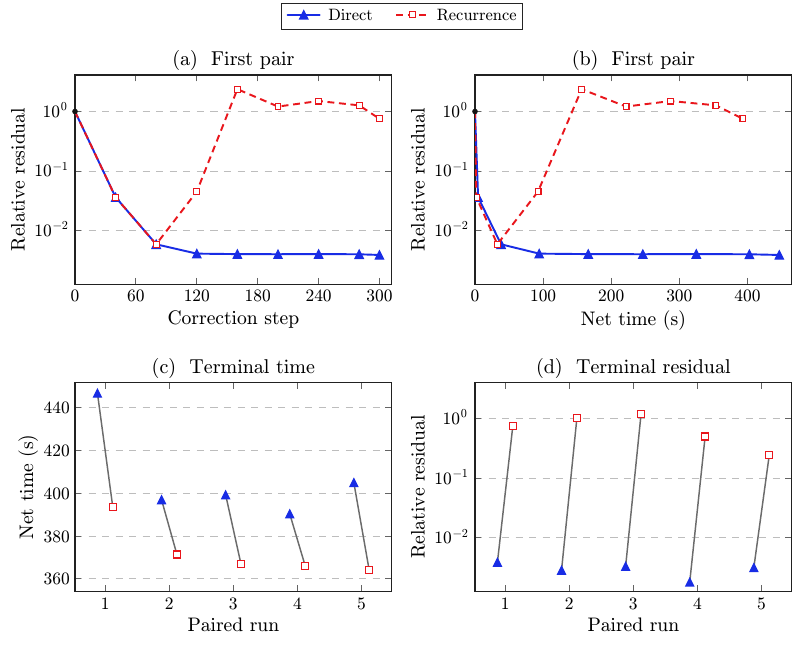}
\caption{Direct and recursive constructions. Panels (a) and (b) show the true relative transformed residual versus correction step and solution time, respectively, in the first paired run. We record the residual at initialization, every 40 steps, and at termination. Panels (c) and (d) show the solution time and true relative transformed residual at step 300. Thin lines connect paired observations.}\label{fig:construct}
\end{figure}

\begin{table}[!htbp]\centering\small
\caption{Relative residuals and cumulative times at step 300 (medians over five runs).}\label{tab:construct}
\renewcommand{\arraystretch}{1.10}
\begin{tabular*}{.98\linewidth}{@{\extracolsep{\fill}}lrrrr@{}}
\toprule
Construction & \shortstack[r]{Sketched\\residual} & \shortstack[r]{True transformed\\residual} & \shortstack[r]{Forming\\$W_k$ (s)} & Solve (s)\\
\midrule
Direct & $3.467\times10^{-3}$ & $3.169\times10^{-3}$ & 63.19 & 399.34\\
Recursive & $5.202\times10^{-3}$ & $7.541\times10^{-1}$ & 13.54 & 366.85\\
\bottomrule
\end{tabular*}
\end{table}

In Figure~\ref{fig:construct}, the true relative transformed residuals for the two constructions nearly coincide during the first two cycles. The residual then levels off for the direct construction and grows rapidly for the recursive one. At step 160, the relative sketched residual was below $2\times10^{-3}$ in all five runs with the recursive construction, yet the norm of the true transformed residual exceeded its initial value in every run.

For both methods, about three quarters of the TT truncations during basis construction reached the rank cap without passing the error test. The recursive construction omits the perturbation term $S(F_{k+1}\overline H_k+\mathcal A F_k)y$. Hence the true transformed residual can grow even when the least-squares residual computed from the recurrence is small.

The direct construction evaluates $S\mathcal A^2v_j$ using the retained vector $v_j$ after truncation. The sketched residual is therefore exactly the image under $S$ of the transformed residual before iterate reconstruction. The median solution time was slightly higher for the direct construction (Table~\ref{tab:construct}), which yielded a smaller final transformed residual in all five pairs. Neither method reached the target accuracy. We use the direct construction in all subsequent TT-sDGMRES experiments.

\exphead{Embedding distortion on a fixed subspace.}To isolate the effect of the sketch from changes in the search vectors, we compare KRP and BTTS on the same transformed residual subspace. Both sketches have $s=480$ rows. For BTTS, we take $R=2,4,8,16$ and $P=480/R$. When $R=16$, the left rank of the last core is $\rho_{d-1}=12$.

\begin{figure}[!htbp]\centering
\includegraphics[width=\plotwidth]{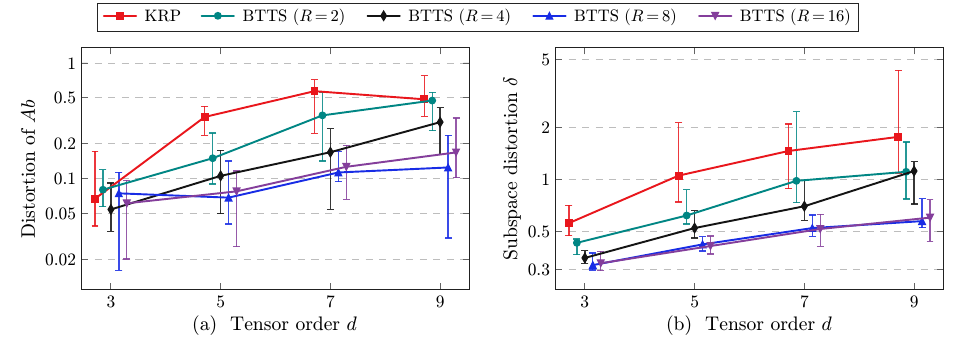}
\caption{Distortion of $Ab$ (left) and subspace distortion $\delta$ (right) for the Neumann--Poisson problem of size $12^d$. Markers and vertical bars denote medians and interquartile ranges over 20 independent draws.}\label{fig:distortion}
\end{figure}

For $n=12$ and $d=3,5,7,9$, we generate the first 11 basis vectors by TT-Arnoldi starting from $v_1=Ab/\nrm{Ab}$. We construct an orthonormal basis for the subspace containing all candidate transformed residuals, so that
\[
 \mathcal U=\Span\{Ab,A^2v_1,\ldots,A^2v_{11}\},\qquad
 \range(Q)=\mathcal U,\qquad Q^TQ=I_{12}.
\]
We use two passes of modified Gram--Schmidt and deterministic TT truncation with tolerance $10^{-13}$ when computing the vectors $v_j$ and the basis $Q$. Once $Q$ is fixed, we draw independent sketches. The two quantities compared in Figure~\ref{fig:distortion} are the distortion of $Ab$ and the maximum distortion over the subspace, respectively,
\[
 \left|\frac{\nrm{SAb}^2}{\nrm{Ab}^2}-1\right|,\qquad
 \delta=\max_{0\ne u\in\mathcal U}
 \left|\frac{\nrm{Su}^2}{\nrm{u}^2}-1\right|
 =\nrm{(SQ)^T(SQ)-I_{12}} .
\]
The seven-dimensional benchmark configuration ($R=8,P=60$) does not satisfy the sufficient condition of Theorem~3.1.

The least-squares problem requires comparisons of the norms of different candidate residuals. In Figure~\ref{fig:distortion}(b), BTTS with $R=8$ or $16$ gives both a smaller median and a smaller interquartile range of the subspace distortion than KRP at all four tensor orders. The differences are more pronounced at higher orders.

\exphead{Block rank and solution time.}We examine how the block rank affects the iteration count and solution time on the Neumann--Poisson problem of size $12^7$ with Select. We draw the main and auxiliary sketches independently from the same distribution, each with 480 rows, and keep them fixed throughout the solve. We set $\varepsilon_b=\varepsilon_x=10^{-8}$ and cap the ranks at 200. We rotate the order of execution across paired runs and stop as soon as
\[
 \frac{\nrm{SAb-W_k y_k}}{\nrm{SAb}}\le 10^{-8},
 \qquad
 \frac{\nrm{A(b-Ax_k)}}{\nrm{Ab}}\le 10^{-8}.
\]

\begin{figure}[!htbp]\centering
\includegraphics[width=\plotwidth]{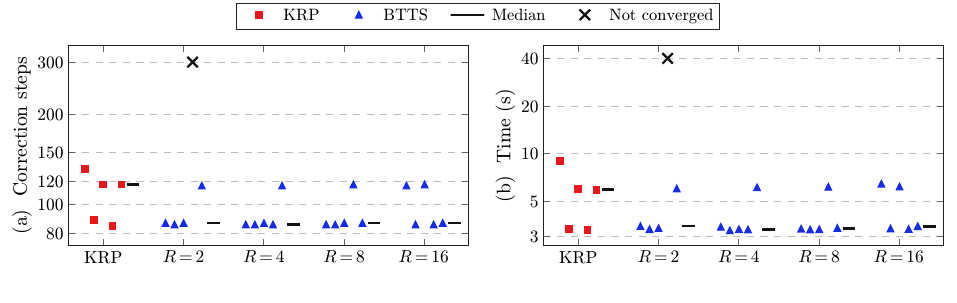}
\caption{Correction steps (left) and solution times (right) for TT-sDGMRES in seven dimensions. Within each group, the points from left to right correspond to the five runs. Horizontal bars indicate medians. A black cross marks a run that failed to meet the stopping criteria by step 300.}\label{fig:blockrank}
\end{figure}

In one run with $R=2$, only the sketched residual met the tolerance (Figure~\ref{fig:blockrank}). The median correction counts and solution times were similar for $R=4,8,16$. With $R=8$, BTTS gave a subspace distortion similar to that for $R=16$ and a shorter solution time than KRP in four of the five paired runs. We use $R=8,P=60$ in the benchmarks that follow.

\subsection{Computational cost and storage savings}\label{sec:efficiency}\label{sec:paired-tt}\label{sec:history-width-test}
\begin{figure}[!htbp]\centering
\includegraphics[width=\plotwidth]{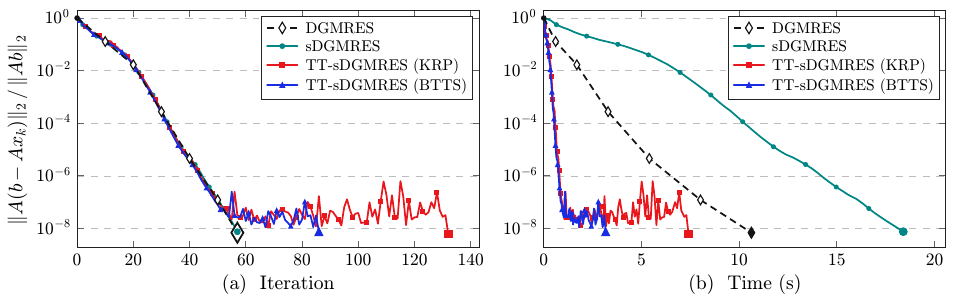}
\caption{Relative transformed residual $\eta_1$ versus correction step (left) and solution time (right) in seven dimensions. The dashed line for DGMRES connects the initial value and six residual checks. For the other curves, we computed the residuals between consecutive checks after the timed runs.}\label{fig:neumann-time}
\end{figure}

Do the savings from low-rank operations offset the cost of TT truncation and iterate reconstruction? We compare four methods without restarts on the Neumann--Poisson problem of size $12^7$ (Figure~\ref{fig:neumann-time}). All three sketched methods use Select and take the main and auxiliary sketches to be of the same type. Full-vector sDGMRES uses BTTS. For both TT-sDGMRES variants, we set $\varepsilon_b=\varepsilon_x=10^{-8}$.

At the same residual tolerance, both TT methods required more correction steps than DGMRES yet took less time. At step $j$, DGMRES orthogonalizes $Av_j$ successively against $j$ basis vectors of length $12^7$. With Select, sDGMRES uses at most four basis vectors per step, but applying the main and auxiliary sketches to full vectors accounts for most of the solution time (Table~\ref{tab:timing}).

\begin{table}[!htbp]\centering\footnotesize
\caption{Operation counts and percentages of solution time for the three sketched methods.}\label{tab:timing}
\setlength{\tabcolsep}{1.7pt}\renewcommand{\arraystretch}{.97}
\begin{tabular*}{.97\linewidth}{@{\extracolsep{\fill}}l*{6}{r}@{}}
\toprule
& \multicolumn{2}{c}{sDGMRES} & \multicolumn{2}{c}{\shortstack{TT-sDGMRES\\(KRP)}} & \multicolumn{2}{c}{\shortstack{TT-sDGMRES\\(BTTS)}}\\
\cmidrule(lr){2-3}\cmidrule(lr){4-5}\cmidrule(l){6-7}
Operation & Count & Time (\%) & Count & Time (\%) & Count & Time (\%)\\\midrule
Primary sketch & 58 & 33.77 & 133 & 5.21 & 87 & 7.87\\
Auxiliary sketch & 113 & \textbf{60.91} & 263 & 3.76 & 171 & 5.52\\
Direction selection & --- & 0.20 & --- & 1.13 & --- & 1.60\\
Sketched least squares & 57 & 0.29 & 132 & 4.27 & 86 & 3.66\\
Basis update and truncation & --- & --- & 131 & 17.93 & 85 & 25.25\\
Iterate reconstruction & 7 & 1.96 & 83 & \textbf{58.63} & 38 & \textbf{45.06}\\
Residual check & 7 & 0.79 & 83 & 6.63 & 38 & 6.45\\
Other & --- & 2.08 & --- & 2.43 & --- & 4.58\\
\midrule
Solution time (s) & \multicolumn{2}{c}{18.40} & \multicolumn{2}{c}{7.41} & \multicolumn{2}{c}{3.17}\\
\bottomrule
\end{tabular*}\par\smallskip
\begin{minipage}{.97\linewidth}\footnotesize
The primary sketch time includes matrix--vector products. Direction selection includes auxiliary least-squares solves and updates of stored sketches. Basis updates include linear combinations and TT truncations during basis construction only. A dash indicates that a count or time is inapplicable or that a separate count is unavailable. DGMRES took 10.63~s.
\end{minipage}
\end{table}

Here $A$ is a Kronecker sum and $b$ is a rank-one tensor. Every TT unfolding of $Ab$ is a sum of two rank-one matrices, and subsequent basis vectors also have low TT ranks. TT-sDGMRES computes sketches by contracting one core at a time, avoiding repeated access to full vectors. The lower cost per step offsets the cost of the additional iterations and TT truncations.

Iterate reconstruction is the most expensive operation for both TT methods. With KRP, the sketched residual reaches the tolerance before the true transformed residual does. This triggers repeated reconstructions and residual checks. The difference in the number of reconstructions accounts for most of the difference in solution time between the two TT methods.

\begin{figure}[!htbp]\centering
\includegraphics[width=.87\plotwidth]{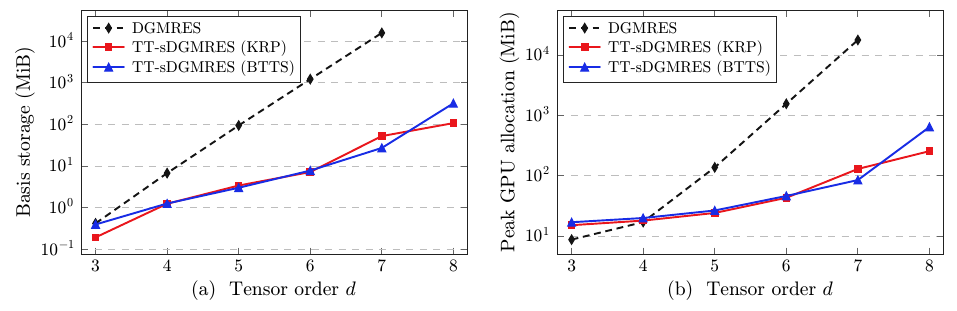}
\caption{Basis storage (left) and peak GPU memory (right) on logarithmic vertical scales. Here $1\,\mathrm{MiB}=2^{20}$ bytes.}\label{fig:neumann-memory}
\end{figure}

\exphead{Tensor order and storage.}In the seven-dimensional experiment, TT-sDGMRES retained more basis vectors yet used less storage for the basis. To examine how the savings depend on the tensor order, we vary $d$ from 3 to 8, keeping $n=12$ and all other parameters fixed (Figure~\ref{fig:neumann-memory} and Table~\ref{tab:storage}).

Each increase in tensor order multiplies the length of a full vector by 12. Substituting $n_\mu=12$ and $r_\mu\le r$ in the TT storage formula \cite[section~2.1]{BoltenEtAl2018} gives at most $12k[2r+(d-2)r^2]$ entries for $k$ TT basis vectors. Full storage requires $k\cdot12^d$ entries. For fixed $k$ and $r$, the TT bound grows linearly with $d$.

\begin{table}[!htbp]\centering\footnotesize
\caption{Iteration counts, basis storage, and peak GPU memory as the tensor order increases.}\label{tab:storage}
\setlength{\tabcolsep}{2.8pt}\renewcommand{\arraystretch}{1.06}
\begin{tabular*}{.99\linewidth}{@{\extracolsep{\fill}}crrrrrrrrr@{}}\toprule
& \multicolumn{3}{c}{Iterations} & \multicolumn{3}{c}{Basis storage (MiB)} & \multicolumn{3}{c}{Peak GPU memory (MiB)}\\
\cmidrule(lr){2-4}\cmidrule(lr){5-7}\cmidrule(l){8-10}
$d$ & DGMRES & KRP & BTTS & DGMRES & KRP & BTTS & DGMRES & KRP & BTTS\\\midrule
3 & 31 & 35 & 58 & 0.42 & 0.20 & 0.40 & 8.72 & 15.11 & 16.93\\
4 & 42 & 55 & 55 & 6.80 & 1.25 & 1.27 & 17.01 & 18.01 & 19.88\\
5 & 49 & 58 & 53 & 94.92 & 3.43 & 3.03 & 137.25 & 24.12 & 26.50\\
6 & 53 & 59 & 60 & 1230.19 & 7.23 & 7.83 & 1557.29 & 43.03 & 46.13\\
7 & 57 & 132 & 86 & 15855.75 & 52.73 & 27.36 & 17777.54 & 129.42 & 84.66\\
8 & --- & 157 & 230 & --- & 108.09 & 323.36 & --- & 255.11 & 641.83\\
\bottomrule
\end{tabular*}
\par\smallskip
\begin{minipage}{.98\linewidth}\footnotesize
KRP and BTTS denote the two TT-sDGMRES variants. For $d=7$, the DGMRES basis storage includes $273.38$ MiB of host memory. For $d=8$, we ran only the two TT methods and evaluated the transformed residual as $Ab-A^2x$ in TT format.
\end{minipage}
\end{table}

For $d=3,4$, the TT methods require less storage for the Krylov basis but more peak GPU memory. Although these systems are small, the main and auxiliary sketches still have 480 rows each. The storage requirements in bytes for the factors of both sketches are
\[
  \underbrace{2\cdot 8\cdot480\cdot12d}_{\mathrm{KRP}},
  \qquad
  \underbrace{2\cdot 8\cdot60\cdot12\big[8^2(d-1)+8\big]}_{\mathrm{BTTS}}.
\]
For $d=3$, the sketch factors alone occupy more GPU memory than the compression of the basis saves. TT contractions and truncations also require space for intermediate tensors and sampling matrices. For $5\le d\le7$, both TT methods use less peak GPU memory than DGMRES.

\exphead{Cost of constructing the Krylov basis.}On a T4 GPU, we compare TT-DGMRES with full orthogonalization and TT-sDGMRES with $\ell=2$. The former uses $\overline H_{k+1}\overline H_k$ as the least-squares coefficient matrix. The latter constructs $W_k$ directly using BTTS with $R=8,P=60$. We alternate the order of the two methods, use no restarts, and set $\varepsilon_b=\varepsilon_x=10^{-13}$. After $k+1$ Arnoldi steps, we compute the $k$th correction by an SVD. When the relative residual of the corresponding least-squares problem falls to $10^{-8}$ or we reach either limit (100 steps or 300 seconds), we reconstruct the iterate one term at a time and check $\eta_1$.

\begin{table}[!htbp]\centering\footnotesize
\caption{Cost of reaching $\eta_1\le10^{-8}$ for the two TT methods (medians over three runs).}\label{tab:tt-pair}
\renewcommand{\arraystretch}{1.00}\setlength{\tabcolsep}{3pt}
\begin{tabular*}{.99\linewidth}{@{\extracolsep{\fill}}clrrrrrr@{}}
\toprule
$d$ & Method & Steps & Projections & Basis time (s) & Solve (s) & Basis (MiB) & $\eta_1$\\\midrule
5 & TT-DGMRES & 47 & 1176 & 10.75 & 11.07 & 11.75 & $9.60\times10^{-9}$\\
  & TT-sDGMRES & 48 & 97 & 1.15 & 1.91 & 7.00 & $5.23\times10^{-9}$\\
6 & TT-DGMRES & 52 & 1431 & 21.06 & 21.52 & 22.45 & $5.67\times10^{-9}$\\
  & TT-sDGMRES & 52 & 105 & 1.85 & 2.74 & 15.52 & $6.05\times10^{-9}$\\
7 & TT-DGMRES & 55 & 1596 & 33.54 & 34.22 & 51.97 & $7.34\times10^{-9}$\\
  & TT-sDGMRES & 55 & 111 & 2.60 & 3.61 & 28.30 & $8.12\times10^{-9}$\\
\bottomrule
\end{tabular*}
\end{table}

The correction counts are similar for the two methods (Table~\ref{tab:tt-pair}). Short-window orthogonalization reduces the projection count from $\sum_{j=1}^{k+1}j$ to $1+2k$. Most of the time savings come from constructing the basis. The total solution times also include the costs of solving the two different least-squares problems. In seven dimensions, some TT-DGMRES truncations during basis construction reached the rank cap without passing the error test.

\exphead{Adaptive sampling based on previous TT ranks.}We can also reduce the cost of each TT truncation. In adaptive TT truncation \cite{daas2026}, an initial sample with too few columns may require repeated expansions of the sampled basis, QR factorizations, and error checks. With too many columns, we incur the cost of sampling and orthogonalizing columns that we ultimately discard.

Algorithm~3.2 records the rank retained at each unfolding in the previous truncation, keeping separate histories for basis vectors and iterates. The first sample has 32 columns when the dimensions permit. For each subsequent sample, we add 16 to the previous rank, round up to a multiple of 16, and use at least 32 columns. When consecutive truncations require similar ranks, the extra columns usually suffice to avoid repeated expansions of the sampled basis. On the seven-dimensional BTTS benchmark of Figure~\ref{fig:neumann-time}, we compare history-based rank prediction with fixed initial sample sizes of 32, 64, 96, and 128 columns. Within each set of paired runs, all five strategies share the same main and auxiliary sketches. We rotate the order of execution across sets.

\begin{figure}[!htbp]\centering
\includegraphics[width=\plotwidth]{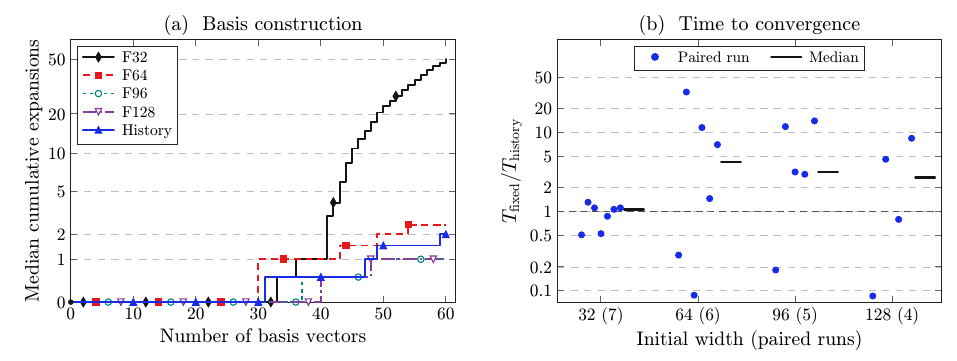}
\caption{(a) Median cumulative number of expansions of the sampled basis during Krylov basis construction. Each group has 10 runs through step 58. For the last two steps, F96 and History have 9 runs each and the other groups have 10. The vertical axis uses a $\log(1+x)$ scale with tick labels in the original counts. (b) Ratio of solution time with a fixed initial sample size to that with history-based rank prediction for pairs in which both strategies met the stopping criteria. Parentheses give the number of pairs. Horizontal bars indicate medians.}\label{fig:sampling}
\end{figure}

\begin{table}[!htbp]\centering\small
\caption{Basis construction costs and convergence for five initial sampling strategies.}\label{tab:sampling}
\setlength{\tabcolsep}{2.5pt}\renewcommand{\arraystretch}{1.08}
\begin{tabular*}{.98\linewidth}{@{\extracolsep{\fill}}lrrrrr@{}}
\toprule
& \multicolumn{3}{c}{Through step 50} & \multicolumn{2}{c}{At termination}\\
\cmidrule(lr){2-4}\cmidrule(l){5-6}
Initial columns & Extensions & Columns sampled & Solve (s) & Residuals & Residuals and error\\
\midrule
Fixed 32 & 23 & $7\,876$    & 1.0152 & $8/10$ & $6/10$\\
Fixed 64 & 2  & $12\,387.5$ & 1.0198 & $8/10$ & $4/10$\\
Fixed 96 & 1  & $16\,289.5$ & 1.0893 & $6/10$ & $3/10$\\
Fixed 128 & 1  & $18\,680.5$ & 1.1254 & $6/10$ & $4/10$\\
History & 1.5 & $9\,836$   & 0.9815 & $8/10$ & $5/10$\\
\bottomrule
\end{tabular*}\par\smallskip
\begin{minipage}{.98\linewidth}\footnotesize
The first three numerical columns give medians over 10 runs through step 50. The cumulative count of columns sampled to construct the basis through $v_{50}$ excludes samples used for rank estimation and error checks. The last two columns count runs that met both residual criteria and runs that also met $E(x)\le10^{-8}$, respectively.
\end{minipage}
\end{table}

Over the first 50 steps, history-based rank prediction required fewer expansions of the sampled basis and hence fewer QR factorizations than the fixed choice of 32 columns. It sampled fewer columns than either fixed choice of 96 or 128 and gave the shortest time in every run (Figure~\ref{fig:sampling}(a) and Table~\ref{tab:sampling}). Total solution time also depends on the number of steps to convergence. Of the seven pairs in which both history-based rank prediction and the fixed choice of 32 columns met the stopping criteria, rank prediction was faster in four (Figure~\ref{fig:sampling}(b)).

\FloatBarrier
\subsection{Transformed residual and accuracy of the Drazin-inverse solution}\label{sec:check-projection}\label{sec:gap-validation}\label{sec:joint-bound-validation}
The last two columns of Table~\ref{tab:sampling} show that the solution error can exceed the tolerance even when the residual criteria are met. We first test the residual bound and then examine how the generalized nullspace component affects the solution error.

\exphead{TT truncation and the residual gap.}We recompute the residuals in full-vector form for two problems of size $8^4$. Let $w_n=u_n(0.35)/\|u_n(0.35)\|_2$. For the Neumann--Poisson problem ($a=1$), we set $A=64(L_8\oplus L_8\oplus L_8\oplus L_8)$ and $b=u_8(0.5)^{\otimes4}$. For the Jordan system ($a=3$), we set
\[
\begin{aligned}
 A&=\operatorname{diag}\!\left(I_{5\cdot8^3}+(L_5\oplus L_8\oplus L_8\oplus L_8),\,
 J_3(0)\otimes I_{8^3}\right),\\
 b&=A\left(\begin{bmatrix}w_5\\0_3\end{bmatrix}\otimes w_8^{\otimes3}\right)+e_8\otimes w_8^{\otimes3}.
\end{aligned}
\]
Here $J_3(0)$ is a nilpotent Jordan block of order three.
In Algorithm~3.1 we use BTTS with $R=8,P=60$ and set $\ell=2$ and $r_{\max}=200$. We fix one of the two tolerances $\varepsilon_b$ and $\varepsilon_x$ at $10^{-12}$ and vary the other over $10^{-12},10^{-10},10^{-8},10^{-6},10^{-4}$. When varying $\varepsilon_x$, we keep the basis vectors and the least-squares coefficients fixed.

For $k=1,\ldots,16$, we compute an orthonormal basis $Q_k$ for the column space of $[g,\mathcal A^{a+1}V_k]$ by singular value decomposition. After the iteration we evaluate
\[
 \delta_k=\|(SQ_k)^T(SQ_k)-I\|_2,\qquad
 \tau_k=\min_{y\in\mathbb R^k}\|g-\mathcal A^{a+1}V_ky\|_F .
\]

\begin{figure}[!htbp]\centering
\includegraphics[width=.87\plotwidth]{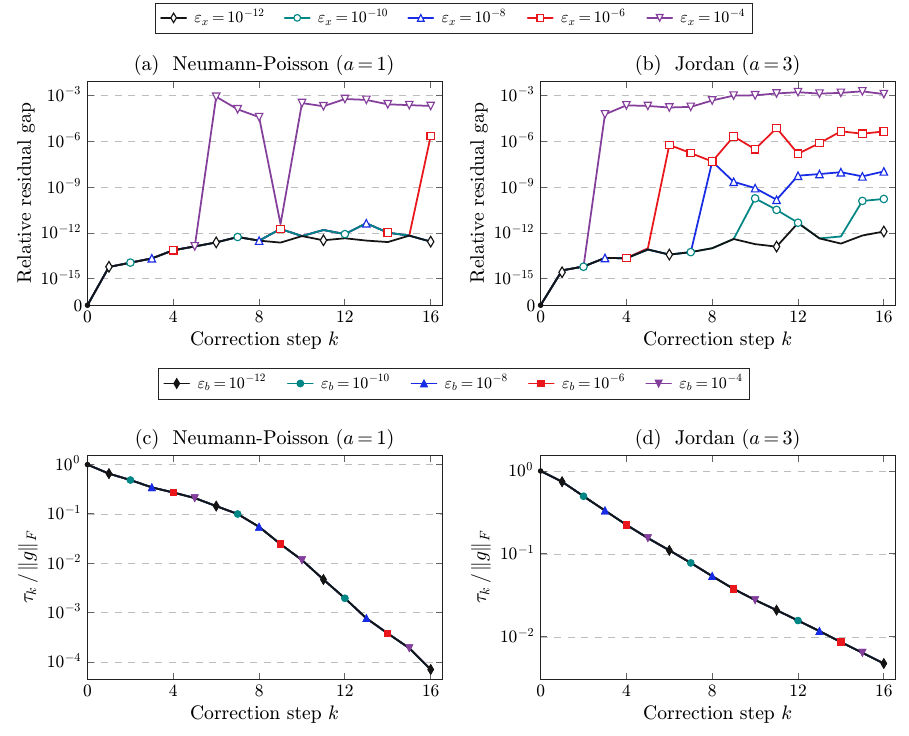}
\caption{Effects of TT truncation during basis construction and solution reconstruction on the transformed residual. We normalize all quantities by $\|g\|_F=\|\mathcal A^ab\|_F$ and report medians over five runs. In (a) and (b), $\varepsilon_b=10^{-12}$. The vertical scale is linear on $[0,10^{-15}]$ and logarithmic above this interval. Solid curves show $\|\mathcal A^ar_k-r_a(y_k)\|_F/\|g\|_F$ and open symbols show $\|\mathcal A^{a+1}d_k\|_F/\|g\|_F$. Panels (c) and (d) compare the minimum relative transformed residual $\tau_k/\|g\|_F$ for $\varepsilon_x=10^{-12}$. Markers are staggered where curves overlap.}\label{fig:gap}
\end{figure}

In Figure~\ref{fig:gap}(a,b), the residual gap grows as we relax the reconstruction tolerance $\varepsilon_x$. The gap norm agrees with $\|\mathcal A^{a+1}d_k\|_F$ in \eqref{eq:gap_bound} to within roundoff. The largest absolute discrepancy after normalization is $5.32\times10^{-15}$. Truncating the basis vectors affects $\tau_k$ through the search space. In both examples the minimum relative transformed residual is insensitive to $\varepsilon_b$ over the first 16 steps (Figure~\ref{fig:gap}(c,d)).

\begin{figure}[!htbp]\centering
\includegraphics[width=.715\plotwidth]{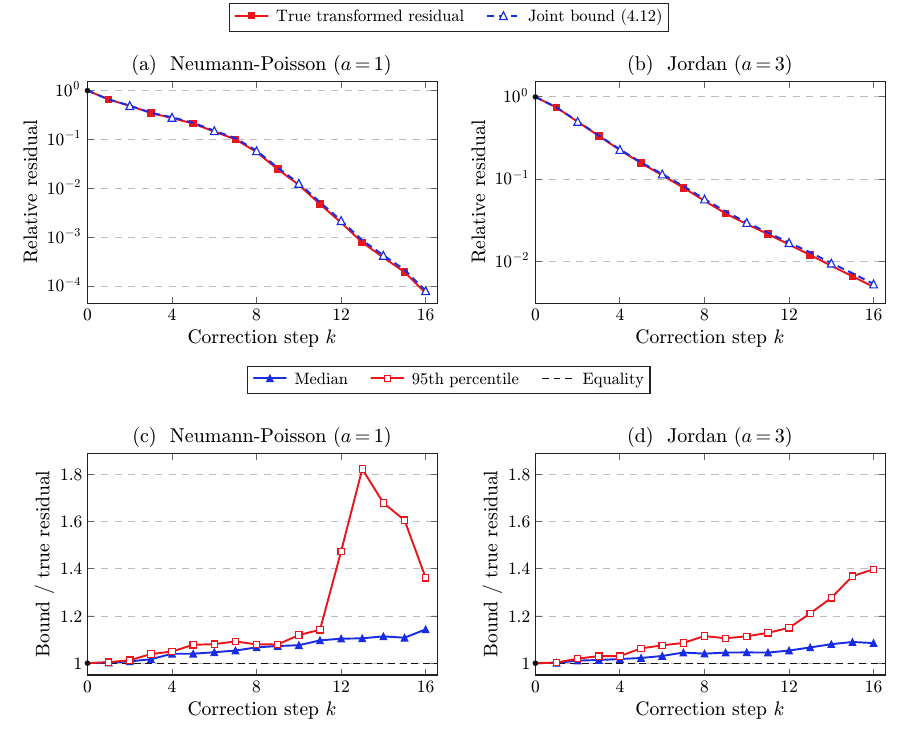}
\caption{Norm of the true transformed residual and the joint upper bound in \eqref{eq:gap_true}. Panels (a) and (b) show medians over five runs with $\varepsilon_b=\varepsilon_x=10^{-12}$, with both quantities normalized by $\|g\|_F$. Panels (c) and (d) show the median and the 95th percentile of the 45 ratios at each of steps 1 through 16. The dashed line marks a ratio of one. The initial values determine the ratio at step zero, which is excluded from the statistics.}\label{fig:bound}
\end{figure}

\exphead{Sharpness of the residual bound.}For each of the iterates above, we substitute $\rho_k=\|Sg-W_ky_k\|_2$ into \eqref{eq:gap_true} and compute the ratio of the joint upper bound to the norm of the true transformed residual,
\[
 \frac{\displaystyle
      \sqrt{\frac{2\rho_k^2-\rho_k^4/\tau_k^2}{1-\delta_k^2}}
       +\|\mathcal A^{a+1}d_k\|_F}
      {\displaystyle\|\mathcal A^a(b-\mathcal A\widehat x_k)\|_F}.
\]
Initially, $d_0=0$, $\tau_0=\|g\|_F$, and $\delta_0=|\rho_0^2/\tau_0^2-1|$, so the ratio in Figure~\ref{fig:bound} starts at one.

\begin{table}[!htbp]\centering\small
\caption{Ratio of the joint upper bound to the norm of the true transformed residual (720 observations per problem).}\label{tab:bound}
\renewcommand{\arraystretch}{1.12}\setlength{\tabcolsep}{3pt}
\begin{tabular*}{.98\linewidth}{@{\extracolsep{\fill}}lrrrrr@{}}
\toprule
Problem & Max.\ $\delta_k$ & Minimum & Median & 95th percentile & Maximum\\
\midrule
Neumann--Poisson & 0.5322 & 1.000158 & 1.0582 & 1.1574 & 2.0936\\
Jordan           & 0.5011 & 1.000007 & 1.0449 & 1.1353 & 1.4931\\
\bottomrule
\end{tabular*}
\end{table}

For each problem we test nine pairs of truncation tolerances, with five runs per pair. At every step, $\delta_k<1$ and $\tau_k>0$. In both examples, all ratios in Table~\ref{tab:bound} are at least one and the medians are below $1.06$. Thus the joint upper bound closely tracks the norm of the true transformed residual.

In Figure~\ref{fig:bound}(c), the five largest ratios at step 13 all correspond to $\varepsilon_x=10^{-4}$. The transformed residual before reconstruction and the reconstruction error term partially cancel, whereas the bound adds their norms. This accounts for the rise in the 95th percentile.

Denote the joint upper bound by $B_k$. For comparison, the bounds obtained using only $\rho_k$ or only $\tau_k$ are
\[
 B_{\rho,k}=\frac{\rho_k}{\sqrt{1-\delta_k}}+\|\mathcal A^{a+1}d_k\|_F,\qquad
 B_{\tau,k}=\frac{\tau_k}{\sqrt{1-\delta_k^2}}+\|\mathcal A^{a+1}d_k\|_F .
\]
In both examples, the median of $1-B_k/B_{\rho,k}$ is approximately $13\%$. Relative to $\min(B_{\rho,k},B_{\tau,k})$, the median reduction is less than $0.21\%$ in each case.

For each problem we take the maxima on the right-hand side over the 45 runs. At the end of the first cycle, all residuals satisfy the estimate from \eqref{eq:null-cycle},
\[
 \frac{\|\mathcal A^a r_{16}\|_F}{\|g\|_F}
 \le
 \frac{\max(\tau_{16}/\|g\|_F)}{\sqrt{1-(\max\delta_{16})^2}}
 +\max\frac{\|\mathcal A^{a+1}d_{16}\|_F}{\|g\|_F}.
\]

\exphead{Transformed residual and solution error.}To relate the relative transformed residual to the relative solution error, consider the Neumann--Poisson problem, for which $\Pi_0=\mathbf1\mathbf1^T/N$. The TT core slices $G_\mu[i]$ give
\[
 \bar x=\frac{\mathbf1^Tx}{N}
 =\prod_{\mu=1}^d\left(\frac1n\sum_{i=1}^nG_\mu[i]\right),\qquad
 \|\Pi_0x\|_2=\sqrt N\,|\bar x|.
\]
Let $\lambda_2(A)$ be the smallest positive eigenvalue. Since $x_{\rm D}\perp\mathbf1$, we have
\[
 \begin{aligned}
 \|x-x_{\rm D}\|_2^2
 &= N\bar x^2+\|(I-\Pi_0)x-x_{\rm D}\|_2^2\\
 &\le N\bar x^2+
 \frac{\|A(b-Ax)\|_2^2}{\lambda_2(A)^4}.
 \end{aligned}
\]

The spectral decomposition in section~\ref{sec:exp-setup} gives $\lambda_2(A)=\lambda_2$. For the two TT methods in Table~\ref{tab:tt-pair}, the preceding inequality yields upper bounds below $4.06\times10^{-7}$ on the relative solution error.

Of the ten runs with history-based rank prediction in Table~\ref{tab:sampling}, eight meet both residual criteria, but only five of these also satisfy $E(x)\le10^{-8}$. In the first run,
\[
 \frac{\|A(b-Ax)\|_2}{\|Ab\|_2}\approx7.94\times10^{-9},\quad
 \frac{\|x-x_{\rm D}\|_2}{\|x_{\rm D}\|_2}\approx4.785\times10^{-6},\quad
 \frac{\|\Pi_0 x\|_2^2}{\|x-x_{\rm D}\|_2^2}>99.99\%.
\]
The constant component accounts for almost the entire solution error in this run. Since $A\mathbf1=0$, the transformed residual cannot detect this component.

\exphead{Effect of the final projection.}To test SSFP when a basis for the generalized nullspace is unavailable, we apply SSFP (Algorithm~4.1) once to the approximate solutions of two problems of size $4^4$ and compare the results with those of exact projection.

We construct a mixed Jordan system by applying an orthogonal similarity transformation to the direct sum of a nonsingular block and a nilpotent block. We take $Q\in\mathbb R^{256\times256}$ from the QR factorization of a standard Gaussian matrix, choosing the triangular factor to have positive diagonal entries. With $q_i=Q(:,i)$, we set
\[
 \begin{aligned}
 A&=Q\operatorname{diag}\!\left(1,1+\tfrac1{207},\ldots,2,J_3(0)\otimes I_{16}\right)Q^T,\\
 x_{\rm D}&=208^{-1/2}\sum_{i=1}^{208}q_i,\qquad
 b=Ax_{\rm D}+q_{256},\qquad a=3 .
 \end{aligned}
\]
The spectrum of the nonsingular block lies in $[1,2]$, so we take $\sigma=1/2$. We reconstruct the approximate solution at step 16. The last 48 columns of $Q$ span the generalized nullspace and are used only to compute reference values.

In the coupled Markov chain, each of the four components takes values in $0,\ldots,3$. We draw the transition rates in both directions between neighboring states independently from the uniform distribution on $[1,2]$. Two adjacent components can also jump simultaneously from $(2,2)$ to $(3,3)$ at rate 0.1. We set $b(j)=\frac14\sum_{i=1}^4\mathbf1_{\{j_i=3\}}$. The stationary distribution, the Drazin-inverse solution, and the spectral projector satisfy
\[
 A^T\pi=0,\quad\mathbf1^T\pi=1,\qquad
 x_{\rm D}=(A+\mathbf1\pi^T)^{-1}(I-\mathbf1\pi^T)b,\qquad \Pi_0=\mathbf1\pi^T.
\]
We use the preconditioner for the coupled chain in Appendix~\ref{app:pc-details}, refitting its weights to the spectral interval of this problem. We reconstruct the approximate solution at step 4. SSFP uses the original operator with a shift equal to half the smallest real part among the nonzero eigenvalues, giving $\sigma\approx0.39625$.

In both examples we set $\ell=2$, use BTTS with $R=8,P=16$, and take $\varepsilon_b=\varepsilon_x=\varepsilon$. Only the primary sketching matrix is resampled between runs. We compute the matrix--vector products and the columns of $W_k$ using full vectors and perform TT truncation by QR factorization and truncated SVD. For SSFP we take $q_{\max}=24$ and $\varepsilon_{\rm p}=10^{-11}$. We terminate the inner Arnoldi iteration when $H(j+1,j)\le10^{-13}\max\{\|\mathcal A u_j\|_F,10^{-30}\}$. Let $E_0(x)=\|\Pi_0x\|_2/\|x_{\rm D}\|_2$.

\begin{table}[!htbp]\centering\small
\caption{Relative transformed residual, relative solution error, and relative norm of the generalized nullspace component before and after SSFP (medians over five runs).}\label{tab:projection}
\renewcommand{\arraystretch}{1.06}
\begin{tabular*}{.97\linewidth}{@{\extracolsep{\fill}}lclrrr@{}}
\toprule Problem & $\varepsilon$ & Approximation & $\eta_a(x)$ & $E(x)$ & $E_0(x)$\\\midrule
Jordan & $10^{-2}$ & Reconstructed & $4.13\times10^{-3}$ & $7.62\times10^{-1}$ & $7.62\times10^{-1}$\\
 & & SSFP & $4.13\times10^{-3}$ & $7.54\times10^{-3}$ & $1.45\times10^{-12}$\\
 & & Exact projection & $4.13\times10^{-3}$ & $7.54\times10^{-3}$ & $5.71\times10^{-16}$\\
\midrule
Jordan & $10^{-3}$ & Reconstructed & $2.93\times10^{-10}$ & $1.28\times10^{-9}$ & $1.04\times10^{-10}$\\
 & & SSFP & $2.93\times10^{-10}$ & $1.27\times10^{-9}$ & $5.01\times10^{-15}$\\
 & & Exact projection & $2.93\times10^{-10}$ & $1.27\times10^{-9}$ & $2.12\times10^{-16}$\\
\midrule
Markov chain & $10^{-8}$ & Reconstructed & $3.79\times10^{-7}$ & $2.16\times10^{-2}$ & $2.16\times10^{-2}$\\
 & & SSFP & $1.74\times10^{-5}$ & $2.58\times10^{-6}$ & $1.36\times10^{-6}$\\
 & & Exact projection & $3.79\times10^{-7}$ & $1.87\times10^{-8}$ & $3.22\times10^{-17}$\\
\bottomrule
\end{tabular*}
\end{table}

For the mixed Jordan system with $\varepsilon=10^{-2}$, SSFP removes nearly all of the generalized nullspace component, and the solution error is close to that obtained with exact projection (Table~\ref{tab:projection}). With $\varepsilon=10^{-3}$, this component is already small and the projection barely changes the solution error.

For the coupled Markov chain, SSFP substantially reduces the solution error but increases the norm of the transformed residual. From $\mathcal A^{a+1}\Pi_0=0$ and $x_m^{\rm SSFP}=(I-\Pi_0)\widehat x_m+e_m^{\rm SSFP}$ we obtain
\[
 \mathcal A^a(b-\mathcal A x_m^{\rm SSFP})
 =\mathcal A^a(b-\mathcal A\widehat x_m)-\mathcal A^{a+1}e_m^{\rm SSFP}.
\]
Exact projection leaves the transformed residual unchanged. SSFP removes most of the constant component, but the component of the projection error in $\mathcal R$ changes the transformed residual. We therefore need to check its norm again after projection.

\exphead{Error accumulation across restart cycles.}We run five cycles with $m=4$ on the mixed Jordan system. Each cycle uses an independent BTTS matrix with 128 rows, held fixed throughout that cycle. We restart from the unprojected iterate after each of the first four cycles and apply Algorithm~4.1 only at the end of the fifth. We use the same SSFP parameters (shift, $q_{\max}=24$, and $\varepsilon_{\rm p}=10^{-11}$) as in Table~\ref{tab:projection}.

To check the contraction condition in \eqref{eq:null-cycle} for each common tolerance $\varepsilon_b=\varepsilon_x=\varepsilon$, we use the search spaces from all 25 cycles (five runs of five cycles each) to compute
\[
 \begin{aligned}
 \alpha&=\min\frac{\|P_m g^{(j)}\|_F}{\|g^{(j)}\|_F},&
 \delta&=\max\|(SQ_m)^T(SQ_m)-I\|_2,\\
 \range(P_m)&=\range(\mathcal A^4 V_m),&
 \range(Q_m)&=\Span\{g^{(j)},\mathcal A^4v_1,\ldots,\mathcal A^4v_m\},
 \end{aligned}
\]
where $P_m$ is an orthogonal projector and $Q_m$ has orthonormal columns. Table~\ref{tab:restart} compares the ratio $\|g^{(j+1)}\|_F/\|g^{(j)}\|_F$ of transformed residual norms in successive cycles with the contraction factor $\vartheta$. Here $\sigma_{\min}(\mathcal A^4|_{\mathcal R})=1$. To bound the relative solution error, we substitute the reconstruction error from each cycle and the final projection error into \eqref{eq:null-restart} and divide by $\|x_{\rm D}\|_F$.

\begin{table}[!htbp]\centering\small
\caption{Transformed residuals after restarting and SSFP projection errors for the mixed Jordan system.}\label{tab:restart}
\renewcommand{\arraystretch}{1.08}
\begin{tabular*}{.94\linewidth}{@{\extracolsep{\fill}}lrr@{}}
\toprule
Quantity & $\varepsilon=10^{-5}$ & $\varepsilon=10^{-2}$\\
\midrule
Minimum projected norm ratio $\alpha$ & 0.998918 & 0.998754\\
Maximum distortion $\delta$ & 0.570643 & 0.521310\\
Contraction factor $\vartheta$ in \eqref{eq:null-cycle} & 0.05664 & 0.05848\\
Largest residual norm ratio across successive cycles & 0.04765 & 0.04999\\
Maximum reconstruction term $\|\mathcal A^4d^{(j)}\|_F/\|g^{(j)}\|_F$ & $4.70\times10^{-9}$ & $1.94\times10^{-9}$\\
\midrule
$\eta_3$ at the end of cycle 5 & $2.83\times10^{-8}$ & $4.55\times10^{-8}$\\
$E$ before SSFP & $1.60\times10^{-7}$ & $6.67\times10^{-3}$\\
$E$ after SSFP & $1.60\times10^{-7}$ & $2.50\times10^{-7}$\\
$\|e_{\rm SSFP}^{(5)}\|_F/\|x_{\rm D}\|_F$ & $1.82\times10^{-12}$ & $8.51\times10^{-14}$\\
Relative solution error bound from \eqref{eq:null-restart} & $4.40\times10^{-6}$ & $5.17\times10^{-6}$\\
\bottomrule
\end{tabular*}
\par\smallskip\begin{minipage}{.94\linewidth}\footnotesize
The upper part gives extrema over 25 cycles for each $\varepsilon$ and the resulting value of $\vartheta$. The lower part gives medians over five runs. We calculate the projected norms and embedding distortions in full-vector form after the iteration.
\end{minipage}
\end{table}

For both choices of the truncation tolerance, $\delta<\alpha<1$ and all ratios of consecutive residual norms are below the corresponding value of $\vartheta$. The transformed residuals decay at similar rates, yet the solution errors before projection differ by several orders of magnitude. After SSFP, the errors are of the same order and both lie below the bound in \eqref{eq:null-restart}.

\FloatBarrier
\Needspace{8\baselineskip}
\subsection{High-dimensional problems and comparison with AMEn}\label{sec:highdim-twenty}\label{sec:amen-scale}
We test the method on four high-dimensional problems with $n=d=20$, each with $N=20^{20}\simeq1.05\times10^{26}$ unknowns. We generate the Krylov basis, reconstruct the approximate solution, and check the residual entirely in TT format.

\smallskip\noindent\textbf{(a) Neumann--Poisson problem.}
We use the discrete operator from section~\ref{sec:exp-setup} with a right-hand side consisting of a point source and a constant term, $b=e_{(10,\ldots,10)}+N^{-1/2}\mathbf 1$. Grid indices start at one.

\smallskip\noindent\textbf{(b) Machine repair model.}
For group $i$, let $j_i\in\{0,\ldots,19\}$ denote the number of failed machines and set $\rho_i=1+(i-1)/38$. The groups evolve independently, with failure rate $0.1\rho_i(19-j_i)$ and repair rate $0.9\rho_i j_i$. We take $b(j)=\sum_i j_i+\frac1{19}\sum_{i=1}^{19}j_i j_{i+1}$. After truncation we project each new basis vector and the reconstructed approximate solution onto the invariant subspace spanned by $1$, $j_i$, and $j_i j_{i+1}$.

\smallskip\noindent\textbf{(c) Coupled Markov chain.}
Each component takes values in $0,\ldots,19$. We draw the transition rates in both directions between neighboring states independently from the uniform distribution on $[1,2]$ and use the same rates in all runs. At rate $0.1$, two adjacent components can also jump simultaneously from $(18,18)$ to $(19,19)$. We take $b(j)=\frac1{20}\sum_{i=1}^{20}\mathbf 1_{\{j_i=19\}}$.

\smallskip\noindent\textbf{(d) Singular convection--diffusion problem.}
We use the discretization from section~\ref{sec:exp-setup} with $h=1/20$, $\beta_\mu=0.5+(\mu-1)/38$, and $b=u_{20}(0.35)^{\otimes20}$.

For each orthogonalization strategy (a window of length $\ell=1$ or Select), we compare a fixed initial sample of 32 columns with history-based rank prediction. With $\ell=1$, we take $w=\mathcal A v_k$ in (a) and (b) and $w=\mathcal P\mathcal A v_k$ in (c) and (d). We perform a single TT truncation after orthogonalization,
\[
 h_{k,k}\gets\frac{\langle v_k,w\rangle_F}{\langle v_k,v_k\rangle_F},\qquad
 w\gets\Round(w-h_{k,k}v_k,\varepsilon_b).
\]

The primary sketch and the auxiliary sketch for Select are independent BTTS matrices with $s=480,R=16$. We set $\varepsilon_b=\varepsilon_x=10^{-10}$ and cap the TT ranks of both the basis vectors and the approximate solution at 600. We rotate the order of the methods across runs and always check the relative transformed residual with the original operator. Appendix~\ref{app:pc-details} describes the preconditioners and the correction of the constant component in (c).

\begin{figure}[!htbp]\centering
\includegraphics[width=.92\plotwidth]{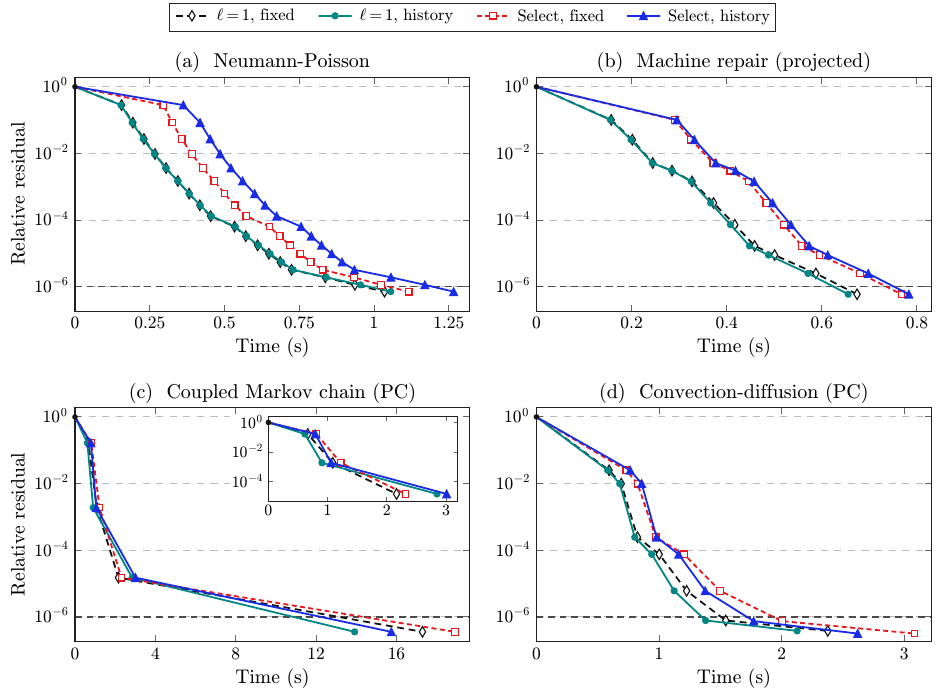}
\caption{Relative transformed residual versus solution time for the four 20-dimensional problems. Select chooses up to four vectors from at most 16 candidates. The labels \emph{fixed} and \emph{history} denote a fixed initial sample of 32 columns and history-based rank prediction, respectively. PC denotes preconditioning. The inset in (c) enlarges the first three steps. The horizontal dashed line marks the tolerance $10^{-6}$.}\label{fig:twenty}
\end{figure}

\begin{figure}[!htbp]\centering
\includegraphics[width=.98\plotwidth]{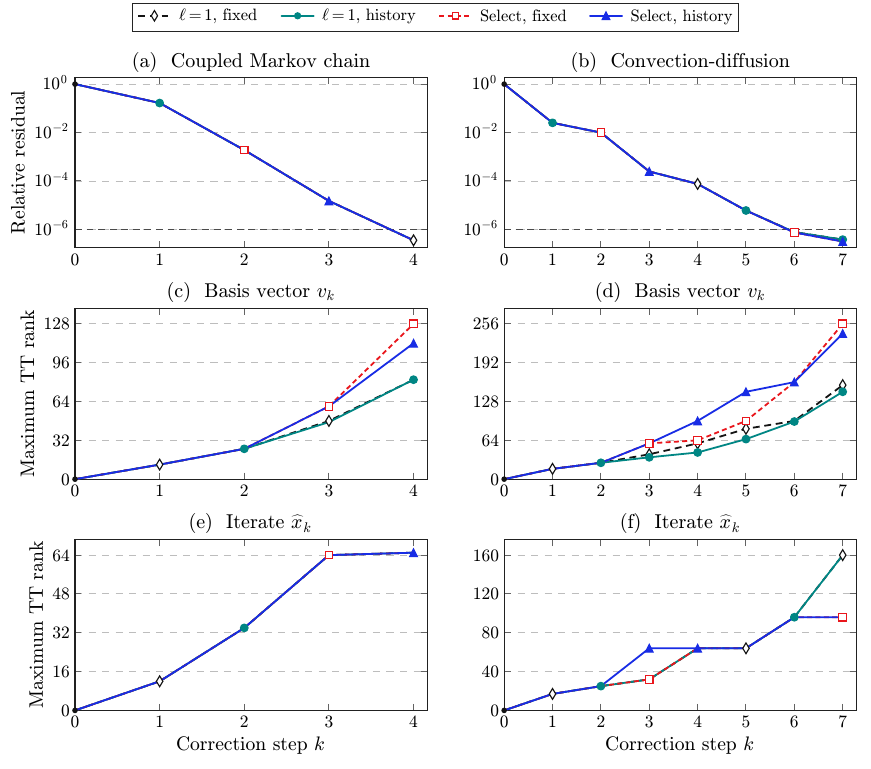}
\caption{Relative transformed residuals (a,b), maximum TT ranks of the basis vectors $v_k$ (c,d), and maximum TT ranks of the approximate solutions (e,f) for the two preconditioned problems. At step zero, no basis vector has been generated and the initial guess is zero. Markers are staggered where curves overlap.}\label{fig:twenty-rank}
\end{figure}

All 80 runs across the four problems meet both residual criteria. Figures~\ref{fig:twenty} and~\ref{fig:twenty-rank} show results from the first run. For the machine repair model, the largest relative solution error measured against an independently computed reference solution is $1.78\times10^{-6}$.

\begin{table}[!htbp]\centering\footnotesize
\caption{Solution times in seconds. Entries are medians over five runs, with the second and fourth smallest times in brackets.}\label{tab:twenty}
\renewcommand{\arraystretch}{1.13}\setlength{\tabcolsep}{2pt}
\begin{tabular*}{.99\linewidth}{@{\extracolsep{\fill}}lcccc@{}}
\toprule
&\multicolumn{2}{c}{$\ell=1$}&\multicolumn{2}{c}{Select}\\
\cmidrule(lr){2-3}\cmidrule(l){4-5}
Problem & Fixed (32) & History & Fixed (32) & History\\
\midrule
Neumann &\shortstack[c]{0.973\\[1.8pt]{[0.944, 1.005]}}&\shortstack[c]{1.002\\[1.8pt]{[0.971, 1.026]}}&\shortstack[c]{1.082\\[1.8pt]{[1.015, 1.083]}}&\shortstack[c]{1.071\\[1.8pt]{[1.031, 1.075]}}\\\addlinespace[3pt]
Repair &\shortstack[c]{0.653\\[1.8pt]{[0.646, 0.660]}}&\shortstack[c]{0.655\\[1.8pt]{[0.650, 0.660]}}&\shortstack[c]{0.758\\[1.8pt]{[0.756, 0.760]}}&\shortstack[c]{0.756\\[1.8pt]{[0.754, 0.771]}}\\\addlinespace[3pt]
Markov chain &\shortstack[c]{16.805\\[1.8pt]{[16.802, 17.296]}}&\shortstack[c]{13.816\\[1.8pt]{[13.259, 13.919]}}&\shortstack[c]{18.285\\[1.8pt]{[16.386, 18.909]}}&\shortstack[c]{14.346\\[1.8pt]{[13.642, 15.559]}}\\\addlinespace[3pt]
Convection--diffusion &\shortstack[c]{1.634\\[1.8pt]{[1.609, 1.812]}}&\shortstack[c]{1.549\\[1.8pt]{[1.504, 1.697]}}&\shortstack[c]{2.073\\[1.8pt]{[2.052, 2.228]}}&\shortstack[c]{1.836\\[1.8pt]{[1.783, 1.958]}}\\
\bottomrule
\end{tabular*}
\end{table}

In each run on a given problem, all four configurations require the same number of correction steps. The short window with $\ell=1$ avoids computing the auxiliary sketch and selecting directions. For either sampling strategy, it yields a shorter median solution time than Select on all four problems (Table~\ref{tab:twenty}). In the first two problems the initial sampled basis usually meets the accuracy requirement, so the two sampling strategies take similar times. In the remaining two, history-based rank prediction reduces the number of basis expansions during sampling and shortens the solution time for both orthogonalization strategies.
\exphead{TT ranks of the basis vectors and approximate solutions.}The two preconditioned problems in Figure~\ref{fig:twenty-rank} each have $20^{20}$ unknowns. Over five runs, the maximum TT ranks of the basis vectors and approximate solutions are 256 and 160, respectively. The core dimensions imply that storing any one of these vectors requires fewer than $1.5\times10^7$ floating-point numbers.

\Needspace{6\baselineskip}
The four configurations give nearly identical residuals at each correction step. In the later steps, however, the basis vectors have lower TT ranks for $\ell=1$. With this window, we subtract only the projection onto $v_k$. Select subtracts a linear combination of up to four basis vectors before truncation. If the corresponding unfoldings have different column spaces, Select may need to retain more singular vectors at the same tolerance.\par

The coupled chain requires fewer iterations and lower TT ranks than the convection--diffusion problem, yet it takes longer to solve. Correcting the constant component at the end accounts for about two-thirds of the solution time.

\exphead{Comparison with AMEn at a common solution-error tolerance.}We compare the times required to reach a prescribed relative solution error on the three problems for which the spectral projector associated with the zero eigenvalue is known. We vary the tensor order $d$ and the mode size $n_i=n$ separately. All three problems satisfy $A\mathbf1=0$. With $\pi^TA=0$ and $\pi^T\mathbf1=1$, we have $\Pi_0=\mathbf1\pi^T$.

In the Neumann--Poisson problem the point source has index $\lceil n/2\rceil$ in each dimension. In the machine repair model we take $n-1$ machines per group and set $\rho_i=1+(i-1)/[2(d-1)]$. Each product of adjacent variables in the right-hand side has coefficient $1/(n-1)$. For the convection--diffusion problem we take $\beta_\mu=0.5+(\mu-1)/[2(d-1)]$.

Set $f=(I-\Pi_0)b$ and $e=\mathbf1/\sqrt N$, and let $\gamma$ be the smallest positive eigenvalue of $A$. For comparison, we apply the alternating minimal energy method (AMEn) \cite{DolgovSavostyanov2014} to the system obtained by our rank-one correction,
\[
 (A+\gamma ee^T)u=f,\qquad u_0=f/\|f\|_2.
\]
We use the TorchTT implementation of AMEn with an internal tolerance of $10^{-10}$ for the Neumann--Poisson problem and $10^{-7}$ for the other two problems.

TT-sDGMRES starts from zero and uses $\ell=1$, a 480-row BTTS matrix, and history-based rank prediction for the initial sample size. We retain the invariant subspace projection for the machine repair model. For both partial differential equations we use the preconditioner based on integrating the matrix exponential (Appendix~\ref{app:pc-details}) and include its construction and application in the timings.

For each method we project the approximation $u$ once, setting $x=(I-\Pi_0)u$, and require $\|x-x_{\rm ref}\|_F/\|x_{\rm ref}\|_F\le10^{-6}$. We use the analytical solution for the machine repair model and compute independent reference solutions for the other two problems by refining the quadrature. We check the solution error after each AMEn sweep and each TT-sDGMRES correction step. The timings exclude the additional reconstruction and error checks.

\begin{figure}[!htbp]\centering
\includegraphics[width=\plotwidth]{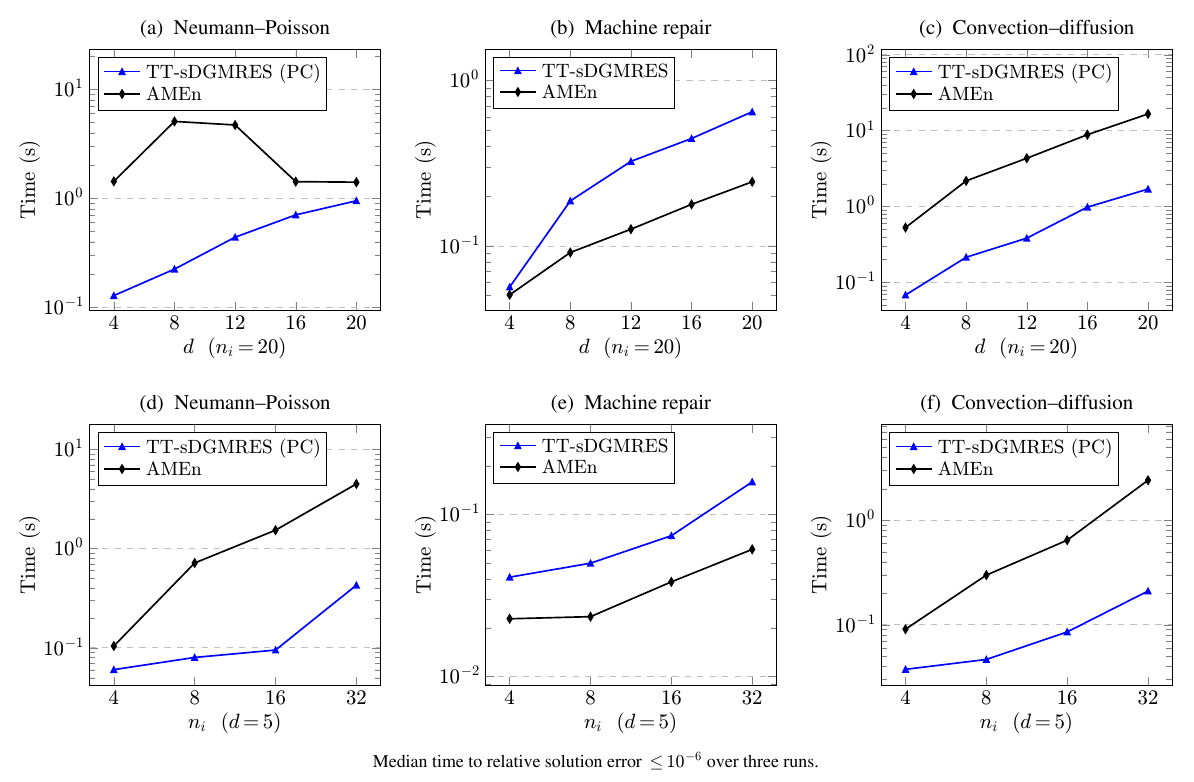}
\caption{Median time over three runs until the relative solution error first falls to $10^{-6}$ or below. The top row fixes $n_i=20$ and the bottom row fixes $d=5$.}\label{fig:amen-scale}
\end{figure}

Both discrete differential operators are Kronecker sums, so we can evaluate their matrix exponentials one dimension at a time. With the integral preconditioner, TT-sDGMRES requires only one or two correction steps at every size tested. Even including the cost of preconditioning, its median solution time is shorter than that of AMEn (Figure~\ref{fig:amen-scale}). For the Neumann--Poisson problem, the solution time of AMEn first increases and then decreases with $d$. As $d$ increases from 8 to 20, the number of sweeps required for the prescribed accuracy drops from five to three, and the median of the maximum TT ranks of the unprojected approximations falls from 21 to 12.\par
AMEn is faster on the machine repair model. After centering the number of failed machines in each group at its stationary mean, the analytical solution contains only linear terms and products of adjacent centered variables. It therefore has an exact TT representation with maximum rank at most three. AMEn needs only one sweep at all nine sizes tested. TT-sDGMRES needs 7 to 12 correction steps, each requiring a new basis vector and a new column of $W_k$.

\FloatBarrier
\subsection{Effect of strong coupling on TT ranks and convergence}\label{sec:queue}
The overflow queueing model illustrates how the TT ranks of Krylov basis vectors can grow rapidly even when the operator and right-hand side have very low TT ranks.\par
We use the overflow rule of \cite[section~5.1]{BoltenEtAl2018} with seven queues of capacity six. An arrival at a full queue moves to the next queue until it finds space or leaves the system. Let $z_i$ be the length of queue $i$ and let $\lambda_i$ and $\mu_i$ denote its external arrival and service rates, respectively. For this experiment we set
\[
 z\in\{0,\ldots,6\}^7,\qquad \lambda_i=1.2-\frac{i-1}{12},\qquad \mu_i=1,\quad i=1,\ldots,7.
\]
Let $Q$ be the generator of this continuous-time Markov chain, with each row summing to zero. We set $A=-Q$ and $b(z)=\mathbf{1}_{\{z_7=6\}}$. Then $N=7^7=823\,543$ and $\operatorname{ind}(A)=1$. The maximum TT ranks of the operator and right-hand side are three and one, respectively.

We compare DGMRES(40)~\cite{ZhouWei2006Restart} with unrestarted TT-sDGMRES at a tolerance of $10^{-8}$, with a limit of 300 steps or 1000 seconds, whichever comes first. Both the main and auxiliary sketches are fixed BTTS matrices with $s=480,R=8$. Select chooses up to four vectors from the entire basis generated so far. We use history-based rank prediction both to generate basis vectors and to reconstruct the approximate solution, with $\varepsilon_b=\varepsilon_x=10^{-6}$ and $r_{\max}=200$ or $343=7^3$.

\begin{figure}[!htbp]\centering
\includegraphics[width=.93\plotwidth]{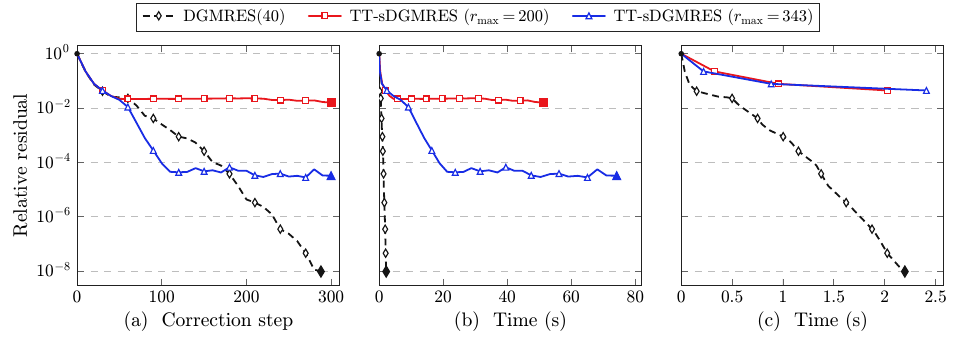}
\caption{Relative transformed residual for the $7^7$ overflow queueing model versus correction step (a) and solution time (b). Panel (c) enlarges the first 2.5 seconds. We record residuals every ten steps and at termination. Filled markers indicate the endpoints.}\label{fig:queue-time}
\end{figure}

\begin{table}[!htbp]\centering\footnotesize
\caption{Solution time, relative transformed residual, and peak storage for the Krylov basis in the $7^7$ overflow queueing model.}\label{tab:overflow}
\setlength{\tabcolsep}{2.25pt}\renewcommand{\arraystretch}{1.1}
\begin{tabular*}{.995\linewidth}{@{\extracolsep{\fill}}lrrrrrr@{}}\toprule
 & \multicolumn{2}{c}{First $\eta_1\le 10^{-3}$}&\multicolumn{3}{c}{At termination}& Peak storage\\
\cmidrule(lr){2-3}\cmidrule(lr){4-6}
Method & Step & Time (s)& Step & Time (s)& $\eta_1$ & (MiB)\\\midrule
DGMRES(40) & 120 & 1.00 & 288 & 2.20 & $9.71\times 10^{-9}$ & 263.89\\
TT-sDGMRES ($r_{\max}=200$) & --- & --- & 300 & 51.45 & $1.59\times 10^{-2}$ & 923.32\\
TT-sDGMRES ($r_{\max}=343$) & 80 & 14.07 & 300 & 74.20 & $3.26\times 10^{-5}$ & 2257.56\\
\bottomrule
\end{tabular*}
\par\smallskip
\begin{minipage}{.99\linewidth}\footnotesize
A dash means that $\eta_1>10^{-3}$ at every check. Storage for the Krylov basis includes both device and host memory.
\end{minipage}
\end{table}

For both rank limits, the transformed residual of TT-sDGMRES stagnates. Both the solution time and peak storage for the Krylov basis exceed those of DGMRES(40). Only DGMRES(40) meets the residual criterion (Figure~\ref{fig:queue-time} and Table~\ref{tab:overflow}).

When we concatenate the TT cores as in section~\ref{src:H104}, the $\mu$th bond dimension before truncation can be as large as $3r_\mu(v_k)+\sum_{i\in J_k}r_\mu(v_i)$. Let
\[
 t_k=\mathcal A v_k-\sum\nolimits_{i\in J_k}h_{i,k}v_i,\qquad w_k=\Round(t_k,\varepsilon_b),\qquad
 v_{k+1}=\frac{w_k}{\|\Theta w_k\|_2}.
\]
Since $\rank((w_k)_{\langle\mu\rangle})\le r_{\max}$, the best low-rank approximation property of the truncated SVD gives
\[
 \|w_k-t_k\|_F^2\ge
 \min_{\rank X\le r_{\max}}\|(t_k)_{\langle\mu\rangle}-X\|_F^2
 =\sum_{i>r_{\max}}\sigma_i^2\bigl((t_k)_{\langle\mu\rangle}\bigr).
\]
If the right-hand side exceeds $\varepsilon_b^2\|t_k\|_F^2$, the relative truncation error exceeds $\varepsilon_b$. At the next step,
\[
 \begin{aligned}
 \|\Theta w_k\|_2\,\mathcal A v_{k+1}
 &=\mathcal A t_k+\mathcal A(w_k-t_k),\\
 \|\Theta w_k\|_2\,S\mathcal A^2v_{k+1}
 &=S\mathcal A^2t_k+S\mathcal A^2(w_k-t_k).
 \end{aligned}
\]
The truncation error affects the choice of directions through $\mathcal A v_{k+1}$ and the least-squares coefficients through $W_{k+1}$. With $r_{\max}=200$, 284 of the 299 truncations in basis construction reach the rank limit without passing the error test. With $r_{\max}=343$, all truncations pass the test and the final residual is smaller. As $r_\mu(v_{k+1})$ grows, however, so does the bond dimension $3r_\mu(v_{k+1})$ of the product. This increases both the cost of TT truncation and the storage required for the Krylov basis.

\exphead{Overflow coupling and the ranks of the basis vectors.}To separate the effects of coupling and TT truncation, we introduce a routing probability $\theta$. Upon encountering a full queue, a customer proceeds to the next queue with probability $\theta$ and leaves the system with probability $1-\theta$. Setting $\theta=1$ recovers the model in Figure~\ref{fig:queue-time}. With $F_i=\mathbf 1_{\{z_i=6\}}$, the total arrival rate at the seventh queue is
\[
 \lambda_7^{\mathrm{eff}}(z)
 =\lambda_7+\sum_{i=1}^{6}\theta^{7-i}\lambda_i\prod_{k=i}^{6}F_k.
\]
Since $A=-Q$ and $b(z)=F_7$, we have
\[
 (Ab)(z)=\mu_7 F_7-\lambda_7^{\mathrm{eff}}(z)\,\mathbf 1_{\{z_7=5\}},
 \qquad
 (A^2b)(z)=\bigl(\lambda_7^{\mathrm{eff}}(z)\bigr)^2\quad(z_7=4).
\]
When $\theta=0$, $A^j b$ depends only on $z_7$, so every nonzero Krylov vector has TT ranks equal to one. Consider the third TT unfolding, with row index $(z_1,z_2,z_3)$ and column index $(z_4,\ldots,z_7)$. For $\theta>0$, a customer turned away from the third queue can reach the seventh after four transfers. The corresponding arrival rate $\theta^4\lambda_3 F_3 F_4 F_5 F_6$ depends on both the row and the column index. When $z_7=5$, this term contributes to $Ab$, and when $z_7=4$, it contributes to $A^2b$. As $\theta$ approaches one, successive transfers contribute more to the arrival rate.

\begin{figure}[!htbp]\centering
\includegraphics[width=\plotwidth]{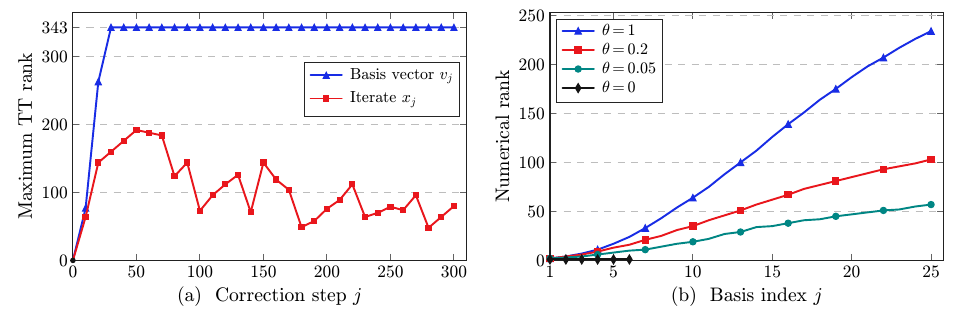}
\caption{Rank growth for the $7^7$ overflow queueing model. (a) Maximum TT ranks of the basis vector $v_j$ and approximate solution $x_j$ in Figure~\ref{fig:queue-time} with $r_{\max}=343$. At step zero the initial guess is zero and no basis vector has been generated. Ranks are then recorded every ten steps. (b) Numerical rank of the third TT unfolding of $v_j$ generated by full-vector Arnoldi for different values of $\theta$.}\label{fig:queue-basis}
\end{figure}

\ifcompactlayout\Needspace{5\baselineskip}\fi
Varying only $\theta$, we run full-vector Arnoldi from $v_1=Ab/\nrm{Ab}$ with two passes of full orthogonalization and without sketching or TT truncation. The third TT unfolding of $v_j$ has size $343\times 2401$. Denoting its singular values by $\sigma_1\ge\cdots\ge\sigma_{343}$, we define its numerical rank as
\[
 \min\left\{q\in\{1,\ldots,343\}:\,
    \left(\sum_{i=q+1}^{343}\sigma_i^2\right)^{1/2}
    \le 10^{-8}\left(\sum_{i=1}^{343}\sigma_i^2\right)^{1/2}\right\}.
\]
In Figure~\ref{fig:queue-basis}(b), the third unfolding of every basis vector has numerical rank one when $\theta=0$. As $\theta$ increases, the numerical rank grows more rapidly. Thus strong coupling between queues leads to rapid growth in the numerical ranks of the Krylov basis unfoldings even in the absence of TT truncation.

During solution reconstruction we can compress the linear combination of basis vectors, whereas during basis construction we must store each vector separately. Between steps 70 and 130 in Figure~\ref{fig:queue-basis}(a), the maximum TT rank of the approximate solution decreases, yet all 60 new basis vectors are stored at the maximum allowed ranks $(7,49,343,343,49,7)$. The fourth TT core of each basis vector contains $343\times7\times343=7^7$ entries. Together the seven cores require
\[
 7\bigl(2\times7+2\times7\times49+2\times49\times343+343^2\bigr)=1\,063\,741
\]
floating-point numbers, $29.2\%$ more than a full vector. Estimates based only on the TT ranks of the approximate solution therefore underestimate the storage required for the Krylov basis.

Finally, we vary the coupling strength to examine its effect on the convergence of TT-sDGMRES. We take $n=7,12$, with capacity $n-1$ at each queue, $N=n^7$, and $b(z)=\mathbf 1_{\{z_7=n-1\}}$. We use the same direct construction as in Figure~\ref{fig:queue-time} with $r_{\max}=343$ and $\varepsilon_b=\varepsilon_x=10^{-6}$.

\begin{figure}[!htbp]\centering
\includegraphics[width=\plotwidth]{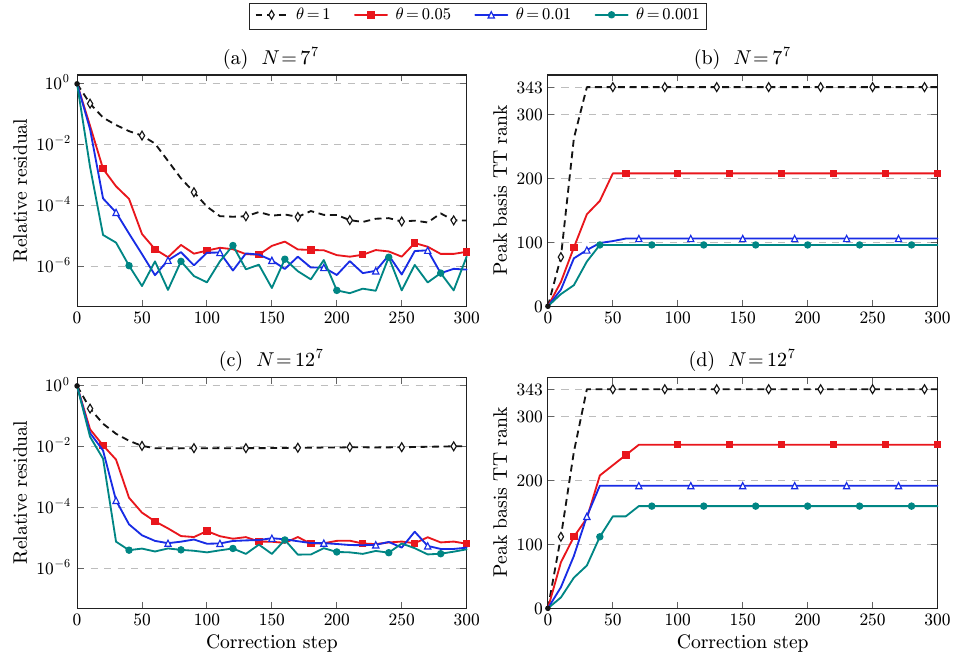}
\caption{Effect of the routing probability on the relative transformed residual (left) and the largest TT rank among all basis vectors generated up to the current step (right). At step zero, we set the maximum rank to zero because no basis vector has yet been generated. Subsequent measurements are taken every ten steps.}\label{fig:queue-transfer}
\end{figure}

Reducing $\theta$ makes it less likely that a customer will pass through several consecutive full queues. At both problem sizes in Figure~\ref{fig:queue-transfer}, weaker coupling leads to lower maximum TT ranks of the basis vectors and faster decay of the relative transformed residual than for $\theta=1$.

For the $12^7$ problem, as $\theta$ decreases from $0.05$ to $0.001$, the maximum TT rank of the basis vectors continues to fall, yet the final relative transformed residual remains of order $10^{-6}$. None of the three runs reaches the rank limit. At a fixed truncation tolerance, lower TT ranks indicate that the basis vectors are more compressible. By \eqref{eq:gap_identity}, the true transformed residual depends on both the transformed residual before reconstruction and the reconstruction error term $\mathcal A^2d_m$. Neither term necessarily decreases as the TT ranks fall.

\FloatBarrier
\Needspace{10\baselineskip}
\section{Conclusions}\label{src:H212}

We have developed TT-sDGMRES for computing the Drazin-inverse solution of high-dimensional singular linear systems. Incomplete orthogonalization reduces the number of TT truncations during Krylov basis construction. Predicting the initial number of sample columns from previous TT ranks reduces the number of times the sampled basis must be expanded.

Computing $S\mathcal A^{a+1}v_j$ directly separates the effects of two sources of truncation error. Truncating the basis vectors affects the minimum transformed residual norm through the search subspace, whereas reconstructing the iterate introduces a residual gap of $-\mathcal A^{a+1}d_m$. We have established subspace embedding conditions for BTTS. Under these conditions, the joint upper bound \eqref{eq:gap_true} is no larger than either of the bounds based solely on the sketched residual norm or on the minimum transformed residual norm in the original space.

The transformed residual cannot detect a component in the generalized nullspace. Once an exact projection removes this component, the projected iterates converge to the Drazin-inverse solution if and only if the transformed residual tends to zero. When the nonzero spectrum lies in the open right half-plane, we approximate the action of the spectral projector using the sign function of a shifted matrix. In this case, convergence of both the transformed residual and the projection error to zero suffices for convergence to the Drazin-inverse solution.

In the seven-dimensional Neumann--Poisson benchmark, TT-sDGMRES required less solution time and less storage for the Krylov basis than full-vector DGMRES. In the strongly coupled overflow queueing model of size $7^7$, the maximum TT rank of the operator was only 3, yet the maximum TT rank of the basis vectors rapidly reached the prescribed cap. For both rank caps, the solution time and peak basis storage were substantially greater than for DGMRES(40). The transformed residual stagnated, and the stopping criteria remained unmet after 300 steps.

\appendix\renewcommand{\headsection}{Appendix~\thesection.}

\section{Preconditioners and correction of the constant component}\label{app:pc-details}

\exphead{Preconditioning and residual estimates.} For the search subspace generated by the preconditioned Arnoldi process, the direct construction still satisfies \eqref{eq:gap_identity}. If the embedding condition holds on the corresponding residual subspace, \eqref{eq:gap_true} also remains valid. When $\mathcal A^{a+1}v_1\ne0$, we have
\[
 \tau_m^2
 \le\min_{t\in\mathbb R}\|g-t\mathcal A^{a+1}v_1\|_F^2
 =\|g\|_F^2-\frac{|\langle g,\mathcal A^{a+1}v_1\rangle_F|^2}
                     {\|\mathcal A^{a+1}v_1\|_F^2}.
\]
The first preconditioned basis vector $v_1$ may have a component in the generalized nullspace. When $v_1$ and $g$ are not collinear, the preceding inequality replaces \eqref{eq:null-first}. The subspaces generated by the preconditioned Arnoldi process determine the norm of the projected residual and the embedding distortion in \eqref{eq:null-cycle}.
\exphead{TT truncation at the dimension limit of the sampled basis.} In the 20-dimensional tests, if $r=c_\mu<r_{\max}$ and the error test in Algorithm~\ref{alg:hist-rank-width} fails, we use the local factorization $M_\mu=Z_\mu B_\mu$. The current core and the factors already contracted on the left form $Z_\mu$, and the remaining cores on the right determine $B_\mu$. If $Z_\mu$ has $c_\mu$ columns, we compute a thin QR factorization of $Z_\mu$, replace the sampled basis by the resulting $Q$, and check that $\|Z_\mu-QQ^TZ_\mu\|_F\le10^{-12}\|Z_\mu\|_F$. In preconditioned examples (c) and (d), we use the identity matrix as the basis if the row dimension of $M_\mu$ determines $c_\mu$. If the column dimension determines $c_\mu$, we contract the cores on the right and compute a thin QR factorization of $Z_\mu B_\mu$. All these operations are included in the solution times.
\exphead{Preconditioners for the 20-dimensional problems.} In example (c) of section~\ref{sec:highdim-twenty}, we omit simultaneous transitions of adjacent components. Let $\mathcal M$ and $\pi_0$ denote the operator and stationary distribution of the resulting independent chains. Exponential sums approximate $1/\lambda$ on positive intervals \cite{KressnerTobler2010} and yield preconditioners for the Laplacian \cite[section~5.4]{KressnerSteinlechnerVandereycken2016}. We fit the sum on the interval spanned by the positive eigenvalues of $\mathcal M$. In example (d), the discrete operator is a Kronecker sum, so its exponential is a Kronecker product. We use
\[\begin{aligned}
\text{(c)}\quad\mathcal P&=(I-\mathbf1\pi_0^T)\sum_{i=1}^{26}w_i e^{-t_i\mathcal M},\\
\text{(d)}\quad\mathcal P&=\int_0^{0.62}e^{-t\mathcal A}\,\mathrm dt,\quad
 \mathcal P\mathcal A=I-e^{-0.62\mathcal A}.
\end{aligned}\]

Let $\lambda_-$ and $\lambda_+$ be the smallest and largest positive eigenvalues of $\mathcal M$. We choose 28 logarithmically spaced points $t_i$ in $[0.13/\lambda_+,16/\lambda_-]$ and $1\,025$ logarithmically spaced points $\lambda_j$ in $[\lambda_-,\lambda_+]$. We determine the weights by solving the nonnegative least-squares problem
\[
 \min_{w_i\ge0}\sum_{j=1}^{1025}
 \left(1-\lambda_j\sum_{i=1}^{28}w_i e^{-t_i\lambda_j}\right)^2 .
\]
We retain the 26 terms with positive weights.

During Krylov basis construction, we round both the input and the output of the preconditioner with tolerance $10^{-12}$ for the first two applications and $10^{-9}$ thereafter. For the correction of the constant component, we use $2\times10^{-6}$. In the convection--diffusion problem, the initial quadrature uses the nine-point Gauss--Legendre rule on seven subintervals. Subsequent steps apply $I-e^{-0.62\mathcal A}$ directly.

For the comparison with AMEn, both partial differential equations use $\mathcal P=\int_0^\tau e^{-t\mathcal A}\,\mathrm dt$, where $\tau=4\log(10)/\gamma$ and $\gamma$ is the smallest positive eigenvalue. We first remove the constant mode from the right-hand side. We then divide the integration interval into 10 geometrically graded subintervals and apply the 11-point Gauss--Legendre rule on each. The truncation tolerance for the preconditioner is $10^{-12}$. Subsequent applications of $\mathcal P\mathcal A$ use $I-e^{-\tau\mathcal A}$.

\exphead{Correction of the constant component for the 20-dimensional coupled chain.} We estimate the constant component using the stationary distribution $\pi_0$ of the independent chains and subtract the estimate from the iterate at the end of an auxiliary iteration. With $z_0=\widehat x_k$ and neglecting TT truncation, we have
\[\begin{aligned}
c_i&=\pi_0^T z_i, & z_i^\circ&=z_i-c_i\mathbf 1,\\
z_{i+1}&=z_i^\circ-\mathcal A\mathcal P z_i^\circ, &
x_{\rm out}&=\widehat x_k-\Bigl(\sum_{i=0}^{m}c_i\Bigr)\mathbf1 .
\end{aligned}\]
We stop the auxiliary iteration when $\|z_m^\circ\|_F<10^{-8}\|\widehat x_k\|_F$ or $m=11$ and recompute the transformed residual with the original operator.

The stationary distribution $\pi$ of the coupled chain generally differs from $\pi_0$. To assess the effect of truncation on the correction, let $p_i$ be the vector obtained by applying the preconditioner and $e_i$ the truncation error after the update. Since $\pi^T\mathcal A=0$ and $\pi^T\mathbf1=1$, we obtain
\[
 \begin{aligned}
 z_{i+1}&=z_i^\circ-\mathcal A p_i+e_i,
 &\pi^Tz_{i+1}&=\pi^Tz_i-c_i+\pi^Te_i,\\
 \pi^Tx_{\rm out}&=\pi^Tz_m^\circ-\sum_{i=0}^{m-1}\pi^Te_i,
 &\Pi_0x_{\rm out}&=\mathbf1\pi^Tx_{\rm out}.
 \end{aligned}
\]
We perform no further TT truncation after subtracting the estimated constant component. We do not compute $\pi$ explicitly in this example. After the correction, we check only the transformed residual for the original operator.

\section*{Formal verification}
The subspace embedding guarantees in Theorem~\ref{thm:btts}, including both conditions \eqref{src:QTTEmbed} and \eqref{eq:btts-embedding-high}, have been formally verified in Lean~4 using Mathlib.

\end{document}